\documentclass[a4paper,11pt]{amsart}
\usepackage[hmarginratio={1:1},vmarginratio={1:1},lmargin=60pt,tmargin=60pt]{geometry}
\usepackage{amssymb}
\usepackage{amsmath}
\usepackage[dvipsnames,table,xcdraw]{xcolor}
\definecolor{darkgreen}{rgb}{0.0, 0.5, 0.0}
\usepackage{graphicx}
\usepackage{manfnt}
\usepackage{amsthm}
\usepackage[mathscr]{euscript}
\usepackage{mathtools}
\usepackage{epstopdf}
\usepackage{bigints}
\usepackage{enumerate}
\usepackage{enumitem}
\usepackage{comment}
\graphicspath{ {./images/} }
\usepackage{tikz-cd}
\usepackage{bm}
\usetikzlibrary{arrows}
\usetikzlibrary{positioning}
\usetikzlibrary{decorations.pathreplacing}
\usepackage{mathrsfs}
\numberwithin{equation}{section}
\usepackage{multicol}
\usepackage{mathrsfs} 
\usepackage{braket}
\usepackage{mathdots}
\usepackage{bbm}
\usepackage{float}
\usepackage{ytableau}
\usepackage{hyperref}

\newcommand{\bbm}{\begin{bmatrix}}
\newcommand{\ebm}{\end{bmatrix}}
\newcommand{\bv}{\begin{vmatrix}}
\newcommand{\ev}{\end{vmatrix}}

\newcommand{\g}{\mathfrak{g}}

\newcommand{\td}{\mathfrak{t}}

\newcommand{\C}{\mathbb{C}}
\newcommand{\Z}{\mathbb{Z}}

\newcommand{\E}{\mathbb{E}}

\newcommand{\defeq}{\vcentcolon=}

\newcommand{\mf}{\mathfrak}
\newcommand{\mc}{\mathcal}
\newcommand{\bp}{\begin{pmatrix}}
\newcommand{\ep}{\end{pmatrix}}
\newcommand{\bss}{\widetilde{\mf{g}}_{\underline{d}}^x}
\newcommand{\spf}{\widetilde{\mf{g}}^x}
\newcommand{\opn}{\operatorname}
\newcommand{\ul}[1]{{\underline {#1}}}

\newcommand{\angl}[1]{{\langle {#1} \rangle}}
\newcommand{\wt}[1]{\widetilde{#1}}

\DeclareMathOperator{\im}{im}

\DeclareMathOperator{\SL}{SL}

\DeclareMathOperator{\GL}{GL}

\DeclareMathOperator{\St}{St}

\theoremstyle{plain}
\newtheorem{theorem}{Theorem}[section]
\newtheorem*{theorem*}{Theorem}
\theoremstyle{plain}
\theoremstyle{definition}
\newtheorem{definition}[theorem]{Definition}
\newtheorem{lemma}[theorem]{Lemma}
\theoremstyle{definition}
\newtheorem{proposition}[theorem]{Proposition}
\theoremstyle{plain}

\theoremstyle{plain}
\newtheorem{corollary}[theorem]{Corollary}
\theoremstyle{remark}
\newtheorem{remark}[theorem]{Remark}
\theoremstyle{remark}

\theoremstyle{definition}
\newtheorem{example}[theorem]{Example}
\theoremstyle{definition}

\theoremstyle{plain}
\newtheorem{introresult}{Theorem}

\title{The change of basis between dual canonical and Mirkovi\'c--Vilonen bases in type A
}
\author{Tasman Fell}
\address[Tasman Fell]{School of Mathematics and Statistics, The University of Sydney, Sydney NSW 2006, Australia}
\email{tasman.fell@sydney.edu.au}

\author{Tom Goertzen}
\address[Tom Goertzen]{School of Mathematics and Statistics, The University of Sydney, Sydney NSW 2006, Australia}
\email{tom.goertzen@sydney.edu.au}

\author{Leonardo Maltoni}
\address[Leonardo Maltoni]{Rohde Fellow, Mathematical Sciences Institute, The Australian National University, Canberra ACT 2601, Australia}
\email{leonardo.maltoni@anu.edu.au}

\author{Anna Romanov}
\address[Anna Romanov]{School of Mathematics and Statistics, University of New South Wales, Sydney NSW 2052, Australia}
\email{a.romanov@unsw.edu.au}

\author{Victor L. Zhang}
\address[Victor L. Zhang]{School of Mathematics and Statistics, University of New South Wales, Sydney NSW 2052, Australia}
\email{victor.l.zhang@unsw.edu.au}

\date{}

\begin{document}

\begin{abstract}

We identify the bases of irreducible polynomial $\GL_n(\C)$-modules defined by De Concini--Kazhdan and by Braverman--Gaitsgory. As a consequence, it follows that in type $A$ the change of basis between the dual canonical basis and the Mirkovi\'c--Vilonen basis is uni-triangular with non-negative entries given by multiplicities in the characteristic cycles of Schubert varieties. We also give a new proof that the Chevalley operators act with non-negative coefficients in both bases.
\end{abstract}

\maketitle

\tableofcontents

\section{Introduction}\label{introduction}

There are several distinguished constructions of bases for finite-dimensional irreducible polynomial $\GL_n(\C)$-modules. Such bases can have remarkable properties, such as non-negative integral matrix entries for the corresponding Chevalley operators. They also connect the representation theory of $\GL_n(\C)$ with the geometry of ordinary and affine Schubert varieties and Springer fibres. 
In this paper, we identify two distinguished bases arising from Springer theory: one due to De Concini--Kazhdan \cite{DeConciniKazhdan1981}, and one due to Braverman--Gaitsgory \cite{BravermanGaitsgory1999}. This identification allows us to provide a precise description of the relationship between Lusztig's dual canonical basis coming from the quantum group and the Mirkovi\'{c}--Vilonen basis obtained through the geometric Satake equivalence in type $A$.

\begin{figure}[H]
\centering
\begin{tikzcd}[column sep=large]
\mathcal{B}_{\mathrm{DCK}}
&
\mathcal{B}_{\mathrm{dCan}}
  \arrow[l, "{\text{\cite{GL92}}}"', "{\text{\cite{KT84}}}"]
  \arrow[r, "{\text{Theorem~\ref{thm:intro-transition}}}"]
&
\mathcal{B}_{\mathrm{MV}}
  \arrow[r, equal, "{\text{\cite{BravermanGaitsgoryVybornov2004}}}"]
&
\mathcal{B}_{\mathrm{BG}}
  \arrow[from=1-1, to=1-4, bend right=45, <->, "{\text{Theorem~\ref{thm: main theorem}}}"']
\end{tikzcd}
\caption{Theorem~\ref{thm: main theorem} identifies the De Concini--Kazhdan and Braverman--Gaitsgory bases and hence identifies $\mc B_{\mathrm{DCK}}$ with $\mc B_{\mathrm{MV}}$. Theorem~\ref{thm:intro-transition} expresses each dual canonical basis vector in the Mirkovi\'c--Vilonen basis.}
\label{fig:intro-bases}
\end{figure}
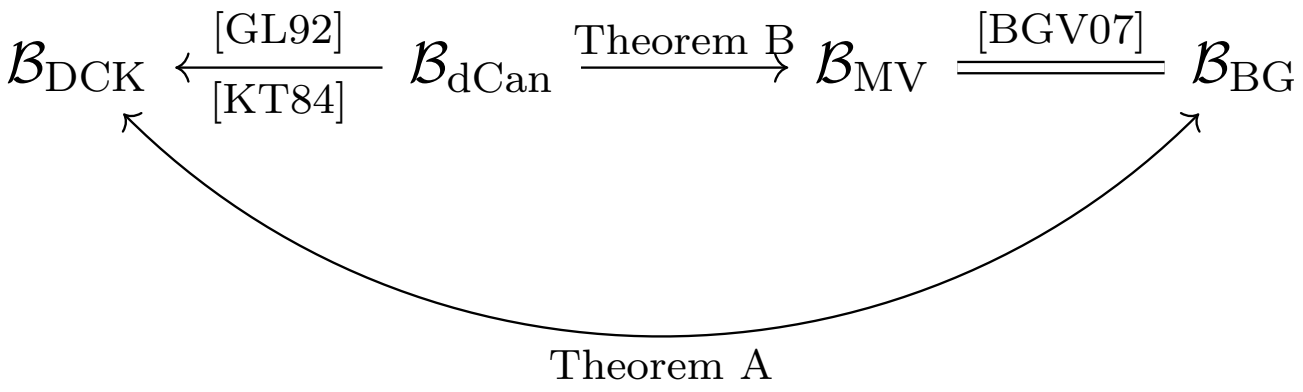

Fix a partition $\lambda$ of an integer $d$ with at most $n$ parts, and let $V(\lambda)$ be the irreducible polynomial $\GL_n(\C)$-module of highest weight $\lambda$. We relate the following two bases of $V(\lambda)$.
\begin{enumerate}
    \item \textbf{Dual canonical basis $\mc B_{\mathrm{dCan}}$.}
This basis is obtained by specializing at $q=1$ the basis dual to Lusztig's canonical basis of the irreducible quantum group module $V_q(\lambda)$, with respect to the $q$-Shapovalov form \cite{Lusztig90}. This can also be identified with the specialization at $q=1$ of Kashiwara's upper global basis \cite{Kashiwara93}.
    \item \textbf{Mirkovi\'c--Vilonen basis $\mc B_{\mathrm{MV}}$.}
This basis is obtained under geometric Satake from the fundamental classes of the irreducible components of intersections of the affine Schubert variety of coweight $\lambda$ with opposite semi-infinite orbits in the affine Grassmannian \cite{MV2007}. This is also called the upper Mirkovi\'c--Vilonen basis in the terminology of \cite[\S5.2]{BKK2021}.
\end{enumerate}

\subsection{Main results}
Our method for expressing the dual canonical basis in the Mirkovi\'{c}--Vilonen basis is as follows. In type~$A$, Grojnowski and Lusztig related the dual canonical basis to the earlier special basis $\mc B_{\mathrm{DCK}}$ of De Concini and Kazhdan \cite{GL92,DeConciniKazhdan1981} (Definition~\ref{def: DCK basis}), a connection suggested earlier by Lusztig \cite{Lusztig90}. We show that $\mc B_{\mathrm{DCK}}$ agrees with the Mirkovi\'c--Vilonen basis, in the sense that the two bases give rise to the same matrix representation of $\GL_n(\C)$. To do so, we identify its vectors with the component classes in Braverman and Gaitsgory's partial flag model, which give the Braverman--Gaitsgory basis $\mc B_{\mathrm{BG}}$ (Definition~\ref{def: BG basis}) \cite{BravermanGaitsgory1999}. Braverman, Gaitsgory and Vybornov identified this basis with the Mirkovi\'c--Vilonen basis \cite[Theorem~1.6]{BravermanGaitsgoryVybornov2004}.\footnote{Braverman--Gaitsgory--Vybornov formulate their comparison in cohomology. For the passage to Borel--Moore homology in our conventions, see Remark~\ref{rem:BG-MV}.}

\begin{introresult}[Corollary~\ref{cor:dck-mv}]\label{thm: main theorem}
The De Concini--Kazhdan, Braverman--Gaitsgory and Mirkovi\'c--Vilonen bases of $V(\lambda)$ agree:
\[
  \mc B_{\mathrm{DCK}}=\mc B_{\mathrm{BG}}=\mc B_{\mathrm{MV}}.
\]
\end{introresult}

Our approach for using Theorem~\ref{thm: main theorem} to relate $\mc{B}_{\mathrm{dCan}}$ and $\mc{B}_{\rm{MV}}$ is to compare related bases on a Specht module first. Schur--Weyl duality lets us then read off the comparison in every weight space of $V(\lambda)$. In this way, known facts about bases of Specht modules yield facts about bases of $V(\lambda)$. Set $\E=\C^n$ and let $\underline d=(d_1,\ldots,d_n)$ be a weight of $V(\lambda)$.
The isomorphism $V(\lambda)\cong \E^{\otimes d} \otimes_{\C[S_d]} S(\lambda)$  gives rise to a weight-space isomorphism
\begin{equation}\label{eq:coinvariant_intro}
  S(\lambda)_{S_{\underline d}}\xrightarrow{\sim}V(\lambda)_{\underline d},
\end{equation}
where $S(\lambda)$ is the Specht module of shape $\lambda$ and $S_{\underline d}=S_{d_1}\times\cdots\times S_{d_n}$ is the corresponding Young subgroup of $S_d$. The non-zero coinvariant images of the Springer basis give the De Concini--Kazhdan basis in weight
$\underline d$; see \cite{DeConciniKazhdan1981}. The corresponding images of the Kazhdan--Lusztig basis give the dual canonical basis at $q=1$; see Remark \ref{rem:compatible_bases}.

The comparison of the Springer and Kazhdan--Lusztig bases of $S(\lambda)$ can be deduced from the characteristic-cycle formula of Kashiwara and Tanisaki \cite[Theorem~3 and \S7.1]{KT84}. %
For this, consider the intersection cohomology sheaf $\operatorname{IC}_y$ supported on the Schubert variety $\mc X_y$. Let $m_{x, y}$ be the multiplicity of the conormal closure over $\mc X_x$ in the characteristic cycle of $\operatorname{IC}_y$.
Their formula expresses the Kazhdan--Lusztig basis of $\C[S_d]$ (at $q=1$) in terms of Steinberg component classes using these coefficients $m_{x, y}$.  Passing to the relevant cell gives the comparison of the Kazhdan--Lusztig and Springer bases of $S(\lambda)$; see Proposition~\ref{prop:Springer_KL_base_change}. %
Theorem~\ref{thm: main theorem} and \eqref{eq:coinvariant_intro} now yield the following description of the transition matrix from  $\mc B_{\mathrm{dCan}}$ to $\mc B_{\mathrm{MV}}$.

\begin{introresult}[Theorem~\ref{thm:dcan-mv}]\label{thm:intro-transition}
In each weight space of $V(\lambda)$, the matrix expressing the dual canonical basis at $q=1$ in the Mirkovi\'c--Vilonen basis is the submatrix of $(m_{x,y})$ on the cell labels that survive in that weight. Its entries are non-negative integers. It is uni-triangular with respect to any linear extension of Bruhat order on those labels.
\end{introresult}

This proves the non-negativity predicted by Leroux-Lapierre \cite[Conjecture~2.9]{LerouxLapierre} in type~$A$, who conjectures these entries to be characteristic-cycle multiplicities for truncated shifted Yangians. %

Grojnowski and Lusztig \cite{GL92} observed that irreducibility of the characteristic varieties of Schubert intersection complexes in type~$A$, as conjectured in \cite{KazhdanLusztig1980}, would imply agreement of the dual canonical and De Concini--Kazhdan bases and hence the Mirkovi\'c--Vilonen basis by Theorem~\ref{thm: main theorem}. %
However in general, the two bases do not agree. The Kashiwara--Saito singularity gives a non-zero off-diagonal multiplicity in $S_8$ \cite{KS97}, but its two permutations lie in different two-sided cells. Williamson realized the same singularity inside a single right cell of $S_{12}$ \cite[Proposition~3.3]{Williamson2015}, making the multiplicity visible in a single Specht module. In Example~\ref{ex:gl_6}, we use this pair to obtain an off-diagonal entry equal to $1$ for the $\GL_6(\C)$-module of highest weight $(4,4,2,2)$ in weight $(2,2,2,2,2,2)$. On restriction to $\SL_6(\C)$, this is the zero-weight space and the example recovers the one in \cite[Appendix~A.3]{BKK2021}.

On the other hand, for a hook, a partition with at most two rows, or a partition with at most two columns, the Springer and Kazhdan--Lusztig bases already agree in $S(\lambda)$. The dual canonical and Mirkovi\'c--Vilonen bases therefore agree in every weight of $V(\lambda)$ for these shapes (Corollary~\ref{cor:coincidence-shapes}).

An interesting feature of our approach of relating bases of $V(\lambda)$ using Schur--Weyl duality is that it applies more generally to all bases of $V(\lambda)$ arising from bases of Specht modules which satisfy a certain condition. In general, Proposition~\ref{prop:lifting_basis} shows that the non-zero images of a basis $\mc B$ of $S(\lambda)$ under \eqref{eq:coinvariant_intro} form a basis in each weight space if
\begin{equation}\label{eq:intro-kernel}
  \ker(1+s_j)=\operatorname{span}\{b\in\mc B\mid(1+s_j)b=0\}
  \qquad \text{for } 1\leq j<d,
\end{equation}
where $s_j=(j,j+1)\in S_d$. To obtain a transition matrix for the corresponding $\GL_n(\C)$-module in a given weight, one keeps just the rows and columns indexed by basis vectors that survive in those coinvariants; see Proposition~\ref{prop:base_change}. %

The same passage through Specht modules allows us to transfer non-negativity from the operators $1+s_j$ on $S(\lambda)$ to the Chevalley operators on $V(\lambda)$.

\begin{introresult}[Theorem~\ref{thm:non_negative_chevalley}]\label{thm:intro-operators}
Let $\mc B$ be a basis of $S(\lambda)$ satisfying \eqref{eq:intro-kernel}. If each $1+s_j$ has non-negative matrix entries in $\mc B$, then all Chevalley operators $E_i$ and $F_i$ have non-negative matrix entries in the corresponding basis of $V(\lambda)$.
\end{introresult}

Applied to the Springer and Kazhdan--Lusztig bases, this gives another proof of non-negativity in the Mirkovi\'c--Vilonen and dual canonical bases, respectively.

\subsection{Idea of the proof of Theorem~\ref{thm: main theorem}}

Both bases $\mc B_{\mathrm{DCK}}$ and $\mc B_{\mathrm{BG}}$ arise in the context of Springer theory and are constructed
using complete and partial flags, respectively.
\begin{enumerate}
    \item \textbf{The De Concini--Kazhdan basis $\mc B_{\mathrm{DCK}}$.}
De Concini and Kazhdan start with the basis of $\C[S_d]$ given by the irreducible components of the Steinberg variety \cite{DeConciniKazhdan1981}. The classes that survive in the filtration subquotient isomorphic to $S(\lambda)$ correspond to the fundamental classes of the irreducible components of the complete Springer fibre
$\widetilde{\mathfrak g}^{\,x}$, where $x\in\mathfrak{gl}_d(\C)$ is a nilpotent element of Jordan type $\lambda$ (Theorem~\ref{thm: Specht modules}). These classes form the Springer basis of $S(\lambda)$. Their non-zero images under \eqref{eq:coinvariant_intro} give $\mc B_{\mathrm{DCK}}$ in weight $\underline d$ (Definition~\ref{def: DCK basis} and \eqref{diagram: extend coinvariants}).
\item \textbf{The Braverman--Gaitsgory basis $\mc B_{\mathrm{BG}}$.}
Braverman and Gaitsgory identify the weight space $V(\lambda)_{\underline d}$ with the Borel--Moore homology in degree $2d_\lambda$ of the corresponding big Spaltenstein variety (Definition~\ref{def: big spaltenstein}), where $d_\lambda$ is the dimension of the complete Springer fibre. The fundamental classes of its $d_\lambda$-dimensional irreducible
components give the Braverman--Gaitsgory basis in that weight.\footnote{This is
sometimes called the Springer basis of $V(\lambda)$. We reserve the term
for the basis of $S(\lambda)$. This also avoids confusion with the other Springer-theoretic basis for $V(\lambda)$, constructed
by Ginzburg \cite{Ginzburg1991}, which we will not treat.} The isomorphism is obtained from a Springer-theoretic isomorphism of sheaves on $\mathfrak{gl}_d(\C)$ by taking the costalk at $x$; see \S\ref{sec: the construction of the Braverman--Gaitsgory basis}.
\end{enumerate}

The map $\pi_{\underline d}$ from the complete Springer fibre $\widetilde{\mathfrak g}^{\,x}$ to the big Spaltenstein variety $\widetilde{\mathfrak g}^{\,x}_{\underline d}$ forgets steps of a flag. It is proper so it induces a pushforward on Borel--Moore homology. Components whose images have smaller dimension push forward to zero. The surviving Springer components map into the corresponding big Spaltenstein component with generic degree one, so their fundamental classes push forward with coefficient one. This gives the basis comparison through the isomorphisms
\[
  S(\lambda)_{S_{\underline d}}
  \xrightarrow{\sim}
  H_{2d_\lambda}(\widetilde{\mathfrak g}^{\,x})_{S_{\underline d}}
  \xrightarrow{\sim}
  H_{2d_\lambda}(\widetilde{\mathfrak g}^{\,x}_{\underline d});
\]
see \eqref{diagram: extend coinvariants} for the maps. By taking the direct sum over the weights, we get a vector space isomorphism sending $\mc B_{\mathrm{DCK}}$ to $\mc B_{\mathrm{BG}}$. Finally, we establish $\GL_n(\C)$-equivariance in \S\ref{sec: GL_n(C) equivariance} by realising both actions via the functor
$\mathbb S(-)=\E^{\otimes d}\otimes_{\C[S_d]}(-)$.%

\subsection{Relation to the zero-weight comparison}

Suppose $n=d$. Then the representations $V(\lambda)$, when restricting the action to $\mathrm{SL}_n(\C)$, are precisely the small representations. It was known that the Springer basis of $S(\lambda)$ is identified with the Mirkovi\'c--Vilonen basis of the zero-weight space $V(\lambda)_{(1,\ldots,1)}$. Achar--Henderson, and Achar--Henderson--Riche, already relate geometric Satake to the Springer correspondence on zero-weight spaces of small representations \cite{AcharHenderson2013,AcharHendersonRiche2015}.
In type~$A$, expounding on \cite{BravermanGaitsgoryVybornov2004}, Muthiah matches the corresponding Mirkovi\'c--Vilonen cycles with Springer components and compares the Weyl group action with the Springer action \cite[Theorems~5.77 and~6.28]{Muthiah2021}. Our approach recovers this comparison and extends the correspondence between the Mirkovi\'c--Vilonen basis and the coinvariant quotient of the Springer basis to all weight spaces.

\subsection*{Acknowledgements and AI Statement}
\label{sec: Acknowledgements}

TG acknowledges funding by the Australian Government through the ARC Discovery Project DP230102982. TF and VZ are supported by the Australian Government RTP Scholarship (\href{https://doi.org/10.82133/C42F-K220}{\texttt{doi:10.82133/C42F-K220}}).
LM acknowledges support from the Embassy of France in Australia and the University of French Polynesia where a part of the work was completed. 
AR acknowledges the hospitality and ideal working conditions of the Max Planck Institute for Mathematics in Bonn, where the final stages of this work were carried out. 

This project was initiated during a workshop at the University of Sydney's One Tree Island Research Station funded by the ARC Laureate Fellowship FL230100256 of Geordie Williamson. We thank Ruby, Heinrich, Lukas and the island for providing an excellent working environment.

In the preparation of this manuscript the authors used several mid-to-end-2026 ChatGPT and Claude models for various purposes explained below.
The authors first read and collected relevant papers and began to plan the structure of the paper, including statements of the main theorems, without the use of AI. From this point, the authors used ChatGPT 5.5 to understand the constructions of the different bases by working through examples and explaining related concepts. This is the most significant part of the AI usage.

In joint work with ChatGPT 5.6 and Claude Opus 5.5, the authors developed and discussed an initial sketch for the proof of Theorem \ref{thm: main theorem}. Its structure was significantly modified by the authors as they developed the ideas of the proof in the final write-up. All the writing and final formulation of arguments is the work of the authors. The mathematical argument for Lemma \ref{lem: component to component} was due to Claude Opus 5.5. ChatGPT 6 and Claude 5 were also used to assist with final proofreading. The authors remain fully responsible for the entire content of the manuscript.

\section{Background}
\label{sec: background}

\subsection{Schur--Weyl duality}
\label{sec: Schur--Weyl duality}
In this section, we recall some facts about Schur--Weyl duality, and describe the formulation which will be used in our arguments. 

\subsubsection{Invariants and coinvariants}
\label{sec: Invariants and coinvariants} 

Let $V$ be a representation of a finite group $H$. Both the $H$-invariants 
\[
V^H:=\{ v \in V \mid hv=v \text{ for all }h \in H\}
\]
and the $H$-coinvariants 
\[
V_H:= V/ \langle v-hv \mid h \in H \text{ and } v \in V \rangle
\]
are also $H$-representations. (They are the largest sub- and quotient modules of $V$, respectively, on which $H$ acts trivially.) The composition 
\begin{equation}
\label{eq: isomorphism from invariants to coinvariants}
V^H \hookrightarrow V \twoheadrightarrow V_H
\end{equation}
of the natural inclusion and quotient maps is an isomorphism of $H$-representations. Its inverse is the map
\begin{equation}
    \label{eq: isomorphism from coinvariants to invariants}
    V_H \rightarrow V^H, \, [v] \mapsto \frac{1}{|H|} \sum_{h \in H} hv,
\end{equation}
where $|H|$ is the order of $H$. 

Notice that if $H$ is a subgroup of a group $W$ then $\C[W]_H\xrightarrow{\sim}\C[H\backslash W]$ under $[w]_H\mapsto Hw$. Furthermore if $V$ is a $W$-representation, then $V_H=\C[H\backslash W]\otimes_{\C[W]} V\cong \C[W]_H\otimes_{\C[W]} V$.

When studying the behaviour of a basis with respect to the quotient to coinvariants, we will use the following terminology. We say that a basis $\mc B$ of a vector space $V$ is \textit{compatible} with a quotient map $q:V\twoheadrightarrow W$ if the kernel is spanned by a subset of $\mc B$. In this case the non-zero images of the basis elements $\{q(b)\mid b\in \mc B\}\setminus \{0\}$ form a basis of the quotient.    
\subsubsection{Basic setup}
\label{sec: basic setup}

Let $n,d$ be positive integers, let $\mathbb{E}=\mathbb{C}^n$ with standard basis $e_1, \dots, e_n$, and consider $\mathbb{E}^{\otimes d}$. Recall that this has two commuting actions: a \textit{right}\footnote{In general we will consider \textit{left} $S_d$-modules, but it is convenient to use the right action on $\E^{\otimes d}$ for what follows.} action of $S_d$, permuting the tensor factors:
\begin{equation}
    e_{i_1} \otimes \cdots \otimes e_{i_d} \cdot \sigma := (e_{i_{\sigma(1)}} \otimes \cdots \otimes e_{i_{\sigma(d)}}),
\end{equation}
and a left action of $\mathrm{GL}_n(\mathbb{C})$ diagonally on every factor.  For a partition $\lambda\vdash d$, let $S(\lambda)$ denote the irreducible Specht module for $S_d$ indexed by $\lambda$.
If $\lambda$ has at most $n$ parts, let $V(\lambda)$ be the corresponding irreducible polynomial representation of $\mathrm{GL}_n(\mathbb{C})$. Recall that under the above double action, the space $\mathbb{E}^{\otimes d}$ decomposes as:
    \begin{equation}
        \label{eq: Schur-Weyl duality decomposition}
        \mathbb{E}^{\otimes d} \cong \bigoplus_{\lambda\vdash d} V(\lambda)\otimes S(\lambda)
    \end{equation}
    where the sum is indexed by partitions $\lambda$ of $d$ with at most $n$ parts.

Now let $V$ be any \textit{left} $S_d$-module. The space $\mathbb{E}^{\otimes d}\otimes_{\C[S_d]} V$ is naturally a $\mathrm{GL}_n(\mathbb{C})$-module with diagonal action on the first factor and trivial action on the second one.
Then by \eqref{eq: Schur-Weyl duality decomposition} and the orthogonality of  characters of the Specht modules we obtain:
\begin{equation}
    \label{eq: incarnation of irreducible}
    \E^{\otimes d} \otimes_{\C[S_d]} S(\lambda) \cong V(\lambda)
\end{equation}
\begin{remark}
    For any $V$, one can see $\E^{\otimes d} \otimes_{\C[S_d]} V $ as $(\E^{\otimes d}\otimes_{\C} V)^{S_d}$ under the action defined by $\sigma\cdot (x\otimes v):=x\sigma^{-1}\otimes \sigma v$. In particular $V(\lambda)\cong (\E^{\otimes d}\otimes_{\C} S(\lambda))^{S_d}$.
\end{remark}
\subsubsection{Weight spaces}
\label{sec: weight spaces}
Recall that the weight spaces of the $\mathrm{GL}_n(\mathbb{C})$-modules appearing in \eqref{eq: Schur-Weyl duality decomposition} are indexed by the set of weak compositions:
\begin{equation}
    \label{eq: set of compositions}
    \mc{P}_{n,d}:=\{\underline{d}=(d_1,\dots,d_n)\mid d_i\ge 0, d_1+\cdots + d_n =d\}
\end{equation}
For $\underline{d}\in \mc{P}_{n,d}$, consider the Young subgroup of $S_d$:
\begin{equation}
    \label{eq: definition of parabolic subgroup of S_d}
    S_{\underline{d}}:=S_{d_1}\times \cdots \times S_{d_n}\subseteq S_d
\end{equation}
with the convention that $S_0$ denotes the trivial group.
Notice that the $\underline{d}$-weight space of $\mathbb{E}^{\otimes d}$ has the following description:
\begin{equation}
    \label{eq: weight spaces of Shur-Weyl duality tensor product}
    \mathbb{C}[S_d]_{S_{\underline{d}}} \xrightarrow{\sim}  (e_1^{\otimes d_1}\otimes \cdots \otimes e_n^{\otimes d_n}) \cdot \C[S_d] =(\mathbb{E}^{\otimes d})_{\underline{d}}
\end{equation}
where the isomorphism is given by $[x]\mapsto (e_1^{\otimes d_1}\otimes \cdots \otimes e_n^{\otimes d_n}) \cdot x$, for $x\in \mathbb{C}[S_d]$. 

More generally, for an $S_d$-module $V$, the $\ul d$-weight space of the $\mathrm{GL}_n(\mathbb{C})$-module $\E^{\otimes d} \otimes_{\C[S_d]} V$ is:
\begin{equation}
    \label{eq: weight spaces as coinvariants}
    (\E^{\otimes d} \otimes_{\C[S_d]} V)_{\ul{d}} = (\E^{\otimes d})_{\ul{d}} \otimes_{\C[S_d]} V \xrightarrow{\sim}\C[S_d]_{S_{\ul{d}}}\otimes_{\C[S_d]} V \xrightarrow{\sim} V_{S_{\ul d}},
\end{equation}
and taking the sum over $\underline{d}\in \mc{P}_{n,d}$ one obtains:
\begin{equation}
    \label{eq: decomposition into coinvariants}
    \bigoplus_{\underline{d}\in \mc{P}_{n,d}}V_{S_{\underline{d}}}\xrightarrow{\sim} \E^{\otimes d}\otimes_{\C[S_d]} V
\end{equation}
In particular, in the incarnation of $V(\lambda)$ provided by \eqref{eq: incarnation of irreducible}, we have
\begin{equation}
    V(\lambda)_{\ul{d}}\cong %
    S(\lambda)_{S_{\ul d}}
    \qquad \text{and}\qquad 
    V(\lambda)\cong %
    \bigoplus_{\ul d\in \mc P_{n,d}} S(\lambda)_{S_{\ul d}}.
\end{equation}
\begin{remark}
\label{rem: symbols for isomorphic vs isomorphism}
    Here and in the rest of the paper, we will use the symbol $\xrightarrow{\sim}$ when a specific isomorphism is understood, whereas we use $\cong$ when only the existence of an isomorphism is stated.
\end{remark}

Let $i\in\{1,\dots, n-1\}$ and let $E_i$ and $F_i$ be the corresponding Chevalley operators of $\mf{gl}_n(\C)$; that is, $E_i(e_{i+1})=e_i$ and $E_i(e_j)=0$ for $j\neq i+1$, and $F_i(e_i)=e_{i+1}$ and $F_i(e_j)=0$ for $j\neq i$. These operators act on any $\GL_n(\C)$-module $M$ mapping weight spaces as follows. If \(\underline d=(d_1,\ldots,d_n)\), let $\underline{d}^+=(d_1,\ldots,d_i+1,d_{i+1}-1,\ldots,d_n)$ and $\ul d^-:= (d_1,\dots, d_i-1,d_{i+1}+1, \dots d_n)$. Then:
\begin{equation}
    E_i:M_{\ul d}\to M_{\ul d^+}
    \qquad \text{and} \qquad
    F_i:M_{\ul d}\to M_{\ul d^-}.
\end{equation}
For $M=\E^{\otimes d}\otimes_{\C[S_d]} V$ as above, using the identification \eqref{eq: weight spaces as coinvariants} we can describe the action of the Chevalley operators in terms of the coinvariant spaces; see also \cite[Appendix]{DeConciniKazhdan1981} and \cite[Proposition~5.9]{Muthiah2021}.
\begin{lemma}
    \label{lem: action of the Chevalley operators}
    The Chevalley operators act as follows:
    \begin{align}
    E_i: V_{S_{\underline{d}}}
    &\longrightarrow V_{S_{\underline{d}^+}} &
    F_i: V_{S_{\underline{d}}}
    &\longrightarrow V_{S_{\underline{d}^-}}\\
    [v]_{S_{\underline{d}}}
     &\longmapsto
     \frac{1}{|S_{\underline{k}^+}|}
    \sum_{\sigma \in S_{\underline{d}}} [\sigma v]_{S_{\underline{d}^+}}, &
    [v]_{S_{\underline{d}}}
     &\longmapsto
     \frac{1}{|S_{\underline{k}^-}|}
    \sum_{\sigma \in S_{\underline{d}}} [\sigma v]_{S_{\underline{d}^-}},
    \end{align}        
    where $\ul k^+,\ul k^-\in \mc P_{n+1,d} $ are defined by $S_{\ul k^+} = S_{\ul d}\cap S_{\ul d^+}$ and $S_{\ul k^-} = S_{\ul d} \cap S_{\ul d^-}$.
\end{lemma}
\begin{proof}
    We will only treat the case of $E_i$, the other one being similar. Let $e^{\ul d}:=e_1^{\otimes d_1}\otimes \dots \otimes e_n^{\otimes d_n}$. Then $E_i\cdot e^{\ul d}$ is the sum of the tensors obtained by replacing each copy of $e_{i+1}$ with $e_i$. In other words:
    \begin{equation}
        E_i\cdot e^{ \ul d}=e^{ \ul d^+}\cdot \tau_1 + \dots + e^{\ul d^+}\cdot \tau_{d_{i+1}}
    \end{equation}
    where $\tau_1=\mathrm{id}$ and, for $2\le j\le d_{i+1}$, the permutation $\tau_j$ is the transposition $(p+1,p+j)$ with $p=d_1+\dots + d_i$. These elements form a complete set of coset representatives for $S_{\ul k^+}$ in $S_{\ul d}$. Hence:
    \begin{equation}
        E_i \cdot (e^{\ul d}\otimes v)=\sum_j (e^{\ul d^+}\otimes \tau_j v)\qquad \overset{\eqref{eq: weight spaces as coinvariants}}{\Longrightarrow} \qquad 
                E_i \cdot [v]_{S_{\ul d}}=\sum_j [\tau_j v]_{S_{\ul d^+}}.
    \end{equation}
    Now, replacing $[v]_{S_{\ul d}}$ with the equivalent expression $\frac{1}{|S_{\ul d}|}\sum_{\sigma\in S_{\ul d}} [\sigma v]_{S_{\ul d}}$, one obtains:
    \begin{equation}
        E_i\cdot [v]_{S_{\ul d}} = \frac{1}{|S_{\ul d}|}  \sum_j\sum_{\sigma\in S_{\ul d}} [\tau_j \sigma v]_{S_{\ul d^+}} = \frac{d_{i+1}}{|S_{\ul d}|} \sum_{\sigma\in S_{\ul d}} [\sigma v]_{S_{\ul d^+}}.
    \end{equation}
    Then the result follows from $|S_{\ul d}|/|S_{\ul k^+}| = d_{i+1}$.
\end{proof}
\subsection{Topology preliminaries and notation}
We recall without proof some facts from homology and sheaf theory on complex algebraic varieties that we will use in the rest of the paper. For more details see for example \cite[\S2.6]{CG97}, \cite{BeilinsonBernsteinDeligneGabber}, \cite{KashiwaraSchapira1990} \cite[\S1-\S3]{Achar2021}. 

For every complex algebraic variety $X$, let $d_X:=\dim_\C X$ denote its complex dimension.
\subsubsection{Borel--Moore homology}\label{sec: BM homology}
For $X$ as above, let $H_\bullet(X):=H_\bullet(X;\mathbb{C})$ be the Borel--Moore homology of $X$ with complex coefficients \cite{BorelMoore1960}.

Recall that a proper map $f:X\to Y$ induces a \textit{proper pushforward} map $f_{*}:H_\bullet(X)\to H_\bullet(Y)$. In particular if $i:F\hookrightarrow X$ is a closed embedding we have $i_{*}:H_\bullet(F)\to H_\bullet(X)$.
On the other hand an open embedding $j:U\hookrightarrow X$ induces a \textit{restriction} morphism $j^{*}: H_\bullet(X)\to H_\bullet(U)$. If $F=X\setminus U$ then $i_*$ and $j^*$ fit into a long exact sequence:
\begin{equation}
    \label{eq: long exact sequence in BM homology}
    \dots \to H_k(F)\xrightarrow{i_*} H_k (X)\xrightarrow{j^*}H_k(U)\to H_{k-1}(F)\to\dots
\end{equation}
\begin{remark}
    Notice that our notation will conflict with the one used below for sheaves. The context should make it clear whether we are dealing with sheaves or homology groups.
\end{remark}
Finally, recall that $H_{2d_X}(X)$ is spanned by the \textit{fundamental classes} $[X_1],\dots, [X_n]$ of the irreducible components $X_1,\dots, X_n$ of $X$ of maximal dimension $d_X$.
\subsubsection{Some facts about sheaves}
Consider the bounded derived category $\mathcal{D}^{\mathrm{b}}(X)$ of sheaves of $\mathbb{C}$-vector spaces on $X$, with respect to the analytic topology. Let $\underline{\mathbb{C}}_X$ denote the constant sheaf on $X$ (and the corresponding complex concentrated in degree 0). Recall that for a morphism of algebraic varieties $f:X\to Y$ there are functors:
\begin{equation}
    \label{eq: four of the six}
    f_*,f_!:\mathcal{D}^{\mathrm{b}}(X)\to \mathcal{D}^{\mathrm{b}}(Y)\qquad
    f^*,f^!:\mathcal{D}^{\mathrm{b}}(Y)\to \mathcal{D}^{\mathrm{b}}(X)
\end{equation}
with adjunctions $f^*\dashv f_*$ and $f_!\dashv f^!$. If $f$ is proper, then $f_*=f_!$. If $f$ is an open embedding, then $f^!=f^*$.

For every $X$, let $a_X: X\to \mathrm{pt}$ be the unique morphism towards a point. Then $\omega_X:=a_X^!\mathbb{C}_{\mathrm{pt}}$ is the dualizing complex on $X$. Recall that if $X$ is smooth of pure dimension $d_X$ then there is a natural isomorphism 
    \begin{equation}
    \label{eq: dualising sheaf for smooth varieties}
        \omega_X\xrightarrow{\sim} \underline{\mathbb{C}}_X[2d_X].
    \end{equation}
For a morphism $f:X\to Y$ we have $f^! \omega_Y = \omega_X$. By adjunction this gives a natural morphism of sheaves 
\begin{equation}
    \label{eq: morphism of dualising sheaves}
    \nu_f: f_!\omega_X\to \omega_Y.
\end{equation}
Recall that from $\omega_X$ one defines the Verdier duality functor $\mathbb{D}_X:\mc{D}^{\mathrm{b}}(X)^{\mathrm{op}}\to \mc{D}^{\mathrm{b}}(X)$ which satisfies:
\begin{equation}
    \mathbb{D}_X^2=\mathrm{id},\qquad
    f_*\mathbb{D}_X=\mathbb{D}_Yf_!,\qquad
    f^*\mathbb{D}_Y=\mathbb{D}_Xf^!.
\end{equation}
\subsubsection{Relation with Borel--Moore homology}
\label{sec: relation with Borel--Moore homology}
 
 Recall that for every $k$, we have
 \begin{equation}
    \label{eq: sheaf theoretic description of BM homology}
     H^{-k}((a_X)_*a_X^!\mathbb{C})=H^{-k}((a_X)_*\omega_X) = H_k(X).
 \end{equation}
 Let $f:X\to Y$ be a proper morphism. Then \eqref{eq: morphism of dualising sheaves} becomes $\nu_f: f_*\omega_X \to \omega_Y$ and, under the identification \eqref{eq: sheaf theoretic description of BM homology}, it gives:
 \begin{equation}
    \label{eq: sheaf theoretic description of pushforward in BM homology}
     H^{-k}((a_Y)_*\nu_f): H_k(X)\to H_k(Y).
\end{equation}
This agrees with the proper pushforward $f_*$ from \S\ref{sec: BM homology}.

Similarly, if $j:U\hookrightarrow X$ is an open embedding then $j^*\omega_X=j^!\omega_X=\omega_U$ gives by adjunction $\omega_X\to j_*\omega_U$ and applying $(a_X)_*$ we get a map $H_\bullet(X)\to H_\bullet(U)$ which recovers the restriction $j^*$ from \S\ref{sec: BM homology}.
\subsubsection{Proper base change}
Recall that given a cartesian\footnote{This means that the diagram identifies $X'$ with the fibred product $X\times_{Y} Y'$.}
square:
\begin{equation}
    \begin{tikzcd}
        X'\ar[r,"g"] \ar[d,"f'"] & X\ar[d,"f"] \\
        Y'\ar[r,"h"] & Y
    \end{tikzcd}
\end{equation}
there are canonical isomorphisms of functors $h^*f_!\xrightarrow{\sim} f'_!g^*$ and $f'_*g^!\xrightarrow{\sim} h^!f_*$. In particular, if $f$ is proper, then $f'$ is also proper and we have $h^*f_*\xrightarrow{\sim} f'_*g^*$.
\subsubsection{Perverse sheaves}
Given an algebraic variety $X$, we denote by $\mc{D}_{\mathrm{c}}^{\mathrm{b}}(X)$ the full subcategory of $\mc{D}^{\mathrm{b}}(X)$ consisting of \textit{constructible} complexes $\mc{F}^\bullet$: this means that there exists a stratification, in the sense of \cite[Def.~2.3.1]{Achar2021}, by smooth, connected, locally closed subvarieties, for which the restriction of each cohomology object $\mc{H}^i(\mc{F}^\bullet)$  to each stratum is a local system of finite type. Then let $\mc{P}(X)$ be the subcategory of $\mc{D}_{\mathrm{c}}^{\mathrm{b}}(X)$ consisting of \textit{perverse sheaves}, identified by the conditions:
\begin{equation}
    \dim_\C \mathrm{supp}(\mc{H}^i(\mc{F}^\bullet))\le -i\qquad \text{and}\qquad
    \dim_\C \mathrm{supp}(\mc{H}^i(\mathbb{D}\mc{F}^\bullet))\le -i.
\end{equation}
For example, if $X$ is smooth and connected, then for any local system $\mc{L}$ on $X$, the complex $\mc{L}[d_X]$ is a perverse sheaf. Recall that $\mc{P}(X)$ is an abelian category. For a locally closed subset $Y\subset X$ let $j:Y\hookrightarrow X$ be the inclusion. Then recall that there is an \textit{intermediate extension}\footnote{Also called \textit{Goresky-MacPherson extension} for its relation with intersection (co)homology studied in \cite{GoreskyMacPherson1980,GoreskyMacPherson1983}.} functor:
\begin{equation}
    j_{!*}:\mc{P}(Y)\to \mc{P}(X) 
\end{equation}
such that, for $\mc{F}^\bullet\in \mc{P}(Y)$, the image $j_{!*}\mc{F}^\bullet$ is the unique perverse sheaf on $X$ with the properties: 
\begin{enumerate}
    \item $j_{!*}\mc{F}^\bullet$ is supported on $\overline{Y}$;
    \item its restriction $j^*j_{!*}\mc{F}^\bullet$ to $Y$ is $\mc{F}^\bullet$;  
    \item  it has no subobjects or quotients  supported on $\overline{Y}\setminus Y$. 
\end{enumerate}
If $Y$ is smooth and connected and $\mc{L}$ is a local system on $Y$ then $j_{!*}\mc{L}[d_Y]$ is also called the \textit{intersection cohomology} sheaf $\mc{IC}(Y,\mc{L})$. In this case the restriction of $j_{!*}$ to local systems on $Y$ is fully faithful. If $\mc{L}$ is an irreducible local system, then $\mc{IC}(Y,\mc{L})$ is a simple object of $\mc{P}(X)$ and all simple objects are of this form.
\subsubsection{Small and semismall maps}\label{sec: small and semismall maps}
Let $f:\widetilde{X} \to X$ be a proper morphism and suppose $\dim_\C \widetilde{X}=\dim_\C X$. Recall that $f$ is called \textit{semismall} if there exists a stratification $\mc{S}$ of $X$ such that for every $x\in S\in \mc{S}$ we have $\dim_\C f^{-1}(x)\le \frac{1}{2}(d_X - d_S)$. It is called \textit{small} if furthermore the inequality is strict except when $d_ X=d_S$. In this case one can choose the stratification with a dense open stratum $X_0\subset X$ such that the restriction $f_0:\wt{X}_0\to X_0$ of $f$ to the preimage $\wt{X}_0$ of $X_0$ %
is a finite covering map. 
Suppose $\wt{X}$ is smooth, then we have the following:
\begin{enumerate}
    \item If $f$ is semismall then $f_*\ul{\C}_{\widetilde{X}}[d_X]$ is perverse\footnote{It is also semisimple by the Decomposition Theorem \cite{BeilinsonBernsteinDeligneGabber}.}.
    \item If $f$ is small then $\mc{L}:=(f_0)_*\ul{\C}_{\wt{X}_0}$ is a local system on $X_0$ and $f_*\ul{\C}_{\wt{X}}[d_X]=\mc{IC}(X_0,\mc{L})$.
\end{enumerate}
\subsubsection{Monodromy and Galois covers}\label{sec: monodromy and Galois covers}
Let $X$ be connected. Recall that the category of local systems on $X$ is equivalent to the category of representations of the fundamental group $\pi_1(X)$ via monodromy. For example, the constant sheaf $\ul{\C}_X$ corresponds to the trivial representation. If $f:X\to Y$ is a covering map, and $\mc{L}$ is a local system on $X$ corresponding to the representation $V$, then $f_!\mc{L}$ is the local system corresponding to $V\otimes_{\C[\pi_1(X)]} \C[\pi_1(Y)]$; see \cite[Prop.~1.7.16]{Achar2021}.

Let $X\to Y$ be a Galois cover with group $W$: this means that $f$ is a covering map, that $X$ is connected, and the group $W$ of deck transformations acts transitively on the fibres of $f$. In this case $\pi_1(X)$ identifies with a normal subgroup of $\pi_1(Y)$ and $W=\pi_1(Y)/\pi_1(X)$. Suppose that $W$ is finite, so $f$ is proper. Then the pushforward $f_!\ul{\C}_X=f_*\ul{\C}_X$ corresponds to $\C\otimes_{\C[\pi_1(X)]}\C[\pi_1(Y)]=\C[W]$ and the map $f_* \ul{\C}_X\to\ul{\C}_Y$ corresponds with the natural quotient $\C[W]\to \C$. This gives a linear action of $W$ on $f_*\ul{\C}_X$ via $W\to \mathrm{Aut}_{\pi_1(Y)}(\C[W])\xrightarrow{\sim}\mathrm{Aut}(f_*\ul{\C}_{X})$.

Now consider a connected variety $X$ with a free action of a finite group $W$ by automorphisms, and let $H$ be a subgroup of $W$. Then both quotients $f:X\to X/W$ and $g:X\to X/H$ are Galois covers, with groups $W$ and $H$ respectively, that fit in the diagram:
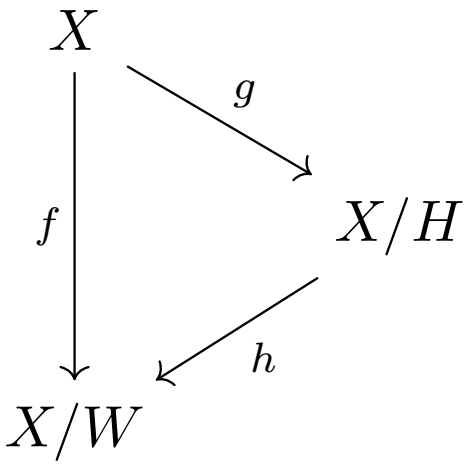
\begin{equation}
    \label{eq: general setting for coinvariant sheaf}
    \begin{tikzcd}
        X\ar[dd,"f"'] \ar[rd,"g"] & \\
        &   X/H\ar[ld,"h"] \\
        X/W &
    \end{tikzcd}
\end{equation}
Pushing forward the map $g_*\ul{\C}_X\to \ul{\C}_{X/H}$ along $h_*$, we obtain the map $f_*\ul{\C}_{X}\to h_*\ul{\C}_{X/H}$ which corresponds to $\C[W]\to \C\otimes_{\C[H]} \C[W]=\C[W]_H$ hence it identifies with the quotient to coinvariants $f_*\ul{\C}_X\to (f_*\ul{\C}_X)_H$.

Finally notice that one can extend linear actions on local systems to the corresponding intersection cohomology sheaves. More precisely let $X$ be a variety and let $X_0\subset X$ be a smooth dense open subset. Let $\mc{L}$ be a local system on $X_0$. If the group $W$ acts on $\mc{L}$ via $\rho_0: W\to \mathrm{Aut}(\mc{L})$, we obtain:
\begin{equation}
    \label{eq: extension of monodromy to IC}
    \rho:W\to \mathrm{Aut}(\mc{L})\xrightarrow{\sim}\mathrm{Aut}(\mc{IC}(X_0,\mc{L}))
\end{equation}
where the last isomorphism comes from the full faithfulness of the intersection cohomology construction. The operations of taking invariants or coinvariants are preserved by the equivalence.

\subsection{Springer theory}
\label{sec: Springer theory}

In this section we recall the construction of Springer representations in type~A, following the topological approach of Kazhdan--Lusztig \cite{KazhdanLusztig1980}. For more on Springer representations; see Yun \cite[\S1]{YunSpringer}, Achar \cite{Achar2021} and Chriss--Ginzburg \cite[Chapter~3]{CG97}. As in \S\ref{sec: relation with Borel--Moore homology}, $H_\bullet$ denotes Borel--Moore homology with complex coefficients. For compact varieties this agrees with ordinary singular homology. For a complex variety $X$ let again $d_X=\dim_\C X$ and let $H_{\mathrm{top}}(X)=H_{2d_X}(X)$. The fundamental classes of its $d_X$-dimensional irreducible components form a basis of $H_{\mathrm{top}}(X)$.

\subsubsection{Springer representations in type $A$}
\label{sec: Springer theory beginnings}

Throughout the paper, we will let $G$ denote $\GL_d(\C)$. We let $\mc{F}$ be the variety of full flags in $\C^d$ and put $\mf{g}=\mf{gl}_d(\C)$. We consider the Grothendieck--Springer alteration
\begin{equation}\label{eq:grothendieck-springer-alteration}
 p:\widetilde{\mf g}=\{(x,F_\bullet)\in\mf g\times\mc F\mid xF_i\subseteq F_i\ \forall i\}\to\mf g,\qquad (x,F_\bullet)\mapsto x.
\end{equation}
For the nilpotent cone $\mc N\subseteq\mf g$, the restriction of $p$ to $p^{-1}(\mc N)\cong T^*\mc F$ is the Springer resolution.
Let $\C^d=\td\subset \g$ be the diagonal Cartan subalgebra, with $S_d$ acting by permuting its coordinates. The left square displays the restriction of $p$ to the nilpotent cone:

\begin{equation}\label{eq:springer_diagram}
    \begin{tikzcd}[column sep=large,row sep=large]
 T^*\mc F \arrow[r,hook] \arrow[d] &
 \widetilde{\mf g} \arrow[d,"p"] \arrow[r] &
 \td \arrow[d]\\
 \mc N \arrow[r,hook] & \mf g \arrow[r,"\chi"'] & \td/S_d
\end{tikzcd}
\end{equation}
The upper right arrow records the eigenvalues by which $x$ acts on the successive lines $F_i/F_{i-1}$. The map $\chi$ records the same eigenvalues without their ordering. The zero fibres of these two horizontal maps give the left column in \eqref{eq:springer_diagram}.  %

Fix a partition $\lambda=(\lambda_1,\ldots,\lambda_k)$ of $d$ and let $x$ lie in the nilpotent orbit $\mc{O}(\lambda)$ of Jordan type $\lambda$. Write $\widetilde{\mf{g}}^x=p^{-1}(x)$ for the Springer fibre over $x$. We identify it with the variety of full flags $F_\bullet$ such that $xF_i\subseteq F_{i-1}$ for all $i\geq 1$. It is projective and equidimensional, of dimension
\begin{equation}\label{eq:springer-fibre-dimension}
    d_\lambda=\dim_\C\mc{F}-\tfrac12\dim_\C\mc{O}(\lambda)
    =\sum_{i=1}^k(i-1)\lambda_i
\end{equation}
by \cite{Steinberg76,Spaltenstein77}.

Springer constructed a graded Weyl group action on the cohomology of each Springer fibre \cite{Springer76,Springer78}. %
We use the normalization that differs from Springer's original construction by tensoring with the sign representation \cite[\S1.5.3]{YunSpringer}, and take the dual action on homology in top degree $2d_\lambda$. In particular, a regular nilpotent element gives the trivial representation and the zero nilpotent element gives the sign representation. With this convention, the representation attached to $x$ has isomorphism class $S(\lambda)$; see 
\cite[Proposition~2.7]{HottaSpringer1977}, i.e.\
\begin{equation}
    \label{eq: Springer isomorphism}
    S(\lambda) \cong H_{2d_\lambda}(\widetilde{\mf{g}}^x).
\end{equation}
\subsubsection{Kazhdan--Lusztig's construction} \label{sec: Kazhdan-Lusztig's construction}

In \cite{KazhdanLusztig1980}, Kazhdan--Lusztig give a topological construction of the Springer action of the Weyl group on the homology of a Springer fibre. Their construction applies more generally to fixed-point loci of unipotent transformations of flag bundles. We briefly recall this general construction and apply it to a Springer fibre, the inverse image of a nilpotent orbit closure
and the Steinberg variety. These examples provide the geometric framework for the construction of the De Concini--Kazhdan basis discussed in \S\ref{sec: the De Concini--Kazhdan basis}.

Let $K$ be a reductive algebraic group, with Weyl group $W$ and simple reflections $S$ generating $W$.
Let $\mathcal{B}$ be the variety of Borel subgroups of $K$. %
Given a space $E$, consider the trivial $\mathcal{B}$-bundle
\begin{equation}
\label{eq: pi}
    \pi : \widehat{E} := E \times \mathcal{B} \twoheadrightarrow E.
\end{equation}
A map $\phi : \widehat{E} \to \widehat{E}$ is called a \emph{unipotent transformation} of $\pi$ if it preserves fibres of $\pi$, and if on each $\pi^{-1}(x) \cong \mathcal{B}$, the action of $\phi$ is given by some unipotent element $u \in K$.

For a simple reflection $s \in S$, let $P_s \subseteq K$ be the corresponding minimal parabolic subgroup, and $\mathcal{P}_s$ the variety of conjugates of $P_s$. Then we set
\begin{equation}
    \widehat{E}_s := E \times \mathcal{P}_s,
\end{equation}
and let $\pi_s : \widehat{E} \to \widehat{E}_s, \; \pi^s : \widehat{E}_s \to E$ be the natural projection maps, so that we have a commutative diagram:
\begin{equation}
\label{eq:springer-flag-projections}
\begin{tikzcd}[row sep=large, column sep=large]
    & \widehat{E}
        \arrow[dl, "\pi_s"']
        \arrow[dr, "\pi"] & \\
    \widehat{E}_s
        \arrow[rr, "\pi^s"'] & & E
\end{tikzcd}
\end{equation}

Then given a unipotent transformation $\phi: \widehat{E} \rightarrow \widehat{E}$ of $\pi$, we get a map $\phi' : \widehat{E}_s \to \widehat{E}_s$ which preserves fibres of $\pi^s$, and such that the following diagram commutes:
\[
\begin{tikzcd}[row sep=large, column sep=large]
    \widehat{E}
        \arrow[r, "\phi"]
        \arrow[d, "\pi_s"']
    & \widehat{E}
        \arrow[d, "\pi_s"] \\
    \widehat{E}_s
        \arrow[r, "\phi'"']
    & \widehat{E}_s
\end{tikzcd}
\]

Now we consider the invariant locus $\widehat{E}_s^{\phi'}$. Set
\begin{equation}
    E_{s, \phi'} :=
    \pi_s^{-1}\left(\widehat{E}_s^{\phi'}\right)
\end{equation} 
so that $\pi_s :
E_{s, \phi'} \longrightarrow
\widehat{E}_s^{\phi'}$ is a $\mathbb{P}^1$-bundle. We make a consistent choice of Riemannian metrics on the fibres, varying continuously with the base point and making each fibre isometric to the unit two-sphere \cite[\S2]{KazhdanLusztig1980}. We define $j : E_{s,\phi'} \to E_{s,\phi'}$ to act as the antipode on each $\mathbb{P}^1$-fibre. Note that we have $\widehat{E}^{\phi} \subseteq E_{s, \phi'}$, but $j$ does not necessarily preserve $\widehat{E}^{\phi}$. However, Kazhdan--Lusztig \cite[Equation (2.1)]{KazhdanLusztig1980} construct a proper homotopy equivalence
\[
    \alpha_s :
    \widehat{E}^{\phi}
    \longrightarrow
    \widehat{E}^{\phi}
\]
such that, for the inclusion $i : \widehat{E}^{\phi} \hookrightarrow E_{s, \phi'}$, we have
\[
    i \circ \alpha_s \simeq j \circ i,
\]
where $\simeq$ denotes proper homotopy. The proper homotopy class of $\alpha_s$ is independent of the neighbourhood of the fixed locus, the metric and the flow time chosen in the construction \cite[\S2]{KazhdanLusztig1980}. We therefore have an action
\[
    (\alpha_{s})_* :
    H_{\mathrm{top}}\left(\widehat{E}^{\phi}\right)
    \longrightarrow
    H_{\mathrm{top}}\left(\widehat{E}^{\phi}\right)
\]

for each $s \in S$. The operators $(\alpha_s)_*$ are involutive and satisfy the braid relations, so this gives a well-defined $W$-action on $H_{\mathrm{top}}\left(\widehat{E}^{\phi}\right)$ \cite[\S 4]{KazhdanLusztig1980}.

In Example~\ref{ex: orbital varieties} below we will restrict the fixed locus over a nilpotent orbit closure to the open orbit. For this we use the following compatibility with localization \cite[(2.2)]{KazhdanLusztig1980}.
Write $Z=\widehat E^{\phi}$, let $D$ be the fixed locus over a closed subset of the base space $E$, and put $U=Z\setminus D$. Write $i_D:D\hookrightarrow Z$ and $j_U:U\hookrightarrow Z$ for the inclusions. The top degree proper pushforward and restriction maps commute with the reflection operators:
\begin{equation}\label{eq:springer-localization}
\begin{tikzcd}[column sep=large,row sep=large]
 H_{2d_Z}(D) \arrow[r,"(i_D)_*"] \arrow[d,"(\alpha_s)_*"'] & H_{2d_Z}(Z) \arrow[r,"j_U^*"] \arrow[d,"(\alpha_s)_*"'] & H_{2d_Z}(U) \arrow[d,"(\alpha_s)_*"]\\
 H_{2d_Z}(D) \arrow[r,"(i_D)_*"'] & H_{2d_Z}(Z) \arrow[r,"j_U^*"'] & H_{2d_Z}(U).
\end{tikzcd}
\end{equation}

\begin{example} \label{ex: Springer fibre}\label{thm:springer-specht}
Take $K=G$ and $E=\{\opn{pt}\}$. Then $\widehat{E}=\mc{F}$, which we identify with the variety of Borel subgroups of $G$ via the stabiliser of a flag. %
In this case \eqref{eq:springer-flag-projections} becomes
\[
\begin{tikzcd}[row sep=large, column sep=large]
    & \mathcal{F}
        \arrow[dl, "\pi_s"']
        \arrow[dr, "\pi"] & \\
    \mathcal{P}_s
        \arrow[rr, "\pi^s"'] & & \{\mathrm{pt}\}
\end{tikzcd}
\]
for any $s \in S$. Given $x \in \mathcal N$, let $\lambda$ be its Jordan type. We set $u_x := x + \opn{id}$, so that $u_x$ is unipotent. We set $\phi(B') := u_xB'u_x^{-1}$ for each Borel subgroup $B'\in\mc{F}$. Then we have $\widehat{E}^{\phi} = \widetilde{\mathfrak{g}}^x$, the Springer fibre over $x$. The induced action on $H_{2d_{\lambda}}(\widetilde{\mathfrak{g}}^x)$ is the topological realization of the Springer representation with the convention as in \eqref{eq: Springer isomorphism} \cite[Appendix]{Hotta1984}.

\end{example}

\begin{example}\label{ex: orbital varieties}
Take $K=G$ and $E=\overline{\mc O(\lambda)}$. We can identify the nilpotent orbit $\mc O(\lambda)$ with the corresponding unipotent conjugacy class via the map $y\mapsto 1+y$. On the flag bundle $\widehat E=E\times\mc F$, the resulting unipotent transformation is given by
\[
    \phi(y,F_\bullet)=(y,(1+y)F_\bullet).
\]
Its fixed locus is $Z=\widehat{E}^\phi=p^{-1}(E)$, where $p$ denotes the map in \eqref{eq:grothendieck-springer-alteration}. %
For $x\in \mc O(\lambda)$, the fibre of $Z\to E$ over $x$ is precisely the Springer fibre $\widetilde{\mathfrak{g}}^x$.

\end{example}
We now compare the component classes in Examples~\ref{ex: Springer fibre} and~\ref{ex: orbital varieties}. Using the notation of Example~\ref{ex: orbital varieties} above,  set 
$$U=p^{-1}(\mc O(\lambda)), \hspace{3mm} D=Z\setminus U, \hspace{3mm} j_U:U\hookrightarrow Z.$$
 For an irreducible component $M$ of the Springer fibre $\widetilde{\mf g}^{\,x}$, put
\[
 U_M=\bigl\{(gxg^{-1},gF_\bullet)\mid g\in G,\ F_\bullet\in M\bigr\}\subseteq U
\]
and write $\overline{U_M}$ for its closure in $Z$. The following is stated in \cite{DeConciniKazhdan1981} without proof.

\begin{proposition}
\label{prop:springer-orbit-closure}
The composite
\[
 \begin{array}{ccccc}
 H_{\mathrm{top}}(Z) & \xrightarrow{\ j_U^*\ } &
 H_{\mathrm{top}}(U) & \xrightarrow{\ \sim\ } &
 H_{\mathrm{top}}(\widetilde{\mf g}^{\,x})\\
 {[\overline{U_M}]} & \longmapsto & [U_M] & \longmapsto & [M]
 \end{array}
\]
is an $S_d$-equivariant isomorphism.
\end{proposition}

\begin{proof}
\emph{(1) Both maps are isomorphisms.}
The bundle $U\simeq G\times^H\widetilde{\mf g}^{\,x}$ over $\mc O(\lambda)$, where $H=Z_G(x)$, is Zariski locally trivial.
Here we use that $H$ is connected: it preserves each irreducible component $M$ of the fibre. Thus the component $gM$ over $gxg^{-1}$ is independent of the choice of $g$, since any other choice is of the form $gh$ with $h\in H$. Thus $U_M=G\times^H M$ is closed in $U$ and irreducible of dimension $\dim \mc O(\lambda)+d_\lambda$. These are exactly the irreducible components of $U$. Thus the second map, $[U_M]\mapsto[M]$, takes one component basis bijectively to the other. See also \cite[\S5, Case~(ii)]{Hotta83} for the comparison over the open orbit and \cite[Appendix~B.1(c), p.~61]{BorhoBrylinski1985} for the map on component classes.

We next show that $\dim D<\dim U$. Let $\mc O(\mu)$ be a nilpotent orbit in $\overline{\mc O(\lambda)}\setminus \mc O(\lambda)$. Then $\dim\mc O(\mu)<\dim\mc O(\lambda)$ since $\mc O(\mu)$ lies in the proper closed subset $\overline{\mc O(\lambda)}\setminus \mc O(\lambda)$ of the irreducible variety $\overline{\mc O(\lambda)}$. By \eqref{eq:springer-fibre-dimension},
\[
 \dim p^{-1}(\mc O(\mu))
 =\dim\mc F+\tfrac12\dim\mc O(\mu)
 <\dim\mc F+\tfrac12\dim\mc O(\lambda)=\dim U.
\]
There are finitely many such orbits. Thus $\dim D< \dim U =\dim Z (=d_{\mc O(\lambda)}+d_\lambda)$ and in the long exact sequence \eqref{eq: long exact sequence in BM homology} relative to $D\hookrightarrow Z\hookleftarrow U$
\[
 H_{2d_U}(D)\longrightarrow H_{2d_U}(Z)
 \xrightarrow{\ j_U^*\ }H_{2d_U}(U)\longrightarrow H_{2d_U-1}(D)
\]
the outer groups vanish. Hence $j_U^*$ is an isomorphism sending $[\overline{U_M}]$ to $[U_M]$.

\emph{(2) Both maps are $S_d$-equivariant.}
By \eqref{eq:springer-localization}, $j_U^*$ intertwines the operators $(\alpha_s)_*$ on the top homology of $Z$ and of $U$.
For the second map, choose a Zariski open neighbourhood $V$ of $x$ in $\mc O(\lambda)$ on which the orbit map $G\to\mc O(\lambda)$, $g\mapsto gxg^{-1}$, admits a section. This section allows us to  identify $p^{-1}(V)$ with $V\times \spf$ and identifies the action of $1+y$ over each $y\in V$ with the action of $1+x$ over $x$. 
We may therefore use the same auxiliary choices in every fibre over $V$. With these choices the reflection map is $\mathrm{id}_V\times\alpha_s(x)$. By independence of choices \cite[\S2]{KazhdanLusztig1980}, this map induces the given reflection operator on homology. Restriction from $U$ to $p^{-1}(V)$ commutes with $(\alpha_s)_*$ by \eqref{eq:springer-localization} and takes $[U_M]$ to $[V]\times[M]$. The top-degree K\"unneth isomorphism $[V]\times\xi\mapsto\xi$ intertwines $\mathrm{id}_V\times\alpha_s(x)$ with $\alpha_s(x)$ on homology. Thus the second map also commutes with $(\alpha_s)_*$.
\end{proof}

\begin{example} \label{ex: Steinberg variety}
Take $K = G \times G$, so that the flag variety $\mathcal{B}$ of $K$ is $\mathcal{F} \times \mathcal{F}$ and the Weyl group $W$ is $S_d \times S_d$. We will restrict our attention to the action of the left copy of $S_d$. Let $E = \mathcal{N}$, so that $\widehat{E} = \mathcal{N} \times \mathcal{F} \times \mathcal{F}$. Let $s=(i,i+1)$ be a simple reflection of $S_d$. For $(s,1)$ the projection $\pi_s$ forgets the $i$th step of the first flag. Thus \eqref{eq:springer-flag-projections} becomes the following diagram.
\[
\begin{tikzcd}[row sep=large, column sep=large]
    & \mathcal{N} \times \mathcal{F} \times \mathcal{F}
        \arrow[dl, "\pi_s"']
        \arrow[dr, "\pi"] & \\
    \mathcal{N} \times \mathcal{P}_s \times \mathcal{F}
        \arrow[rr, "\pi^s"'] & &
    \mathcal{N} \times \{\mathrm{pt}\} \times \{\mathrm{pt}\}
\end{tikzcd}
\]
Set
\[
    \phi(x,B_1,B_2)
    := (x,u_xB_1u_x^{-1},u_xB_2u_x^{-1}),
\]
so that $\mathrm{St}
    := \left(
        \mathcal{N} \times \mathcal{F} \times \mathcal{F}
    \right)^{\phi}$ is the Steinberg variety. Note that we have 
\[
    \St = \{(x, B_1, B_2) \in \mathcal{N} \times \mathcal{F} \times \mathcal{F} \mid u_x \in B_1 \cap B_2\}.
\]
Equivalently, we can write the Steinberg variety as a fibre product $\St=T^*\mc{F}\times_{\mc{N}}T^*\mc{F}$, where both maps to $\mc N$ are given by the Springer resolution.  Its components all have dimension $N=2\dim_\C\mc{F}$  \cite{Steinberg76}, and the set
$\operatorname{Irr}(\St)$ of components of $\mathrm{St}$ is in bijection with $S_d$ \cite[Corollary 3.3.5]{CG97}. Hence, we can write $\opn{Irr}(\St) = \{X_w \mid w \in S_d\}$.
More precisely, $X_w$ is the closure in $\St$ of the locus of triples $(x,B_1,B_2)$ for which the ordered pair of flags $(B_1,B_2)$ has relative position $w$. In fact, we have an isomorphism of $S_d$-modules $\C[S_d] \xrightarrow{\sim} H_{2N}(\mathrm{St})$ given by $w \mapsto w \cdot [X_e]$ \cite[\S 5]{KazhdanLusztig1980} so that the components $\{X_w \; | \; w \in S_d\}$ of $\mathrm{St}$ give a basis of the regular representation $\C[S_d]$. We call this the \textit{Steinberg basis} of $\C[S_d]$. 
    In \cite[\S 7]{KazhdanLusztig1980}, Kazhdan--Lusztig give the following partial formula for the action of $S_d$ on this basis.
\begin{equation} \label{eq:action-on-steinberg-basis}
    (\alpha_s)_*([X_w]) = 
    \begin{cases}
    -[X_w], & sw < w, \\
    [X_w] + [X_{sw}]
    + \displaystyle\sum_{\substack{y < w \\ sy < y}}
    \delta(y,w)[X_y], & sw > w,
    \end{cases}
\end{equation}
where $\delta(y, w)$ are certain non-negative integers. %
\end{example}

More generally, for the component bases in the examples above, the action of $(\alpha_s)_*$ can be described using the fibres of $\pi_s$. Let $C \subseteq \widehat{E}^{\phi}$ be a top-dimensional irreducible component, and take the projection map $\pi_s : \widehat{E} \longrightarrow \widehat{E}_s.$ Take a generic point $x \in \pi_s(C)$. We say that $C$ is \emph{vertical} with respect to $s$ if $\pi_s^{-1}(x) \cap C \cong \mathbb{P}^1.$
We say that $C$ is \emph{horizontal} with respect to $s$ if $\pi_s^{-1}(x) \cap C \cong \{\mathrm{pt}\}.$
Then De Concini--Kazhdan give the following formula \cite[\S 1]{DeConciniKazhdan1981}
\begin{equation} \label{vertical horizontal}
    s([C]) =
    \begin{cases}
        -[C],
        & \text{if } C \text{ is vertical}, \\[6pt]
        [C] + \displaystyle\sum_{C'} n(C,C')[C'],
        & \text{if } C \text{ is horizontal},
    \end{cases}
\end{equation}
for certain non-negative integers $n(C,C')$, where the sum runs over vertical components. For a further description of $n(C,C')$ in the Springer fibre case (Example~\ref{ex: Springer fibre}); see Hotta \cite{Hotta81}.

\subsubsection{Lusztig's sheaf theoretic construction}
\label{sec: the sheaf form of the action}
One can also understand the Springer action using sheaf theory, following an idea of Lusztig \cite{Lusztig1981}. Consider the following diagram:
\begin{equation}
    \label{eq: diagram for sheaf theoretic Springer theory}
    \begin{tikzcd}        
    \mf{t}^{\mathrm{rs}}\ar[d,"s",swap] & \wt{\mf{g}}^{\mathrm{rs}} \ar[l,"\wt{\chi}",swap] \ar[d,"p"] \ar[r,hook,"\wt{i}"] & \wt{\mf{g}} \ar[d,"p"] \\
    \mf{t}^{\mathrm{rs}}/S_d & \mf{g}^{\mathrm{rs}} \ar[l,"\chi"] \ar[r,hook,"i",swap] & \mf{g}
    \end{tikzcd}
\end{equation}
where $\mf{t}^{\mathrm{rs}}=\C^d\setminus\bigcup_{i<j} \{z_i=z_j\}$ is the subset of $\mf{t}$ consisting of regular semisimple diagonal matrices, and we still denote by $p$ the pullback of this map over $\mf{g}^{\mathrm{rs}}$. Because the left square is cartesian, the middle vertical map is a Galois cover with group $S_d$. In other words, a flag over $x\in \mf{g}^{\mathrm{rs}}$ is determined by an ordering $(L_1,\ldots,L_d)$ of its eigenlines, with $F_i=L_1\oplus\cdots\oplus L_i$, and $S_d$ permutes these orderings. 

The shifted (proper) pushforward of the constant sheaf
\begin{equation}
    \label{eq:springer-grothendieck-sheaf}
    \mc{G}=p_*\underline{\C}_{\widetilde{\mf{g}}}[d^2]
\end{equation}
is a perverse sheaf on $\mf{g}$ called the \textit{Grothendieck sheaf}. Since $p$ is a finite covering map over $\mf{g}^{\mathrm{rs}}$, the sheaf $\mc{L}:=p_*\ul{\C}_{\wt{\mf{g}}^{\mathrm{rs}}}$ is a local system on $\mf{g}^{\mathrm{rs}}$. Since $p$ is small the Grothendieck sheaf is the corresponding intersection cohomology sheaf $\mc{G}=\mc{IC}(\mf{g}^{\mathrm{rs}},\mc{L})$, by \S\ref{sec: small and semismall maps}. Recall from \S\ref{sec: monodromy and Galois covers} that the group $S_d$ of deck transformations acts on $\mc L$, and \eqref{eq: extension of monodromy to IC} extends this action uniquely to $\mc G$. 

Now let $x\in \mc{O}(\lambda)$ be a nilpotent element and consider the diagram:
\begin{equation}
    \label{eq: diagram with Springer fibre}
    \begin{tikzcd}
        \spf \ar[r,hook,"\wt{i}_x"] \ar[d,"a"] & \wt{\mf{g}} \ar[d,"p"] \\
        \{x\} \ar[r,hook,"i_x"] & \mf{g}
    \end{tikzcd}
\end{equation}
The $!$-stalk $i_x^!\mc{G}$ recovers the Borel--Moore homology $H_\bullet(\spf)$. More precisely, by base change and \eqref{eq: sheaf theoretic description of BM homology}, we get:
\begin{equation}
    H^{d^2-k}(i_x^!\mc{G})=H^{d^2-k}(a_* \wt{i}_x^! \ul{\C}_{\wt{\mf g}}[d^2])=H^{d^2-k}(a_*\omega_{\spf}[-d^2])=H^{-k}(a_*\omega_{\spf})=H_k(\spf).
\end{equation}
The resulting action agrees with the Springer action in \eqref{eq: Springer isomorphism} \cite[Appendix]{Hotta1984}.

\section{Proof of Theorem~\ref{thm: main theorem}}
\label{sec: Proof of main theorem} 
\subsection{The De Concini--Kazhdan basis}
\label{sec: the De Concini--Kazhdan basis}

In this section we recall the construction of the De Concini--Kazhdan basis \cite{DeConciniKazhdan1981} of an irreducible $\GL_n(\C)$-module $V(\lambda)$, for a partition $\lambda \vdash d$ with $\ell(\lambda) \leq n$. As in \S \ref{sec: Schur--Weyl duality}, let $\mathbb{E} := \C^n$, with standard basis $\{e_1, ..., e_n\}$. We will first define a basis of $\E^{\otimes d}$. Then, to produce a basis of $V(\lambda)$, we will construct a filtration of $\E^{\otimes d}$ in which $V(\lambda)$ appears as a subquotient, and such that the basis of $\E^{\otimes d}$ descends to a basis of $V(\lambda)$. This filtration will be given by first constructing a filtration on $\C[S_d]$, and then pushing this forward to the weight spaces $\C[S_d]_{S_{\underline{d}}}$ of $\E^{\otimes d}$.

\subsubsection{Basis of $\E^{\otimes d}$} \label{subsection: Basis of E^d} Let $V(\lambda)$ be the irreducible $\GL_n(\mathbb{C})$-module corresponding to $\lambda\vdash d$ for some $d$,  so that $V(\lambda)$
appears as a direct summand of $\E^{\otimes d}$. Recall that by \eqref{eq: weight spaces of Shur-Weyl duality tensor product}, we have 
\[
\begin{aligned}
    (\E^{\otimes d})_{\underline{d}}
    &= \left(
        e_1^{\otimes d_1}
        \otimes \cdots \otimes
        e_n^{\otimes d_n}
    \right) \cdot \C[S_d] \\
    &\cong \mathbb{C}[S_d]_{S_{\underline{d}}},
\end{aligned}
\]

where $S_{\underline{d}} := S_{d_1} \times \cdots \times S_{d_n}.$
Thus we have
\[
    \E^{\otimes d}
    \cong
    \bigoplus_{\underline{d} \in \mathcal{P}_{n,d}}
    (\E^{\otimes d})_{\underline{d}}
    \cong
    \bigoplus_{\underline{d} \in \mathcal{P}_{n,d}}
    \mathbb{C}[S_d]_{S_{\underline{d}}}.
\]

Now we consider what happens to the Steinberg basis
$\{[X_w] \mid w \in S_d\}$
under the quotient map 
\begin{equation} \label{eq: Psi_d}
    \Psi_{\underline{d}} :
    \mathbb{C}[S_d]
    \longrightarrow
    \mathbb{C}[S_d]_{S_{\underline{d}}}.
\end{equation}
Recall the notion of basis compatible with a quotient from \S\ref{sec: Invariants and coinvariants}. 
\begin{lemma}[{\cite[Lemma 1.2]{DeConciniKazhdan1981}}] \label{lem: kernel}
    The kernel of $\Psi_{\underline{d}}$ is spanned by
    the classes $[X_w]$ such that there exists
    a simple reflection $s \in S_{\underline{d}}$ 
    for which
    \[
        s([X_w]) = -[X_w].
    \]
\end{lemma}

Therefore, the Steinberg basis of $\C[S_d]$ is compatible with the quotient $\Psi_{\ul d}$ and gives a basis of $\C[S_d]_{S_{\underline{d}}}$. Summing over all $\underline{d} \in \mathcal{P}_{n, d}$ gives a basis of $\E^{\otimes d} \cong \bigoplus_{\underline{d}} \C[S_d]_{S_{\underline{d}}}$.

\subsubsection{Filtration on $\C[S_d]$} \label{subsection : Filtration on C[S_d]} 

Our goal is to use the basis for $\E^{\otimes d}$ constructed in \S\ref{subsection: Basis of E^d} to construct a basis of the irreducible
$\GL_n(\mathbb{C})$-module
$V(\lambda)$. The module $V(\lambda)$ appears as a direct summand of $\E^{\otimes d}$. However, this summand is not necessarily spanned by a subset of the basis of $\E^{\otimes d}$ we have constructed.
Instead, we will construct a filtration of $\E^{\otimes d}$
whose subquotients are irreducible $\GL_n(\C)$-modules (including $V(\lambda)$),
and which behaves well with respect to the basis
we have constructed. To that end, we will first construct a preorder %
on components
$\{X_w \mid w \in S_d\}$ of the Steinberg variety $\St$, which will give us a filtration
on $\mathbb{C}[S_d]$. We will then push this filtration forward along the maps \(\Psi_{\underline{d}} :
    \mathbb{C}[S_d]
    \longrightarrow
    \mathbb{C}[S_d]_{S_{\underline{d}}}\) to produce a filtration on
\[
    \E^{\otimes d}
    \cong
    \bigoplus_{\underline{d} \in \mathcal{P}_{n,d}}
    \mathbb{C}[S_d]_{S_{\underline{d}}}.
\]

\noindent Recall from Example \ref{ex: Steinberg variety} the Steinberg variety 
\[
    \St = \{(x, B_1, B_2) \in \mathcal{N} \times \mathcal{F} \times \mathcal{F} \mid u_x \in B_1 \cap B_2\}.
\]
Let 
\begin{equation} \label{eq: pi_1}
    \pi_1 : \mathcal{N} \times \mathcal{F} \times \mathcal{F}
\to \mathcal{N} \times \{\mathrm{pt}\} \times \mathcal{F}
\end{equation}
be the natural projection map. We use this to define a
preorder on the set $\operatorname{Irr}(\mathrm{St})$ as follows.

\begin{definition}
\label{def: preorder on steinberg components}
Given $X_1, X_2 \in \operatorname{Irr}(\mathrm{St})$,
we say that $X_1 \leq X_2$ iff
$\pi_1(X_1) \subseteq \pi_1(X_2)$.
Let $F$ be the set of equivalence classes under $\leq$,
so that $\leq$ induces a partial order on $F$.
For each $f \in F$, define
\begin{equation} \label{eq: L_f}
    \mathcal{L}_f :=
    \operatorname{Span}_{\mathbb{C}}
    \left\{
        [X_w] \;\middle|\;
        X_w \in f',\; f' \leq f
    \right\}
    \subseteq \mathbb{C}[S_d].
\end{equation}
\end{definition}

\begin{theorem}[{\cite[Theorem 2.3 i)]{DeConciniKazhdan1981}}]
\label{thm: Filtration}
The family of subspaces $\{\mathcal{L}_f\}_{f \in F}$
defines an $S_d$-stable filtration of $\mathbb{C}[S_d]$.
\end{theorem}

In fact, we will see that the subquotients of this filtration
are irreducible $S_d$-modules. To identify each irreducible subquotient,
we will investigate the fibres of the projection map $\pi_1$
in Equation \eqref{eq: pi_1}. 

In \cite{DeConciniKazhdan1981}, De Concini--Kazhdan define a map
\begin{equation} \label{eq: chi_2}
    \chi_2 :
    \operatorname{Irr}(\mathrm{St})
    \longrightarrow
    \bigcup_{x \in \mathcal{N}/G}
    \operatorname{Irr}(\widetilde{\mathfrak{g}}^x)
\end{equation}
as follows. Given $X \in \operatorname{Irr}(\mathrm{St})$, 
 take a generic point $p \in \pi_1(X)$. Say $p = (x,\mathrm{pt},B_2)$ for a Borel subgroup $B_2 \subset G$, so that $u_x \in B_2$. 
Then we have
\[
    \pi_1^{-1}(p) \cap \mathrm{St}
    \cong
    \left\{
        B_1 \in \mathcal{F}
        \;\middle|\;
        u_x \in B_1
    \right\}
    = \widetilde{\mathfrak{g}}^x.
\]

When we further intersect with $X$, we get that
$\pi_1^{-1}(p) \cap X$ is an irreducible component of
$\widetilde{\mathfrak{g}}^x$. We set $\chi_2(X)$ to be this component.

Note that given $X \in \opn{Irr}(\St)$, there is a unique orbit $\mathcal{O} \in \mathcal{N} / G$ such that $\opn{pr}_{\mathcal{N}}(X) = \overline{\mathcal{O}}$, for the projection 
\[
\opn{pr}_{\mathcal{N}}: \mathcal{N} \times \mc{F} \times \mc{F} \twoheadrightarrow \mathcal{N}.
\]
We set $\tau(X)$ to be this unique $\mathcal{O}$. By \cite[Lemma~2.1]{DeConciniKazhdan1981}, this $\tau$ is well-defined on each equivalence class $f \in F$ given in Definition \ref{def: preorder on steinberg components}, so that we have a map 
\begin{equation} \label{def: tau}
    \tau: F \rightarrow \mathcal{N} / G.
\end{equation}

\begin{theorem}[{\cite[Theorem 2.3 (ii)]{DeConciniKazhdan1981}}]
\label{thm: Specht modules}
    Recall the subspaces $\mathcal{L}_{f}$ of $\C[S_d]$ from \eqref{eq: L_f}. Set 
    \begin{equation} \label{def: M_f}
        \mathcal{M}_{f} := \mathcal{L}_{f} \Big/ \sum_{f' < f} \mathcal{L}_{f'},
    \end{equation}
    and let $\mu_f: \mathcal{L}_{f} \twoheadrightarrow \mathcal{M}_{f}$ be the quotient morphism. 
    Then we have an $S_d$-equivariant isomorphism
    \begin{equation} \label{eq: h isomorphism}
        h: \mathcal{M}_{f} \xrightarrow{\sim} H_{2d_\lambda}(\widetilde{\mathfrak{g}}^x),
    \end{equation}
    where $d_\lambda = \operatorname{dim}_{\C}(\widetilde{\mathfrak{g}}^x)$, and $x \in \tau(f)$, for $\tau$ given in \eqref{def: tau}. This isomorphism is given by $h(\mu_f[X]) = [\chi_2(X)]$, where $\chi_2$ is the map in \eqref{eq: chi_2}.
\end{theorem}

\begin{remark}
    In \cite[Theorem~2.3 (ii)]{DeConciniKazhdan1981}, the image of the isomorphism $h$ is given as the top Borel--Moore homology of the fixed locus $(\overline{O(\lambda)} \times \mathcal{F})^{\phi}$ discussed in Example \ref{ex: orbital varieties}. In Theorem \ref{thm: Specht modules} above, we are thus using the identification given in Proposition \ref{prop:springer-orbit-closure} to identify this image with $H_{2d_{\lambda}}(\wt{\mathfrak{g}}^x)$.
\end{remark}

\begin{remark}
\label{remark: subquotients in DCK filtration are Specht modules}
    The right-hand side of the above isomorphism \eqref{eq: h isomorphism} is a Specht module $S(\lambda)$ for some partition $\lambda$ of $d$, as described in Example \ref{ex: Springer fibre}. We therefore have a filtration $\{\mathcal{L}_{f}\}_{f \in F}$ of $\C[S_d]$ whose subquotients are Specht modules for $S_d$.
\end{remark}

\subsubsection{Defining the De Concini--Kazhdan basis} \label{subsection ; Defining the De Concini-Kazhdan basis} We have constructed a filtration on $\C[S_d]$ whose subquotients are Specht modules. We will now push this filtration forward to construct a filtration on $\E^{\otimes d}$ whose subquotients are irreducible $\GL_n(\C)$-modules. 

Recall the quotient map $\Psi_{\underline{d}}: \C[S_d] \twoheadrightarrow \C[S_d]_{S_{\underline{d}}}$ for $\underline{d} \in \mathcal{P}_{n, d}$. Given $f \in F$, we define 
\begin{equation}
    \mathcal{L}_{f}^{\underline{d}} := \Psi_{\underline{d}}(\mathcal{L}_{f}).
\end{equation}

Then by Lemma \ref{lem: kernel}, the non-zero images of the Steinberg basis elements under $\Psi_{\underline{d}}$ form a basis of $\C[S_d]_{S_{\underline{d}}}$. Moreover, $\{\mathcal{L}^{\underline{d}}_{f}\}_{f \in F}$ gives a filtration of $\C[S_d]_{S_{\underline{d}}}$, and each $\mathcal{L}^{\underline{d}}_{f}$ has a basis given by those basis elements which it contains.

Now, we set
\begin{equation} \label{def: W_f}
    \mathcal{W}_{f} :=
    \bigoplus_{\underline{d} \in \mathcal{P}_{n,d}}
    \mathcal{L}_{f}^{\underline{d}},
    \qquad
    \mathcal{N}_{f} :=
    \mathcal{W}_{f} \Big/
    \sum_{f' < f} \mathcal{W}_{f'}.
\end{equation}

\begin{theorem}[{\cite[Theorem 3.1 and Remark 3.3]{DeConciniKazhdan1981}}] \label{thm: GL_n filtration}
    \phantom{} %
    \begin{enumerate}
        \item[(i)] The family
        $\{\mathcal{W}_{f}\}_{f \in F}$
        defines a $\GL_n(\C)$-stable filtration
        of $\E^{\otimes d}$. 

        \item[(ii)] Each $\mathcal{N}_{f}$
        is either an irreducible $\GL_n(\C)$-module or zero. If the Specht module
        $\mathcal{M}_{f}$ defined in Theorem \ref{thm: Specht modules} is isomorphic to $S(\lambda)$, and if $\ell(\lambda) \leq n$, then $\mathcal{N}_f$ is isomorphic to the irreducible
        $\GL_n(\mathbb{C})$-module $V(\lambda)$.
    \end{enumerate}
\end{theorem}

We now define the De Concini--Kazhdan basis of the
irreducible $\GL_n(\mathbb{C})$-module $V(\lambda)$.

\begin{definition} \label{def: DCK basis}
    Given a partition $\lambda$ of $d$ with $\ell(\lambda) \leq n$, choose an equivalence class $f \in F$ such that $\mathcal{M}_f \cong S(\lambda)$, for $\mathcal{M}_f$ defined in \eqref{def: M_f}. By the discussion above Theorem \ref{thm: GL_n filtration} we have a basis for each
    $\mathcal{L}_{f}^{\underline{d}}$
    given by the projection of the Steinberg basis along
    \[
        \mathbb{C}[S_d]
        \longrightarrow
        \mathbb{C}[S_d]_{S_{\underline{d}}}.
    \]
This gives us a basis of
    \[
        \mathcal{W}_{f}
        =
        \bigoplus_{\underline{d} \in \mathcal{P}_{n,d}}
        \mathcal{L}_{f}^{\underline{d}},
    \]
    and thus a basis of
    \[
        V(\lambda)
        \cong \mathcal{N}_{f}
        =
        \mathcal{W}_{f} \Big/
        \sum_{f' < f} \mathcal{W}_{f'}.
    \]
    We call this the \emph{De Concini--Kazhdan basis}
    of $V(\lambda)$, and denote it by $\mathcal{B}_{\mathrm{DCK}}$.
\end{definition}

\begin{remark} \label{rem: DCK alternative construction}
    We can give an equivalent description of the De Concini--Kazhdan basis as follows. Since taking $S_{\underline d}$-coinvariants over $\C$ is exact, we have the following natural identification
$$\mathcal L_f^{\underline d} \Big/ \sum_{f'<f}\mathcal L_{f'}^{\underline d} \cong (\mathcal M_f)_{S_{\underline d}} \cong (H_{2d_\lambda}(\widetilde{\mathfrak{g}}^x))_{S_{\underline d}}  \cong (S(\lambda))_{S_{\underline d}} , $$ where $\mathcal{L}_f$ and $\mathcal{M}_f$ are defined in \eqref{eq: L_f} and \eqref{def: M_f} respectively, and the remaining isomorphisms are given in \eqref{eq: h isomorphism} and \eqref{eq: Springer isomorphism}. Then, recall that each $\mathcal{M}_f$ is a subquotient of a filtration on $\C[S_d]$, and inherits a basis from the Steinberg basis of $\C[S_d]$. Further, by Lemma \ref{lem: kernel}, this becomes a basis of $(\mathcal{M}_f)_{S_{\underline{d}}}$ after taking coinvariants. This is exactly the De Concini--Kazhdan basis of $V(\lambda)$ in weight $\underline{d}$. Since the isomorphism $h$ in \eqref{eq: h isomorphism} sends the basis of $\mathcal M_f$ inherited from the Steinberg basis to the Springer basis, the resulting basis in the coinvariants of Springer homology is independent of the choice of $f$ with 
$\mathcal M_f\cong S(\lambda)$. It is this formulation that we will refer to in \S \ref{sec: proof of equivalence of bases} when we prove the equivalence of bases.
\end{remark}

\subsection{The Braverman--Gaitsgory basis}
\label{sec: the Braverman--Gaitsgory basis}
We now pass to the construction of the second basis of our comparison.

\subsubsection{The big Spaltenstein varieties}
\label{sec: the big Spaltenstein varieties}

First we give a geometric description of the weight spaces of $V(\lambda)$.

Let $\mf{g}=\mf{gl}_d(\mathbb{C})$ be the Lie algebra of $G=\GL_d(\C)$. For $\underline{d}\in \mc{P}_{n,d}$, let $P_{\underline{d}}$ be the standard parabolic of shape $\underline{d}$ and $\mf{p}_{\underline{d}}$ be its Lie algebra. Consider the partial flag variety
\begin{equation}
\label{eq: partial flag variety}
    \mc{F}_{\underline{d}}:=\{F_\bullet=(\{0\}=F_0 \subseteq F_1\subseteq F_2\subseteq\dots\subseteq F_n = \mathbb{C}^d)\mid \dim F_i/F_{i-1} = d_i\}
\end{equation} 
corresponding to $\underline{d}$ and the space:
\begin{equation}
    \widetilde{\mathfrak{g}}_{\underline{d}}:=\{(x,F_\bullet)\in \mathfrak{g}\times \mc{F}_{\underline{d}}\mid xF_i\subset F_i\}\cong G \times^{P_{\underline{d}}} \mathfrak{p}_{\underline{d}}.
\end{equation}
This has a natural map $p_{\underline{d}}:\widetilde{\mathfrak{g}}_{\underline{d}}\to \mathfrak{g}$ that sends $(x,F_\bullet)$ to $x$.

Recall that the partition $\lambda\vdash d$ corresponds to an orbit $\mc{O}
(\lambda)$ in the nilpotent cone $\mc{N}\subset \mathfrak{g}$. Fix a nilpotent element $x\in \mc{O}(\lambda)$.
\begin{definition}\label{def: big spaltenstein}
The fibre
    $\bss:=p_{\underline{d}}^{-1}(x)\cong \{F_\bullet\in \mc{F}_{\underline{d}}\mid xF_i\subset F_i\}$ 
    is called the \textit{big Spaltenstein variety} associated to $x\in \mc{N}$  and $\underline{d}\in \mc{P}_{n,d}$.
\end{definition}

\begin{remark}
    Observe that if $n=d$ one can choose $\ul{d}=1^d=(1,1,\dots,1)$. For this choice $\wt{\mf{g}}_{\ul{d}}$ coincides with the Grothendieck--Springer alteration $\wt{\mf{g}}$ from \S \ref{sec: Springer theory beginnings} and, for any $x\in \mc{N}$, the big Spaltenstein variety $\bss$ coincides with the Springer fibre $\spf$.
\end{remark}
Now consider the union of all $n$-step flag varieties:
\begin{equation}
    \mc F_{n,d} := \bigsqcup_{\ul d \in \mc P_{n,d}} \mc F_{\ul d}.
\end{equation}
The $\widetilde{\mathfrak{g}}_{\underline{d}}$ form the connected components of the variety:
\begin{equation}
    \widetilde{\mathfrak{g}}_{n,d}:=\{(x,F_\bullet)\in \mathfrak{g}\times \mc{F}_{n,d}\mid xF_i\subset F_i\} = \bigsqcup_{\underline{d}\in \mc{P}_{n,d}} \widetilde{\mathfrak{g}}_{\underline{d}}.
\end{equation}
   
 Gluing the maps $p_{\underline{d}}$, one obtains the map $p_{n,d}:\widetilde{\mathfrak{g}}_{n,d}\to \mathfrak{g}$. %
 We denote by $\widetilde{\mf{g}}_{n,d}^x$ the fibre $p_{n,d}^{-1}(x)$ which is a disjoint union of big Spaltenstein varieties.

 The (possibly empty) set of irreducible components of $\bss$ of (complex) dimension $d_\lambda$ provides a basis for 
 the Borel--Moore homology $H_{2d_\lambda}(\bss)$. The following was proven by Hotta and Shimomura \cite{HottaShimomura1979} for $\GL_d(\C)$ and by Borho and MacPherson \cite{BorhoMacPherson1983} for any complex reductive group.
\begin{proposition} \label{prop: iso between coinvariants and Spaltenstein homology}
    For all $i$, there exists an isomorphism $H_{i}(\bss)\cong \big(H_{i}(\spf)\big)_{S_{\underline{d}}}$.
\end{proposition}
Taking $i=2d_{\lambda}$ and applying \eqref{eq: Springer isomorphism} and \eqref{eq: incarnation of irreducible}, one obtains:
\begin{equation}
    \label{eq: non-constructed isomorphism homology weight space}
   H_{2d_\lambda}(\bss)\cong \big( H_{2d_\lambda}(\spf)\big)_{S_{\ul{d}}} \cong V(\lambda)_{\underline{d}},
\end{equation}
and, taking sums over $\underline{d}\in \mc{P}_{n,d}$, one has
\begin{equation}
    \label{eq: non-constructed isomorphism homology module}
    V(\lambda)\cong 
    \bigoplus_{\underline{d}\in \mc{P}_{n,d}}H_{2d_\lambda}(\bss)= H_{2d_\lambda}(\widetilde{\mf{g}}_{n,d}^x).
\end{equation}

The existence of such an isomorphism alone is not enough to fix a basis of $V(\lambda)$. In other words, we need to choose an isomorphism to transfer the $\GL_n(\C)$ action to the right hand side. It is the work of Braverman and Gaitsgory \cite{BravermanGaitsgory1999}, which we will now recall, that provides such a choice.
\subsubsection{The construction of the Braverman--Gaitsgory basis}
\label{sec: the construction of the Braverman--Gaitsgory basis}
The complex dimension of $\mf{g}$ and of all the varieties $\widetilde{\mf{g}}$, $\widetilde{\mf{g}}_{\underline{d}}$ and $\widetilde{\mf{g}}_{n,d}$ is $d^2$.
Let $\mc{K}_{n,d}:=\underline{\mathbb{C}}_{\widetilde{\mf{g}}_{n,d}}[d^2]$ be the (perverse) shifted constant sheaf on $\widetilde{\mf{g}}_{n,d}$ and let $\mc{K}_{\underline{d}} = \underline{\mathbb{C}}_{\widetilde{\mf{g}}_{\underline{d}}}[d^2]$ be its restriction to $\widetilde{\mf{g}}_{\underline{d}}$. 
Hence, when pushing forward to $\mf{g}$ we get the decomposition:
\begin{equation}
    \label{eq: decomposition of sheaves K}(p_{n,d})_*\mc{K}_{n,d}=\bigoplus_{\underline{d}\in\mc{P}_{n,d}} (p_{\underline{d}})_* \mc{K}_{\underline{d}}.
\end{equation}
Recall from \S\ref{sec: Springer theory} that $p:\widetilde{\mf{g}}\to \mf{g}$ denotes the Grothendieck--Springer alteration and $\mc{G}=p_*(\underline{\mathbb{C}}_{\widetilde{\mf{g}}})[d^2]$ is the Grothendieck sheaf.

Now, for every $\underline{d}$, consider the natural map $\pi_{\underline{d}}:\widetilde{\mf{g}}\to \widetilde{\mf{g}}_{\underline{d}}$ which is proper. Because both spaces are smooth, we obtain, from \eqref{eq: dualising sheaf for smooth varieties} and \eqref{eq: morphism of dualising sheaves}, a morphism:
\begin{equation}\label{eq: map inducing pushforward in BM homology}
    (\pi_{\underline{d}})_*\underline{\mathbb{C}}_{\widetilde{\mf{g}}}[d^2]\xrightarrow{\sim}(\pi_{\underline{d}})_*\omega_{\widetilde{\mf{g}}}[-d^2]\overset{\nu_{\pi_{\ul{d}}}}{\longrightarrow} \omega_{\widetilde{\mf{g}}_{\underline{d}}}[-d^2]\xrightarrow{\sim} \underline{\mathbb{C}}_{\widetilde{\mf{g}}_{\underline{d}}}[d^2] = \mc{K}_{\underline{d}}.
\end{equation}
Now since $p_{\underline{d}}\circ \pi_{\underline{d}} = p$, one can apply the pushforward $(p_{\underline{d}})_*$ to obtain a map $\mc{G}\to (p_{\underline{d}})_*\mc{K}_{\underline{d}}$.
The following is a rephrasing of a key result of Braverman--Gaitsgory \cite[\S 2.6]{BravermanGaitsgory1999}. 

\begin{theorem}
    \label{thm: Braverman--Gaitsgory sheaf isomorphism}
    For all $\underline{d}$, there exists a unique isomorphism $g_{\underline{d}}:\mc{G}_{S_{\underline{d}}}\to (p_{\underline{d}})_*\mc{K}_{\underline{d}}$ making the following diagram commute:
    
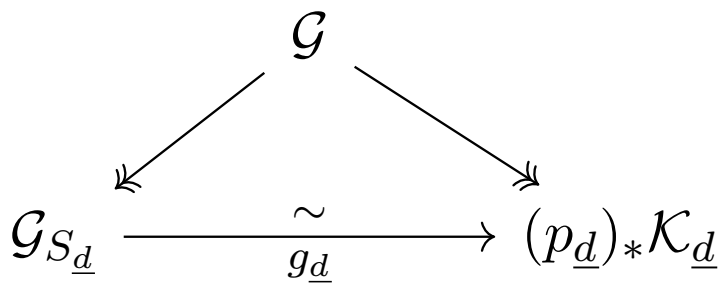
\begin{equation}
        \label{eq: triangle of sheaves}
    \begin{tikzcd}
       & \mc{G}\ar[dl,two heads]\ar[dr,two heads] & \\
            \mc{G}_{S_{\underline{d}}} \ar[rr,"\sim","g_{\underline{d}}" swap]& & (p_{\underline{d}})_*\mc{K}_{\underline{d}}
    \end{tikzcd}        
    \end{equation}
    In other words, the map $\mc{G}\to (p_{\underline{d}})_*\mc{K}_{\underline{d}}$ identifies with the quotient to $S_{\underline{d}}$-coinvariants.
\end{theorem}

\begin{proof}
    The maps $p$ and $p_{\underline{d}}$ are both small, hence $\mc{G}$ and $(p_{\underline{d}})_*\mc{K}_{\underline{d}}$ are IC-sheaves and are completely determined by their restriction to the regular semisimple locus $\mf{g}^{\mathrm{rs}}$. Hence it suffices to establish the above triangle over $\mf{g}^{\mathrm{rs}}$.
    Let $i:\mf{g}^{\mathrm{rs}}\hookrightarrow \mf{g}$ be inclusion and let $\widetilde{i}:\widetilde{\mf{g}}^{\mathrm{rs}}\hookrightarrow \widetilde{\mf{g}}$ and $\widetilde{i}_{\underline{d}}:\widetilde{\mf{g}}^{\mathrm{rs}}_{\underline{d}}\hookrightarrow \widetilde{\mf{g}}_{\underline{d}}$ be the corresponding preimages. 
    
    Consider $\mf{t}^{\mathrm{rs}}=\mathbb{C}^d\setminus\bigcup_{i<j}\{z_i=z_j\}$ from \S\ref{sec: the sheaf form of the action} and the free $S_d$-action permuting eigenvalues. Recall that $\chi:\mf{g}^{\mathrm{rs}}\to \mf{t}^{\mathrm{rs}}/S_d$ is the map assigning to any regular semisimple element the unordered set of its eigenvalues, and $\widetilde{\chi}: \widetilde{\mf{g}}^{\mathrm{rs}}\to \mf{t}^{\mathrm{rs}}$ is its lift assigning to $(x,F_\bullet)$ the sequence of eigenvalues of $x$ ordered by the complete flag $F_\bullet$. The map $\chi$ also has the partial lift $\widetilde{\chi}_{\underline{d}}:\widetilde{\mf{g}}^{\mathrm{rs}}_{\underline{d}}\to \mf{t}^{\mathrm{rs}}/S_{\underline{d}}$ that assigns to $(x,F_\bullet)$ the sequence of sets of eigenvalues of $x$ on the spaces $F_1, F_2/F_1,\dots, F_n/F_{n-1}$ that have dimensions $d_1,d_2,\dots, d_n$ respectively.
    These maps fit in the following diagram:
    
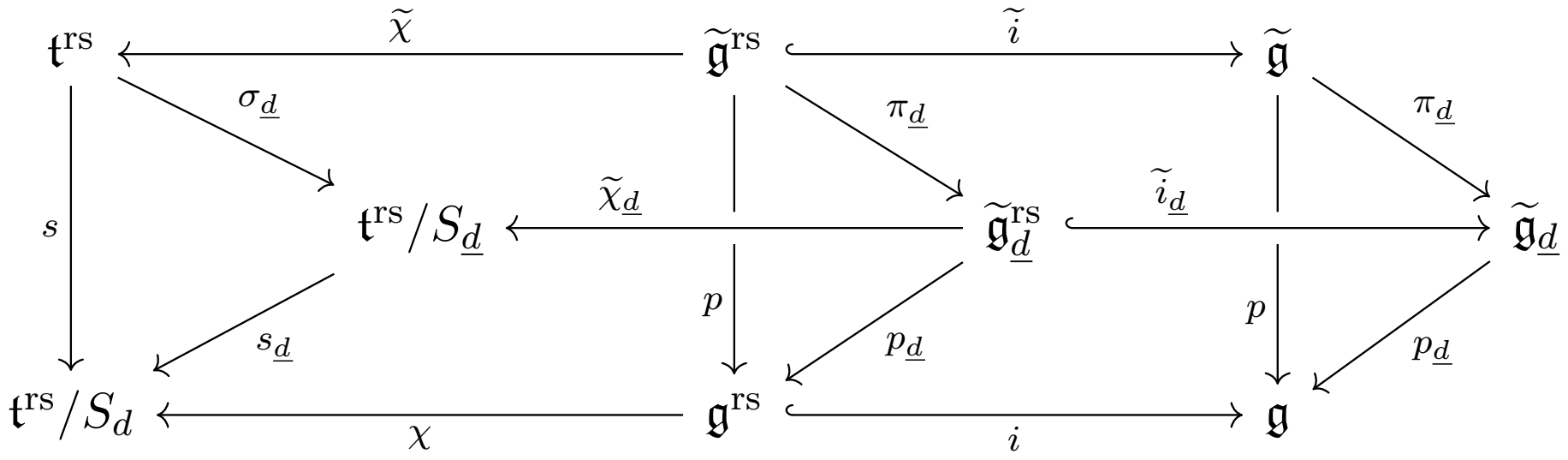
\begin{equation}
        \label{eq: diagram regular semisimple loci Springer fibre - Spaltenstein varieties}
        \begin{tikzcd}[column sep=large]
            \mf{t}^{\mathrm{rs}} \ar[dd,"s",swap] \ar[dr,"\sigma_{\underline{d}}"] &&
            \widetilde{\mf{g}}^{\mathrm{rs}} \ar[rr,hook,"\widetilde{i}"] \ar[rd,"\pi_{\underline{d}}"] \ar[dd,"p",swap,near end] \ar[ll,"\widetilde{\chi}",swap] && \widetilde{\mf{g}} \ar[rd,"\pi_{\underline{d}}"] \ar[dd,"p" near end,swap] & \\
            & \mf{t}^{\mathrm{rs}}/S_{\underline{d}}\ar[ld,"s_{\underline{d}}"]
            && \widetilde{\mf{g}}^{\mathrm{rs}}_{\underline{d}} \ar[rr,hook,crossing over,"\widetilde{i}_{\underline{d}}", near start] \ar[ld,"p_{\underline{d}}"]\ar[ll,crossing over,"\widetilde{\chi}_{\underline{d}}",near end,swap]&& \widetilde{\mf{g}}_{\underline{d}} \ar[ld,"p_{\underline{d}}"] \\
            \mf{t}^{\mathrm{rs}}/S_d
            && \mf{g}^{\mathrm{rs}} \ar[rr,hook,"i",swap]\ar[ll,"\chi"] && \mf{g} &
        \end{tikzcd}
    \end{equation}
    where $s,s_{\underline{d}},\sigma_{\underline{d}}$ are the quotient maps and, by abuse of notation, we still denoted by $p,p_{\underline{d}},\pi_{\underline{d}}$ the restrictions of these maps to the regular semisimple parts. 

    The left triangle of \eqref{eq: diagram regular semisimple loci Springer fibre - Spaltenstein varieties} %
    is of the form \eqref{eq: general setting for coinvariant sheaf} and because all the squares in the diagram are cartesian, the same is true for the middle triangle.
    Hence $p_*\underline{\mathbb{C}}_{\widetilde{\mf{g}}^{\mathrm{rs}}}\to (p_{\underline{d}})_* \underline{\mathbb{C}}_{\widetilde{\mf{g}}^{\mathrm{rs}}_{\underline{d}}}$ identifies with the quotient to coinvariants. By base change, this is, up to shift, the restriction of $\mc{G}\to (p_{\underline{d}})_*\mc{K}_{\underline{d}}$. %
\end{proof}
Let now $x\in \mc{O}(\lambda)$ and $\underline{d}\in \mc{P}_{n,d}$. The corresponding Springer fibre and Spaltenstein variety fit into the following commutative diagram, where all the squares are cartesian:
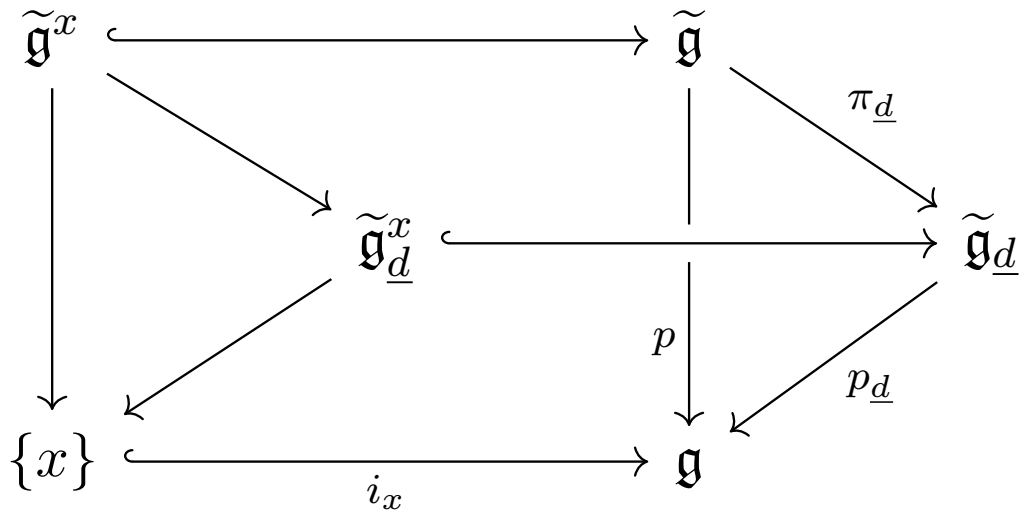
\begin{equation}
    \label{eq: diagram Springer fibre - Spaltenstein varieties}
    \begin{tikzcd}[column sep=large]
        \spf \ar[rr,hook] \ar[rd] \ar[dd] && \widetilde{\mf{g}} \ar[rd,"\pi_{\underline{d}}"] \ar[dd,"p" near end,swap] & \\
            & \bss \ar[rr,hook,crossing over] \ar[ld]&& \widetilde{\mf{g}}_{\underline{d}} \ar[ld,"p_{\underline{d}}"] \\
         \{x\} \ar[rr,hook,"i_x", swap] && \mf{g}
    \end{tikzcd}
\end{equation}
Taking $!$-stalks at $x$ in Theorem \ref{thm: Braverman--Gaitsgory sheaf isomorphism}, one obtains the following.
\begin{corollary} \label{cor: commuting triangle}
    \label{cor: isomorphism between coinvariants and homology of Spaltenstein}
    There is a unique isomorphism $g_{\underline{d}}:
    H_{2d_{\lambda}}(\spf)_{S_{\underline{d}}}\xrightarrow{\sim}H_{2d_\lambda}(\bss)$ such that the following triangle commutes:
    \begin{equation}
        \label{eq: triangle identifying springer coinvariants with big spaltenstein}
        \begin{tikzcd}
            & H_{2d_\lambda}(\spf)\ar[dl,two heads]\ar[dr,two heads] & \\
            H_{2d_\lambda}(\spf)_{S_{\underline{d}}} \ar[rr,"\sim","g_{\underline{d}}" swap]& & H_{2d_\lambda}(\bss)
        \end{tikzcd}
    \end{equation}
\end{corollary}

\begin{proof}
 Let $i_x:\{x\}\hookrightarrow \mf{g}$ be the inclusion of the point $x$ in $\mf{g}$. One obtains the result by applying $i_x^!$ to the diagram \eqref{eq: triangle of sheaves} from Theorem \ref{thm: Braverman--Gaitsgory sheaf isomorphism}. Indeed, the $S_d$ action on $\mc{G}$ is by sheaf automorphisms so taking $S_{\underline{d}}$-coinvariants commutes with $i_x^!$, that is $i_x^!\mc{G}_{S_{\underline{d}}}=(i_x^!\mc{G})_{S_{\underline{d}}}$. Then, by proper base change along the back square of \eqref{eq: diagram Springer fibre - Spaltenstein varieties}, we have $i_x^!\mc{G}=i_x^! p_* \underline{\mathbb{C}}_{\widetilde{\mf{g}}}[d^2]\xrightarrow{\sim} a_* i^! \underline{\mathbb{C}}_{\widetilde{\mf{g}}}[d^2]=a_* \omega_{\widetilde{\mf{g}}^x}[-d^2]$. Similarly, applying proper base change to the front bottom square of \eqref{eq: diagram Springer fibre - Spaltenstein varieties}, we get $i_x^!(p_{\underline{d}})_*\mc{K}_{\underline{d}}\xrightarrow{\sim}(a_{\underline{d}})_* \omega_{\bss}[-d^2]$. The result now follows from \eqref{eq: sheaf theoretic description of BM homology} and \eqref{eq: sheaf theoretic description of pushforward in BM homology}.
\end{proof}
This isomorphism allows us to incarnate $V(\lambda)$ in the combined Borel--Moore homology of the big Spaltenstein varieties and hence to use the basis given by their irreducible components. More precisely, taking the sum over $\underline{d}\in\mc{P}_{n,d}$ yields the isomorphism:
\begin{equation}
    \label{eq: isomorphism defining Braverman--Gaitsgory basis}
    \wt{g}:=\bigoplus_{\ul{d}\in\mc P_{n,d}} g_{\ul{d}}:\bigoplus_{\underline{d}\in\mc{P}_{n,d}}H_{2d_\lambda}(\spf)_{S_{\underline{d}}}\xrightarrow{\sim}\bigoplus_{\underline{d}\in \mc{P}_{n,d}}H_{2d_\lambda}(\bss)
\end{equation}
and, via \eqref{eq: incarnation of irreducible}, the left hand side is $\E^{\otimes d}\otimes_{\C[S_d]} H_{2d_\lambda}(\spf)\cong V(\lambda)$.
Hence using $\wt{g}$ we can transfer the $\GL_n(\C)$ action to $\bigoplus_{\ul{d}} H_{2d_\lambda}(\bss)$.
\begin{definition}
\label{def: BG basis}
The basis of $V(\lambda)\cong \bigoplus_{\ul{d}} H_{2d_\lambda}(\bss)$ consisting of the fundamental classes of the $d_\lambda$-dimensional irreducible components of the big Spaltenstein varieties is the \textit{Braverman--Gaitsgory basis} and we denote it by $\mc{B}_{\mathrm{BG}}$.    
\end{definition}
\begin{remark}
    It follows from Theorem \ref{thm: Braverman--Gaitsgory sheaf isomorphism} that the composition $\mc{G}^{S_{\underline{d}}}\hookrightarrow \mc{G} \to (p_{\underline{d}})_* \mc{K}_{\underline{d}}$ is an isomorphism. Summing over $\underline{d}\in \mc{P}_{n,d}$ one obtains an isomorphism:
    \begin{equation}
        \label{eq: BG sheaf isomorphism}
        (\underline{\mathbb{E}}^{\otimes d}\otimes_{\C} \mc G)^{S_d}\xrightarrow{\sim} (p_{n,d})_*\mc{K}_{n,d},
    \end{equation}
    where $\ul{\E}$ is the constant sheaf on $\mf g$ corresponding to $\E$.
    This is the original phrasing of Braverman--Gaitsgory.
 Taking $!$-stalks at $x$ one obtains the isomorphism:
    \[
        \big( \mathbb{E}^{\otimes d} \otimes H_{2d_\lambda} ( \spf )\big)^{S_d} \xrightarrow{\sim}\bigoplus_{\underline{d}\in \mc{P}_{n,d}}H_{2d_\lambda}(\bss)
    \]
    We preferred the coinvariant version of the result, for better comparison with the De Concini-Kazhdan construction.
\end{remark}

\subsection{Proof of equivalence of bases} \label{sec: proof of equivalence of bases}

To establish the equivalence of $\mc{B}_{\mathrm{DCK}}$ and $\mc{B}_{\mathrm{BG}}$, we write down a $\GL_n(\C)$-equivariant map sending one to the other. 

\subsubsection{Map from $\mathcal{B}_{\mathrm{DCK}}$ to $\mathcal{B}_{\mathrm{BG}}$} \label{sec: Map from B_dCK to B_BG}

In this section we describe a map from $\mathcal{B}_{\mathrm{DCK}}$ to $\mathcal{B}_{\mathrm{BG}}$. In the following section \S\ref{sec: GL_n(C) equivariance}, we prove that this map is $\GL_n(\C)$-equivariant.

First, recall from Remark \ref{rem: DCK alternative construction} that the De Concini--Kazhdan basis is the basis of
\[
 \bigoplus_{\underline{d} \in \mathcal{P}_{n, d}} (\mathcal{M}_f)_{S_{\underline{d}}} 
\]
inherited from the Steinberg basis of $\C[S_d]$.
Moreover, Theorem \ref{thm: Specht modules} gives us an isomorphism $h : \mathcal{M}_f \xrightarrow{\sim}
H_{2d_\lambda}(\widetilde{\mathfrak{g}}^x)$, which sends Steinberg basis elements to the component basis of $H_{2d_\lambda}(\widetilde{\mathfrak{g}}^x)$. This  descends to an isomorphism $h_{\underline{d}}$ on $S_{\underline{d}}$-coinvariants, as in the following commuting diagram.
\begin{equation}\label{diagram: coinvariants}
\begin{tikzcd}[column sep=large, row sep=large]
\mathcal{M}_{f}
  \arrow[r, "h", "\sim"']
  \arrow[d, two heads]
&
H_{2d_\lambda}\!\left(\widetilde{\mathfrak{g}}^x\right)
  \arrow[d, two heads]
\\
\left(\mathcal{M}_{f}\right)_{S_{\underline{d}}}
  \arrow[r, "h_{\underline{d}}", "\sim"']
&
H_{2d_\lambda}\!\left(\widetilde{\mathfrak{g}}^x\right)_{S_{\underline{d}}}
\end{tikzcd}
\end{equation}

\noindent By Corollary \ref{cor: commuting triangle}, we can extend the above to a commuting diagram 

\begin{equation}\label{diagram: extend coinvariants}
\begin{tikzcd}[column sep=large, row sep=large]
\mathcal{M}_{f}
  \arrow[r, "h", "\sim"']
  \arrow[d, two heads]
&
H_{2d_\lambda}\!\left(\widetilde{\mathfrak{g}}^x\right)
  \arrow[d, two heads]
  \arrow[dr, two heads, "{(\pi_{\underline{d}})_*}"]
&
\\
\left(\mathcal{M}_{f}\right)_{S_{\underline{d}}}
  \arrow[r, "h_{\underline{d}}", "\sim"']
&
H_{2d_\lambda}\!\left(\widetilde{\mathfrak{g}}^x\right)_{S_{\underline{d}}}
  \arrow[r, "g_{\underline{d}}", "\sim"']
&
H_{2d_\lambda}(\widetilde{\mathfrak{g}}_{\underline{d}}^x)
\end{tikzcd}
\end{equation}
\noindent where $g_{\underline{d}}$ is the unique isomorphism making the diagram commute. Note here that the $S_d$ action on $H_{2d_{\lambda}}(\wt{\mathfrak{g}}^x)$ in Corollary \ref{cor: commuting triangle} is the action induced from the Grothendieck sheaf $\mathcal{G}$, as described in Section \ref{sec: the sheaf form of the action}. Once again, by \cite[Appendix]{Hotta1984}, this action agrees with the Springer action on $H_{2d_{\lambda}}(\wt{\mathfrak{g}}^x)$, so that the middle vertical map in \eqref{diagram: extend coinvariants} is well-defined.

The bases $\mathcal{B}_{\mathrm{DCK}}$ and $\mathcal{B}_{\mathrm{BG}}$ live in $(\mathcal{M}_f)_{S_{\underline{d}}}$ and $H_{2d_{\lambda}}(\widetilde{\mathfrak{g}}_{\underline{d}}^x)$ respectively (after summing over $\underline{d}$). We want to show that the isomorphism $\Theta_{\underline{d}} := g_{\underline{d}} \circ h_{\underline{d}}$, along the bottom of \eqref{diagram: extend coinvariants}, sends $\mathcal{B}_{\mathrm{DCK}}$ to $\mathcal{B}_{\mathrm{BG}}$. 
 For this we need the following lemma.
\begin{lemma} \label{lem: component to component}
Given a component $C$ of $\widetilde{\mathfrak{g}}^x$, we have that $(\pi_{\underline{d}})_*([C])$ is either 0 or $[\pi_{\underline{d}}(C)]$.
\end{lemma}

\begin{proof}

First we note that $\opn{dim} C = \opn{dim}\wt{\mathfrak{g}}^x = d_{\lambda}$. We consider two cases depending on $\opn{dim}\pi_{\underline d}(C)$. In the first case, if $\dim \pi_{\underline d}(C)<\dim C=d_\lambda$, then
$(\pi_{\underline d})_*([C])=0$. In the other case, we have $\dim \pi_{\underline d}(C)=\opn{dim} C = d_\lambda$, and
$(\pi_{\underline d})_*([C])=m[\pi_{\underline d}(C)]$, where $m = \deg(C\to \pi_{\underline d}(C))$.
Since $\pi_{\underline d}^{-1}(\pi_{\underline d}(C))\subseteq\widetilde{\mathfrak g}^{\,x}$ has dimension
at most $d_\lambda=\dim \pi_{\underline d}(C)$, the fibre of $\pi_{\underline d}$ over a generic point
$F_\bullet=(0=F_0\subset F_1\subset\cdots\subset F_n=\C^d)$ of $\pi_{\underline d}(C)$ is finite.
This fibre consists of the refinements of $F_\bullet$ to an $x$-stable full flag,
so it is isomorphic to \[\prod_{i=1}^n\mathrm{Fl}(F_i/F_{i-1})^{x_i},\] where
$\mathrm{Fl}(F_i/F_{i-1})^{x_i}$ is the Springer fibre of the nilpotent endomorphism
$x_i$ of $F_i/F_{i-1}$ induced by $x$. We know that this product is zero-dimensional and non-empty, so that all the terms $\mathrm{Fl}(F_i/F_{i-1})^{x_i}$ must be zero-dimensional. By \eqref{eq:springer-fibre-dimension}, a
Springer fibre is zero-dimensional only if the nilpotent is regular, in which case
it consists of a single flag. Hence the generic fibre 
$\pi_{\underline d}^{-1}(F_{\bullet})$ is a single point. This point must lie in $C$, so that $\opn{deg}(C \rightarrow \pi_{\underline{d}}(C)) = 1$, and therefore
$(\pi_{\underline d})_*([C])=[\pi_{\underline{d}}(C)]$.
\end{proof}

\noindent We now have a map $\Theta_{\underline{d}} : (\mathcal{M}_f)_{S_{\underline{d}}} \xrightarrow{\sim} H_{2d_{\lambda}}(\wt{\mathfrak{g}}_{\underline{d}}^x)$ given by $\Theta_{\underline{d}} = g_{\underline{d}} \circ h_{\underline{d}}$. In \eqref{eq: isomorphism defining Braverman--Gaitsgory basis} we took a sum over weight-spaces to define
\[
\wt{g}:=\bigoplus_{\ul{d}\in\mc P_{n,d}} g_{\ul{d}}:\bigoplus_{\underline{d}\in\mc{P}_{n,d}}H_{2d_\lambda}(\spf)_{S_{\underline{d}}}\xrightarrow{\sim}\bigoplus_{\underline{d}\in \mc{P}_{n,d}}H_{2d_\lambda}(\bss),
\] and we can similarly define
\begin{equation} \label{def: h tilde}
    \widetilde{h} := \bigoplus_{\underline{d} \in \mathcal{P}_{n, d}}  h_{\underline{d}}: \bigoplus_{\underline{d} \in \mathcal{P}_{n, d}}(\mathcal{M}_f)_{S_{\underline{d}}} \xrightarrow{\sim} \bigoplus_{\underline{d} \in \mathcal{P}_{n, d}} H_{2d_{\lambda}}(\widetilde{\mathfrak{g}}^x)_{S_{\underline{d}}}.
\end{equation}
Thus we can define a map 
\begin{equation} \label{eq: Theta}
    \Theta := \wt{g} \circ \wt{h} : \bigoplus_{\underline{d} \in \mathcal{P}_{n, d}} (\mathcal{M}_{f})_{S_{\underline{d}}} \xrightarrow{\sim} \bigoplus_{\underline{d} \in \mathcal{P}_{n, d}} H_{2d_{\lambda}}(\widetilde{\mathfrak{g}}_{\underline{d}}^x).
\end{equation}
 Combining the diagram \eqref{diagram: extend coinvariants} with Lemma \ref{lem: component to component} gives the following. 
\begin{proposition}
    The map $\Theta$ defined in \eqref{eq: Theta} sends $\mathcal{B}_{\mathrm{DCK}}$ to $\mathcal{B}_{\mathrm{BG}}$.
\end{proposition}

\subsubsection{$\GL_n(\C)$-equivariance}
\label{sec: GL_n(C) equivariance}

It remains to show that the map $\Theta = \wt{g} \circ \wt{h}$ defined in \eqref{eq: Theta} is $\GL_{n}(\C)$-equivariant. The map $\wt{g}$ is $\GL_n(\C)$-equivariant by definition, since it was used in \eqref{eq: isomorphism defining Braverman--Gaitsgory basis} to define the $\GL_n(\C)$-action on $\bigoplus_{\underline{d}} H_{2d_{\lambda}}(\widetilde{\mathfrak{g}}_{\underline{d}}^x)$. So it remains to show that $\wt{h}$ is equivariant.
\begin{proposition} \label{prop: h-tilde equivariance}
    The map 
    \begin{equation} \label{eq: h tilde again}
     \widetilde{h} : \bigoplus_{\underline{d} \in \mathcal{P}_{n, d}}(\mathcal{M}_f)_{S_{\underline{d}}} \xrightarrow{\sim} \bigoplus_{\underline{d} \in \mathcal{P}_{n, d}} H_{2d_{\lambda}}(\widetilde{\mathfrak{g}}^x)_{S_{\underline{d}}}
    \end{equation}
    defined in \eqref{def: h tilde} is $\GL_n(\C)$-equivariant. 

\end{proposition}

\begin{proof}

Given a left $S_d$ module $V$, set 
\begin{equation} \label{def: Schur functor}
    \mathbb{S}(V) := \E^{\otimes d} \otimes_{\C[S_d]} V.
\end{equation}
Then $\mathbb{S}(V)$ is naturally a $\GL_n(\C)$-module with $\GL_n(\C)$ acting on the left factor $\E^{\otimes d}$, with explicit formulae given in Lemma \ref{lem: action of the Chevalley operators}. From \eqref{eq: decomposition into coinvariants}, we have the decomposition 
\begin{equation} \label{eq: Phi decomposition}
    \mathbb{S}(V) \cong \bigoplus_{\underline{d} \in \mathcal{P}_{n, d}} V_{S_{\underline{d}}}. 
\end{equation} This is exactly how the $\GL_n(\C)$-action is defined on the right-hand side 
\[
    \bigoplus_{\underline{d} \in \mathcal{P}_{n, d}} H_{2d_{\lambda}}(\wt{\mathfrak{g}}^x)_{S_{\underline{d}}}
\]
of \eqref{eq: h tilde again}; see the discussion after \eqref{eq: isomorphism defining Braverman--Gaitsgory basis}. This means that 
\[
    \mathbb{S}(H_{2d_{\lambda}}(\wt{\mathfrak{g}}^x)) \cong \bigoplus_{\underline{d} \in \mathcal{P}_{n, d}} H_{2d_{\lambda}}(\wt{\mathfrak{g}}^x)_{S_{\underline{d}}}
\]
as $\GL_n(\C)$-modules. Similarly, the $\GL_n(\C)$ action on the left-hand side 
\[
    \bigoplus_{\underline{d} \in \mathcal{P}_{n, d}}(\mathcal{M}_f)_{S_{\underline{d}}}
\]
of \eqref{eq: h tilde again} is defined in \eqref{def: W_f} by taking 
\[
\mathcal{N}_f = \mathcal{W}_{f} \Big/
    \sum_{f' < f} \mathcal{W}_{f'} = \mathbb{S}(\mathcal{L}_{f}) \Big/
    \sum_{f' < f} \mathbb{S}(\mathcal{L}_{f'}) \cong \mathbb{S}(\mathcal{L}_{f} \Big/
    \sum_{f' < f} \mathcal{L}_{f'}) \cong \mathbb{S}(\mathcal{M}_f).
\]
These isomorphisms follow by exactness of $\mathbb{S}$, which is due to semi-simplicity of $\C[S_d]$.
Then, given a morphism $\varphi: V \rightarrow V'$ of $S_d$-modules, we get a morphism 
\begin{equation}
    \mathbb{S}(\varphi) := \opn{id} \otimes \varphi : \mathbb{S}(V) \rightarrow \mathbb{S}(V')
\end{equation}
of $\GL_n(\C)$-modules. The decomposition \eqref{eq: Phi decomposition} is natural in $V$, meaning that we have
\begin{equation}
\mathbb{S}(\varphi) \cong \bigoplus_{\underline{d} \in \mathcal{P}_{n, d}} \varphi_{S_{\underline{d}}} : \bigoplus_{\underline{d} \in \mathcal{P}_{n, d}} V_{S_{\underline{d}}} \rightarrow \bigoplus_{\underline{d} \in \mathcal{P}_{n, d}} V'_{S_{\underline{d}}},
\end{equation}
where $\varphi_{S_{\underline{d}}}$ is the map induced by $\varphi$ on coinvariants.

Applying this to $\varphi = h: \mathcal{M}_f \xrightarrow {\sim} H_{2d_{\lambda}}(\wt{\mathfrak{g}}^x)$
gives an isomorphism of $\GL_n(\C)$-modules
\begin{equation}
    \mathbb{S}(h) \cong \bigoplus_{\ul{d} \in \mc{P}_{n,d}} h_\ul{d} : \bigoplus_{\underline{d} \in \mathcal{P}_{n, d}} (\mathcal{M}_f)_{S_{\underline{d}}} \xrightarrow{\sim} \bigoplus_{\underline{d} \in \mathcal{P}_{n, d}} H_{2d_{\lambda}}(\wt{\mathfrak{g}}^x)_{S_{\underline{d}}},
\end{equation}
which is exactly the map $\tilde{h}$.
\end{proof}

\noindent By the discussion at the beginning of this subsection, we have the following Corollary.

\begin{corollary}
    The map $\Theta = \widetilde{g} \circ \widetilde{h}$ is $\GL_n(\C)$-equivariant. Since $\Theta$ sends $\mathcal{B}_{\mathrm{DCK}}$ to $\mathcal{B}_{\mathrm{BG}}$, the two bases are identified in $V(\lambda)$.
\end{corollary}

\section{Example comparison of bases}
\label{sec: example}

In this section we compute the De Concini--Kazhdan basis \S\ref{sec: the De Concini--Kazhdan basis} and the Braverman--Gaitsgory basis \S\ref{sec: the Braverman--Gaitsgory basis} for $d = 3$ and $n = 3$, and align them as in the proof of the main theorem in \S\ref{sec: proof of equivalence of bases}.
This example serves as an accessible guide to the construction of the two bases. It can be read independently of the proofs in \S\ref{sec: background} and \S\ref{sec: Proof of main theorem}, but will make reference to some formulas and definitions found in these sections.
Note that we will not compute the action of the Chevalley generators; these can be found in Lemma \ref{lem: action of the Chevalley operators}.

Particularly, we calculate both bases on all weight spaces for irreducible $G$-representations $V(\lambda)$ corresponding to $\lambda \vdash d$. The collection of weights is $\mc{P}_{3,3} = \{(1,1,1), (2,1,0), (1,2,0), (3,0,0), ...\}$.
We will only consider the four weights shown, since other $\ul{d} \in \mc{P}_{3,3}$ only differ in the location of zeros and thus produce the same $S_\ul{d}$ and $\widetilde{\mf{g}}^x_\ul{d}$.

For the remainder of this section, write $G = \GL_3(\C)$, $\mf{g} = \mf{gl}_3(\C)$ for its Lie algebra and $\mc{F}$ for its flag variety. The Weyl group of $G$ is $S_3 = \angl{s,t \mid s^2 = t^2 = 1, sts=tst}$, where $s = (1,2)$ and $t=(2,3)$ are transpositions. For the representations, we write $\angl{\cdot}$ to mean $\opn{span}_\C$.

\subsection{The De Concini--Kazhdan basis}

Consider the Steinberg variety
\[
\opn{St} = \{(x,F_\bullet,F'_\bullet) \in \mc{N} \times \mc{F} \times \mc{F} : xF_i \subseteq F_{i-1}, xF'_i \subseteq F'_{i-1}\}
\]
for $G$; see Example \ref{ex: Steinberg variety}. This variety has irreducible components $\opn{Irr} \opn{St} = \{X_w : w \in S_3\}$ indexed by the Weyl group of $G$. The irreducible component $X_w$ is the closure of the subspace of $\opn{St}$ consisting of triples where the pair of flags are in relative position $w$. For example, $F_\bullet, F'_\bullet$ are in relative position $s$ if and only if $F_1 \neq F'_1$ and $F_2 = F'_2$.

The top Borel--Moore homology group $H_{2N}(\opn{St})$, for $N=2\dim_\C \mc{F}$, has an action of $S_3$ given by \eqref{eq:action-on-steinberg-basis}. We obtain
\begin{equation} \label{eq: example S_3 action on St}
\begin{aligned}
    s [X_e] = [X_s] + [X_e] &,\quad t[X_e] = [X_t] + [X_e], \\
    s [X_s] = -[X_s] &,\quad t[X_s] = [X_{ts}] + [X_s], \\
    s [X_t] = [X_{st}] + [X_t] &,\quad t[X_t] = -[X_t], \\
    s [X_{st}] = -[X_{st}] &,\quad t[X_{st}] = [X_{sts}] + [X_{st}] + n [X_t], \\
    s [X_{ts}] = [X_{sts}] + [X_{ts}] + n' [X_s] &,\quad t[X_{ts}] = -[X_{ts}], \\
    s [X_{sts}] = -[X_{sts}] &,\quad t[X_{sts}] = -[X_{sts}],
\end{aligned}
\end{equation}
for $n,n' \in \Z_{\geq 0}$. The braid relation $sts [X_e] = tst [X_e]$ and linear independence of the component basis imply that $n=n'=1$.

We build up to the construction of the De Concini--Kazhdan basis (Definition \ref{def: DCK basis}) in each weight space of $V(\lambda)$ for all $\lambda \vdash 3$. Consider the projection map $\pi_1: \mc{N} \times \mc{F} \times \mc{F} \to \mc{N} \times \opn{pt} \times \mc{F}$ that forgets the first flag. By Definition \ref{def: preorder on steinberg components}, this defines a preorder on the irreducible components of $\opn{St}$ by $X_w \leq X_{w'}$ if and only if $\pi_1(X_w) \subseteq \pi_1(X_{w'})$. It induces a partial order on the set of equivalence classes $F$, whose elements we label\footnote{Alternatively, one can label the equivalence classes by standard Young tableaux, as discussed in Remark \ref{rem:semistandard}.} $f_w$, where $w$ is the shortest word appearing in the equivalence class. The preorder and induced partial order are shown in \eqref{eq:partial_order_3}.

\begin{equation}\label{eq:partial_order_3}
    \begin{tikzcd}[scale=0.6]
    & X_e & \\
    X_s \arrow[ur] \arrow[d, shift left=1.5]
    &&
    X_t \arrow[ul] \arrow[d, shift left=1.5] \\
    X_{ts} \arrow[u, shift left=1.5]
    &&
    X_{st} \arrow[u, shift left=1.5] \\
    & X_{sts} \arrow[ul] \arrow[ur] &
    \end{tikzcd}
    \quad\leadsto\quad
    \begin{tikzcd}[scale=0.6]
        & f_e & \\
    f_s \arrow[ur] & & f_t \arrow[ul] \\
        & f_{sts} \arrow[ul] \arrow[ur] &
    \end{tikzcd}
\end{equation}

This allows us to compute the irreducible $S_3$-representations $\mc{M}_f$, along with their corresponding bases as in Theorem~\ref{thm: Specht modules}.
\begin{enumerate}
    \item For $f = f_e$, we have $\mc{M}_{f_e} = \angl{[X_e], [X_s], [X_t], [X_{st}], [X_{ts}], [X_{sts}]} / \angl{[X_s], [X_t], [X_{st}], [X_{ts}], [X_{sts}]}$. Only one basis element $\{[X_e]\}$ survives the quotient. The action of $S_3$ is
        \[
            s[X_e] = [X_s] + [X_e] = [X_e],\quad t[X_e] = [X_t] + [X_e] = [X_e],
        \]
        hence $\mc{M}_{f_e}$ is the trivial $S_3$-representation $S(3)$.
    \item For $f = f_s$, we have $\mc{M}_{f_s} = \angl{[X_s], [X_{ts}], [X_{sts}]} / \angl{[X_{sts}]}$. 
        Two basis elements $\{[X_s], [X_{ts}]\}$ survive the quotient. The action of $S_3$ is 
        \[
        \begin{aligned}
            s[X_s] = -[X_s] &,\quad t[X_s] = [X_{ts}] + [X_s], \\
            s[X_{ts}] = [X_{sts}] + [X_{ts}] + [X_s] = [X_{ts}] + [X_s] &,\quad t[X_{ts}] = -[X_{ts}].
        \end{aligned}
        \]
        Hence $\mc{M}_{f_s}$ is the two-dimensional irreducible representation $S(2,1)$ of $S_3$.
    \item For $f = f_t$, we similarly have that $\mc{M}_{f_t} \simeq S(2,1)$. Its basis is $\{[X_t], [X_{st}]\}$ with the actions
        \[
        \begin{aligned}
            s[X_t] = [X_{st}] + [X_t] &,\quad t[X_t] = -[X_t], \\
            s[X_{st}] = -[X_{st}] &,\quad t[X_{st}] = [X_{tst}] + [X_{st}] + [X_t] = [X_{st}] + [X_t].
        \end{aligned}
        \]
    \item For $f = f_{sts}$, we have $\mc{M}_{f_{sts}} = \angl{[X_{sts}]}$ with the action
        \[
            s[X_{sts}] = -[X_{sts}] ,\quad t[X_{sts}] = -[X_{sts}].
        \]
        This is the sign representation $S(1,1,1)$ of $S_3$.
\end{enumerate}

Each equivalence class $f \in F$ has a corresponding\footnote{One obtains the same partition by taking the shape of the corresponding standard Young tableaux in Remark \ref{rem:semistandard}.} partition $\lambda \vdash 3$ by Theorem \ref{thm: GL_n filtration}. In this example, we have the correspondences
\[
f_e \leftrightarrow (3), \quad f_s,f_t \leftrightarrow (2,1), \quad f_{sts} \leftrightarrow (1,1,1).
\]

For each $f \in F$ with associated partition $\lambda \vdash 3$, and $\ul{d} \in \mc{P}_{3,3}$, the De Concini--Kazhdan basis in the $\ul{d}$-weight space of $V(\lambda)$ consists of the non-zero image of this basis of $\mc{M}_f$ under the quotient to $S_\ul{d}$-coinvariants; see Remark \ref{rem: DCK alternative construction}. As an example, if $f = f_s$ and $\ul{d} = (2,1,0)$, then taking coinvariants enforces $[X_s] = s [X_s] = -[X_s]$ and $[X_{ts}] = s [X_{ts}] = [X_{ts}] + [X_s]$, which is equivalent to $[X_s] = 0$. This means that $V(2,1)_{(2,1,0)} = (\mc{M}_{f_s})_{S_{(2,1,0)}} = \angl{[X_{ts}]}$. The De Concini--Kazhdan bases for all possible combinations of $f$ and $\ul{d}$ are summarised in Table \ref{tab:example-DCK-coinvariants}.

\begin{table}[H]
    \centering
    \begin{tabular}{ll | c}
        \hline
        $f$ & $\ul{d}$ & $(\mc{M}_f)_{S_{\ul{d}}}$ \\
        \hline
        $f_e$ & \text{any} & $\angl{[X_e]}$ \\
        $f_s$ & (3,0,0) & 0 \\
        $f_s$ & (2,1,0) & $\angl{[X_{ts}]}$ \\
        $f_s$ & (1,2,0) & $\angl{[X_s]}$ \\
        $f_s$ & (1,1,1) & $\angl{[X_{s}],[X_{ts}]}$ \\
        $f_t$ & (3,0,0) & 0 \\
        $f_t$ & (2,1,0) & $\angl{[X_{t}]}$ \\
        $f_t$ & (1,2,0) & $\angl{[X_{st}]}$ \\
        $f_t$ & (1,1,1) & $\angl{[X_{t}],[X_{st}]}$ \\
        $f_{sts}$ & (3,0,0) & 0 \\
        $f_{sts}$ & (2,1,0) & 0 \\
        $f_{sts}$ & (1,2,0) & 0 \\
        $f_{sts}$ & (1,1,1) & $\angl{[X_{sts}]}$ \\
        \hline
    \end{tabular}
    \caption{The De Concini--Kazhdan basis of $(\mc{M}_f)_{S_\ul{d}}$ for $f \in F$ and $\ul{d} \in \mc{P}_{3,3}$.}
    \label{tab:example-DCK-coinvariants}
\end{table}

For each $f \in F$, the sum $\bigoplus_{\ul{d} \in \mc{P}_{3,3}}(\mc{M}_f)_{S_\ul{d}}$ is the irreducible $\GL_n$-representation $V(\lambda)$.

\subsection{The Braverman--Gaitsgory basis}\label{sec:BG_example} %

Let $x \in \mc{O}(\lambda)$ be a nilpotent element with Jordan type $\lambda \vdash d$. The Jordan type determines the Springer fibre up to isomorphism, so it is enough to take $x$ to be the standard representative of each nilpotent orbit.
We use the representatives given in Table \ref{tab:example-nilpotents}.
\begin{table}[H]
    \centering
    \begin{tabular}{c|ccc}
        \hline
        $\lambda$ & $(3)$ & $(2,1)$ & $(1,1,1)$ \\
        \hline
        $x$ & $\begin{pmatrix}0&1&0\\0&0&1\\0&0&0\end{pmatrix}$ & $\begin{pmatrix}0&1&0\\0&0&0\\0&0&0\end{pmatrix}$ & $\begin{pmatrix}0&0&0\\0&0&0\\0&0&0\end{pmatrix}$ \\
        \hline
    \end{tabular}
    \caption{Jordan types $\lambda \vdash 3$ and standard representatives $x$.}
    \label{tab:example-nilpotents}
\end{table}
The Springer fibre $\widetilde{\mf{g}}^x$ is the set of complete flags $F_\bullet$ such that $x F_i \subset F_{i-1}$. Then for $\lambda = (3)$, it is the point space containing the standard flag, and for $\lambda = (1,1,1)$ it is the complete flag variety $\mc{F}$. The case of $\lambda = (2,1)$ requires a little bit more work. Let $x$ be the standard representative as in Table \ref{tab:example-nilpotents}. Then $\widetilde{\mf{g}}^x$ contains flags $F_\bullet = (0 \subset F_1 \subset F_2 \subset \C^3)$ such that $x F_1 = 0$, $x \C^3 \subset F_2$ and $x F_2 \subset F_1$. The first two conditions are the same as: $F_1 \subset \ker(x) = \angl{e_1,e_3}$ and $F_2 \supset \im(x) = \angl{e_1}$. The first case is $F_1 = \im(x) = \angl{e_1}$, where we must have $F_2 = \angl{e_1, ae_2 + be_3}$ for $a,b \in \C$, not both zero. Otherwise, $F_1 \neq \angl{e_1}$ means that $F_1 = \angl{c e_1 + d e_3}$ for $d \neq 0$, and hence $F_2 = \angl{e_1,e_3}$ by enforcing it contains $\im(x) = \angl{e_1}$. The two cases give us the decomposition of this Springer fibre into irreducible components
\begin{align*}
    \widetilde{\mf{g}}^x
    & = \{0 \subset \angl{ce_1 + de_3} \subset \angl{e_1,e_3} \subset \C^3\} \vee \{0 \subset \angl{e_1} \subset \angl{e_1, ae_2 + be_3} \subset \C^3\} \\
    & = \mathbb{P}^1_s \vee \mathbb{P}^1_t
\end{align*}
where $a,b \in \C$ are not both zero, and $c,d \in \C$ are not both zero. The components here are copies of $\mathbb{P}^1$ that are labelled by the relative positions $s,t \in S_3$ of their flags.

\begin{table}[H]
    \centering
    \begin{tabular}{l|lll}
        \hline
        $\lambda$ & $\widetilde{\mf{g}}^x$ & $\opn{Irr} \widetilde{\mf{g}}^x$ & $d_\lambda = \dim_{\C} \widetilde{\mf{g}}^x$ \\
        \hline
        $(3)$ & $\{F^{std}\}$ & $\{\{F^{std}\}\}$ & 0 \\
        $(2,1)$ & $\mathbb{P}^1_s \vee \mathbb{P}^1_t$ & $\{\mathbb{P}^1_s, \mathbb{P}^1_t\}$ & 1 \\
        $(1,1,1)$ & $\mc{F}$ & $\{\mc{F}\}$ & 3 \\
        \hline
    \end{tabular}
    \caption{Springer fibres for $\lambda \vdash 3$.}
    \label{tab:example-springer-fibres}
\end{table}

To construct the Braverman--Gaitsgory basis, as in Definition \ref{def: BG basis}, we follow the projections $\pi_\ul{d} : \widetilde{\mf{g}}^x \to \widetilde{\mf{g}}^x_\ul{d}$ from the Springer fibre to the big Spaltenstein variety, for $\ul{d} \in \mc{P}_{3,3}$. We have that $\dim \widetilde{\mf{g}}^x_\ul{d} \leq \dim \widetilde{\mf{g}}^x$, which may be strict for some $\ul{d}$. For instance, if $\lambda = (1,1,1)$ and $\ul{d} = (1,2,0)$, the image is $\pi_{\underline{d}}(\mc{F}) = \{0 \subset F_1 \subset \C^3 \mid \dim F_1 = 1\} \simeq \mathbb{P}^2$, which is two dimensional, while $\dim \mc{F} = d_\lambda = 3$. In the cases where the dimension decreases, the Borel--Moore homology in degree $2 d_\lambda$ is zero. The possible situations are collected in Table \ref{tab:example-big-spaltenstein}. The Braverman--Gaitsgory basis is recorded in the last column.

\begin{table}[H]
    \centering
    \begin{tabular}{ll | llll}
        \hline
        $\lambda$ & $\ul{d}$ & $\widetilde{\mf{g}}^x_\ul{d}$ & $\dim \widetilde{\mf{g}}^x_\ul{d}$ & $d_\lambda$ & $H_{2d_\lambda}(\widetilde{\mf{g}}^x_\ul{d})$ \\
        \hline
        (3) & (3,0,0) & $\{0 \subset \C^3\}$ & 0 & 0 & $\angl{[\opn{pt}]}$ \\
        (3) & (2,1,0) & $\{0 \subset \angl{e_1,e_2} \subset \C^3\}$ & 0 & 0 & $\angl{[\opn{pt}]}$ \\
        (3) & (1,2,0) & $\{0 \subset \angl{e_1} \subset \C^3\}$ & 0 & 0 & $\angl{[\opn{pt}]}$ \\
        (3) & (1,1,1) & $\{0 \subset \angl{e_1} \subset \angl{e_1,e_2} \subset \C^3\}$ & 0 & 0 & $\angl{[\opn{pt}]}$ \\
        (2,1) & (3,0,0) & $\{0 \subset \C^3\}$ & 0 & 1 & 0 \\
        (2,1) & (2,1,0) & $\mathbb{P}^1_t$ & 1 & 1 & $\angl{[\mathbb{P}^1_t]}$ \\
        (2,1) & (1,2,0) & $\mathbb{P}^1_s$ & 1 & 1 & $\angl{[\mathbb{P}^1_s]}$ \\
        (2,1) & (1,1,1) & $\mathbb{P}^1_s \vee \mathbb{P}^1_t$ & 1& 1 & $\angl{[\mathbb{P}^1_s],[\mathbb{P}^1_t]}$ \\
        (1,1,1) & (3,0,0) & $\{0 \subset \C^3\}$ & 0 & 3 & 0 \\
        (1,1,1) & (2,1,0) & $\{0 \subset F_2 \subset \C^3\} \simeq \mathbb{P}^2$ & 2 & 3 & 0 \\
        (1,1,1) & (1,2,0) & $\{0 \subset F_1 \subset \C^3\} \simeq \mathbb{P}^2$ & 2 & 3 & 0 \\
        (1,1,1) & (1,1,1) & $\mc{F}$ & 3 & 3 & $\angl{[\mc{F}]}$\\
        \hline
    \end{tabular}
    \caption{The Braverman--Gaitsgory basis of $H_{2d_\lambda}(\widetilde{\mf{g}}^x_\ul{d})$ for $\lambda \vdash 3$ and $\ul{d} \in \mc{P}_{3,3}$.}
    \label{tab:example-big-spaltenstein}
\end{table}
These homology groups $H_{2d_\lambda}(\widetilde{\mf{g}}^x_\ul{d})$ are the $\ul{d}$-weight spaces of the irreducible $\GL_n$-representation $V(\lambda)$. Summing over $\ul{d} \in \mc{P}_{3,3}$ returns $V(\lambda)$; see \eqref{eq: non-constructed isomorphism homology weight space} and \eqref{eq: non-constructed isomorphism homology module}.

By Corollary \ref{cor: commuting triangle} we make a connection to the basis of coinvariants in $H_{2d_\lambda}(\widetilde{\mf{g}}^x)_{S_\ul{d}}$ by $g_\ul{d}$, the unique map making \eqref{eq: triangle identifying springer coinvariants with big spaltenstein} commute.
The top Borel--Moore homology $H_{2d_\lambda}(\widetilde{\mf{g}}^x)$ of each Springer fibre has an action of $S_3$, given by \eqref{vertical horizontal}. Recall that, with fixed $x$ and $C \in \opn{Irr} \widetilde{\mf{g}}^x$, $C$ is vertical with respect to $s$ if the fibre of the projection $\pi_s: (0 \subset F_1 \subset F_2 \subset \C^3) \mapsto (0 \subset F_2 \subset \C^3)$ over a generic point intersects $C$ in $\mathbb{P}^1$, and it is horizontal if the intersection is a point. The definition with respect to $t$ is analogous with $\pi_t$.
\begin{enumerate}
    \item For $\lambda = (3)$, the single component of $\widetilde{\mf{g}}^x$ is horizontal with respect to both $s$ and $t$, since the Springer fibre is a point. This corresponds to the trivial representation of $S_3$.
    \item For $\lambda = (2,1)$, the component $\mathbb{P}^1_s$ only varies the line of the flags, so it is vertical with respect to $s$ and horizontal with respect to $t$. Similarly, $\mathbb{P}^1_t$ is horizontal for $s$ and vertical for $t$. This means that
        \begin{align*}
            s [\mathbb{P}^1_s] = - [\mathbb{P}^1_s] &,\quad t[\mathbb{P}^1_s] = [\mathbb{P}^1_s] + m [\mathbb{P}^1_t]\\
            s [\mathbb{P}^1_t] = [\mathbb{P}^1_t] + m' [\mathbb{P}^1_s]  &,\quad t[\mathbb{P}^1_t] = - [\mathbb{P}^1_t]
        \end{align*}
        for some $m,m' \in \Z_{\geq 0}$. Considering $sts[\mathbb{P}^1_s]=tst[\mathbb{P}^1_s]$ by the braid relation and linear independence of the basis, one finds that $m=m' = 1$.
        This is the two-dimensional irreducible representation of $S_3$.
    \item For $\lambda = (1,1,1)$, the single component of $\widetilde{\mf{g}}^x$ is vertical with respect to both $s,t \in S_3$, since the Springer fibre is the entire flag variety. This corresponds to the sign representation of $S_3$.
\end{enumerate}

The Springer basis, given by the fundamental classes of irreducible components of $\widetilde{\mf{g}}^x$, is compatible with taking $S_{\ul{d}}$-coinvariants.
The most instructive example occurs with $\lambda = (2,1)$ and $\ul{d} = (2,1,0)$. In this case, we have $S_{\ul{d}} = \angl{s}$, so the coinvariants are obtained by quotienting $H_{2d_\lambda}(\widetilde{\mf{g}}^x)$ by the relations $[\mathbb{P}^1_s] = s [\mathbb{P}^1_s] = -[\mathbb{P}^1_s]$ and $[\mathbb{P}^1_t] = s [\mathbb{P}^1_t] = [\mathbb{P}^1_s] + [\mathbb{P}^1_t]$. Both relations kill $[\mathbb{P}^1_s]$ so $H_{2d_\lambda}(\widetilde{\mf{g}}^x)_{S_\ul{d}} = \angl{[\mathbb{P}^1_t]}$. The coinvariants over all $\ul{d} \in \mc{P}_{3,3}$ are collected in Table \ref{tab:example-BG-coinvariants}.

\begin{table}[H]
    \centering
    \begin{tabular}{ll | c}
        \hline
        $\lambda$ & $\ul{d}$ & $H_{2d_\lambda}(\widetilde{\mf{g}}^x)_{S_\ul{d}}$ \\
        \hline
        (3) & \text{any} & $\angl{[\{F^{std}\}]}$ \\
        (2,1) & (3,0,0) & 0 \\
        (2,1) & (2,1,0) & $\angl{[\mathbb{P}^1_t]}$ \\
        (2,1) & (1,2,0) & $\angl{[\mathbb{P}^1_s]}$ \\
        (2,1) & (1,1,1) & $\angl{[\mathbb{P}^1_s],[\mathbb{P}^1_t]}$ \\
        (1,1,1) & (3,0,0) & 0 \\
        (1,1,1) & (2,1,0) & 0 \\
        (1,1,1) & (1,2,0) & 0 \\
        (1,1,1) & (1,1,1) & $\angl{[\mc{F}]}$ \\
        \hline
    \end{tabular}
    \caption{Basis of $H_{2d_\lambda}(\widetilde{\mf{g}}^x)_{S_\ul{d}}$ for $\lambda \vdash 3$ and $\ul{d} \in \mc{P}_{3,3}$.}
    \label{tab:example-BG-coinvariants}
\end{table}

The commutative triangle of Corollary \ref{cor: commuting triangle} identifies the Braverman--Gaitsgory basis of $H_{2d_\lambda}(\widetilde{\mf{g}}^x_\ul{d})$ and this basis of coinvariants via the map $g_\ul{d}$.

\subsection{Following the isomorphisms} %

In our example, it is already clear how the bases $\mathcal{B}_{\mathrm{DCK}}$ and $\mathcal{B}_{\mathrm{BG}}$ match. In general, this is realised by the argument of Section \ref{sec: Proof of main theorem}. We demonstrate it by considering the remaining maps that constitute the diagram \eqref{diagram: extend coinvariants}; that is, the isomorphisms $h: \mc{M}_f \to H_{2d_\lambda}(\widetilde{\mf{g}}^x)$ and $h_\ul{d}: (\mc{M}_f)_{S_\ul{d}} \to (H_{2d_\lambda}(\widetilde{\mf{g}}^x))_{S_\ul{d}}$.

The map $h: \mc{M}_f \to H_{2d_\lambda}(\wt{\mf{g}}^x)$, from Theorem \ref{thm: Specht modules}, acts on $[X_w]$ by applying $\chi_2$.
Recall from \eqref{eq: chi_2} that $\chi_2(X_w)$ is the intersection of $X_w$ with the fibre of $\pi_1$ over a generic point of $\pi_1(X_w)$. This is an irreducible component of $\wt{\mf{g}}^x$.
Our example then yields the following.
\begin{enumerate}
    \item For $f = f_e = \{X_e\}$, we have $\lambda = (3)$. The Steinberg component is $X_e = \{(x,F_\bullet, F_\bullet) \in \opn{St}\}$. It is clear that $\pi_1^{-1}(x,\opn{pt},F_\bullet) \cap X_e \simeq \{F_\bullet\}$. Taking $x$ to be the standard representative in Table \ref{tab:example-nilpotents} we get $\chi_2(X_e) = \{F^{std}\}$.

    \item For $f = f_s = \{X_s, X_{ts}\}$, we have $\lambda = (2,1)$. 
    
    For the Steinberg component $X_s$, a generic point $(x, F_\bullet, F'_\bullet)$ has the flags $F_\bullet, F'_\bullet$ in relative position $s$, that is $F_1 \neq F'_1$ and $F_2 = F'_2$.
    Since $x$ lowers both flags,
    \[ x F_2 \subset F_1 \cap F'_1 = 0 \]
    so
    \[ F_2 = F'_2 \subset \ker x, \]
    which is forced to be an equality by dimension. The points $(x, F_\bullet, F'_\bullet) \in \pi_1^{-1}(x,\opn{pt},F'_\bullet) \cap X_s$ have a fixed plane $F_2 = \ker x$ and the line $F_1 \subset F_2$ can vary. Hence $\chi_2(X_s) = \mathbb{P}^1_s$.

    For the Steinberg component $X_{ts}$, a generic point $(x, F_\bullet, F'_\bullet)$ has the flags $F_\bullet, F'_\bullet$ in relative position $ts$, that is $F_1 \subset F'_2$ and $F'_1 \not\subset F_2$, where $F_1 \neq F'_1$.
    Since $x$ lowers both flags,
    \[
        x \C^3 \subset F_2 \cap F'_2 \subset F_1
        \quad \text{and} \quad
        x F'_2 \subset \im x \cap F'_1 \subset F_1 \cap F'_1 = 0.
    \]
    This implies that
    \[ \im x \subset F_1 \quad \text{and} \quad F'_2 \subset \ker x \]
    which are both forced to be equalities by dimension. The points $(x, F_\bullet, F'_\bullet) \in \pi_1^{-1}(x,\opn{pt},F'_\bullet) \cap X_{ts}$ have a fixed line $F_1 = \im x$ and the plane $F_2 \supset F_1$ can vary. Hence $\chi_2(X_{ts}) = \mathbb{P}^1_t$.

    \item For $f = f_t = \{X_t, X_{st}\}$, we have $\lambda = (2,1)$. This case is analogous to that of $f_s$, where $\chi_2(X_t) = \mathbb{P}^1_t$ and $\chi_2(X_{st}) = \mathbb{P}^1_s$.

    \item For $f = f_{sts} = \{X_{sts}\}$, we have $\lambda = (1,1,1)$. The Steinberg component is $X_{sts} = \{0\} \times \mc{F} \times \mc{F}$ as the open subset of opposite flags in $\mc{F} \times \mc{F}$ is dense. Since $x = 0$, we also have $\pi_1^{-1}(x,\opn{pt},F'_\bullet) = \{0\} \times \mc{F} \times \{F'_\bullet\}$. Hence $\pi_1^{-1}(x,\opn{pt},F'_\bullet) \cap X_{sts} \simeq \mc{F}$ and $\chi_2(X_{sts}) = \mc{F}$.
\end{enumerate}

The map $h_\ul{d}$ is the same as $h$ after taking $S_\ul{d}$-coinvariants. We observe that the isomorphisms $h$ and $h_\ul{d}$ realise the obvious correspondence between the previously computed De Concini--Kazhdan and Braverman--Gaitsgory bases.

\section{Change of basis and the non-negative action of Chevalley operators}
\label{sec: consequences} %
In this section, we show that in type~A, the entries of the transition matrix from the dual canonical basis to the Mirkovi\'c--Vilonen basis are given by multiplicities in the characteristic cycles of Schubert varieties, and hence are non-negative. We also deduce non-negativity of the Chevalley operators $E_i,F_i$ from that of the operators $1+s\in\C[S_d]$ on a Specht module. As in the preceding sections, we work over $\C$.

In \S\ref{sec: Proof of main theorem}, we have proven that the De Concini--Kazhdan basis agrees with the Braverman--Gaitsgory basis for irreducible $\GL_n(\C)$-modules. The latter basis can be identified with the Mirkovi\'c--Vilonen basis as described in the following remark.  

\begin{remark}\label{rem:BG-MV}
For $x\in\mc O(\lambda)$, Braverman--Gaitsgory--Vybornov \cite[Theorem~1.6]{BravermanGaitsgoryVybornov2004} identify the component basis of $H^{2d_\lambda}(\bss)$ with the Mirkovi\'c--Vilonen basis defined using compactly supported cohomology. We denote these cohomological bases, taken over all weights, by $\mc B_{\mathrm{dBG}}$ and $\mc B_{\mathrm{dMV}}$, respectively.
By Verdier duality, the dual bases are given by fundamental classes in Borel--Moore homology. To obtain our conventions, we additionally pass to opposite semi-infinite orbits by the action of a representative of the longest Weyl group element $w_0\in S_n$, which reverses the entries of each weight \cite[Remark~3.8]{MV2007}. The corresponding isomorphism of big Spaltenstein varieties is given by $F_\bullet\mapsto(F_{n-j}^\perp)_{j=0}^n$, where orthogonal complements are taken with respect to a non-degenerate symmetric bilinear form for which $x$ is self-adjoint.
With respect to the resulting weight-reversing pairings, the homological action of $E_i$ is adjoint to the cohomological action of $E_{n-i}$ on both sides. On the Spaltenstein side, this follows from the tensor description in \cite[\S2.6]{BravermanGaitsgory1999}. On the Mirkovi\'c--Vilonen side, this follows from the description of the action of $\sum_i E_i$ by cup product and the duality between cup and cap products \cite[\S\S4.3 and 5.1.2]{BKK2021}. Writing $[E_i]_{\mc B}$ for the matrix of $E_i$ with respect to a basis $\mc B$, we thus obtain
\[
[E_i]_{\mc B_{\mathrm{BG}}}
= [E_{n-i}]_{\mc B_{\mathrm{dBG}}}^{t}
= [E_{n-i}]_{\mc B_{\mathrm{dMV}}}^{t}
= [E_i]_{\mc B_{\mathrm{MV}}}.
\]
Since the highest weight classes are preserved, this identifies the Braverman--Gaitsgory basis of \S\ref{sec: the Braverman--Gaitsgory basis} with the upper Mirkovi\'c--Vilonen basis considered in this paper.
\end{remark}

Combining these identifications gives the following consequence.

\begin{corollary}\label{cor:dck-mv}
The De Concini--Kazhdan basis and the Mirkovi\'c--Vilonen basis agree on each irreducible polynomial $\GL_n(\C)$-module $V(\lambda)$.
\end{corollary}

\subsection[Lifting bases of Specht modules]{Lifting bases of Specht modules}
\label{sec: lifting bases of Specht modules}

In the following, we generalize the construction of De Concini and Kazhdan \cite{DeConciniKazhdan1981} to lift Specht module bases to weight bases of irreducible polynomial $\GL_n(\C)$-modules.

Fix $n,d\geq1$ and a partition $\lambda\vdash d$ with $\ell(\lambda)\leq n$. Let $\underline{d}\in\mc{P}_{n,d}$ as in \eqref{eq: set of compositions}. Let $S_{\underline{d}}$ denote the corresponding Young subgroup in \eqref{eq: definition of parabolic subgroup of S_d} %
and $J_{\underline{d}}$ the set of indices $j$ of its simple reflections $s_j=(j,j+1)$.
By \eqref{eq: incarnation of irreducible}, we may identify $V(\lambda)$ with $\mathbb E^{\otimes d}\otimes_{\C[S_d]} S(\lambda)$
and identify $S(\lambda)_{S_{\underline d}}$ with $V(\lambda)_{\underline d}$. %
Let $[x]_{S_{\underline d}}$ denote the class of $x\in S(\lambda)$ in the coinvariants. The quotient map of \S\ref{sec: Invariants and coinvariants} is
$$S(\lambda)\twoheadrightarrow S(\lambda)_{S_{\underline d}},\qquad x\mapsto [x]_{S_{\underline d}},$$ with kernel
$$\mathrm{span}\{x-hx\mid h\in S_{\underline{d}},x\in S(\lambda)\}.$$
The construction of the De Concini--Kazhdan basis (see Definition~\ref{def: DCK basis} and \eqref{diagram: coinvariants}) shows that the Springer basis $\mathcal{B}_{Spr}$ of $S(\lambda)$ yields a basis of the weight space $V(\lambda)_{\underline{d}}$ as follows:
$$\{[b]_{S_{\underline d}}\mid b\in \mathcal{B}_{Spr}\}\setminus \{0\},$$
i.e.\ the Springer basis is compatible with taking coinvariants as in \S \ref{sec: Invariants and coinvariants}.

The following criterion, which holds over any field of characteristic zero, tells us when a basis of $S(\lambda)$ yields a basis of each weight space.
\begin{proposition}\label{prop:lifting_basis}
    Let $\mathcal{B}$ be a basis of $S(\lambda)$ such that 
 \begin{equation}
     \ker (1+s_j)= \mathrm{span}\{b \in \mathcal{B} \mid (1+s_j)b=0\} \qquad \forall 1\leq j<d.\label{eq:condition_lift}
 \end{equation}
 Then, for every $\underline{d}\in\mc{P}_{n,d}$, the set
    $$\{[b]_{S_{\underline d}}\mid b\in \mathcal{B}\}\setminus \{0\}$$gives a basis of $V(\lambda)_{\underline{d}}$.
\end{proposition}

\begin{proof}
 It suffices to show that the kernel of the quotient map is spanned by the $b\in \mathcal{B}$ with $[b]_{S_{\underline d}}=0$.  For this consider an element $h=s_{i_1}\cdots s_{i_m}\in S_{\underline{d}}$ and $x\in S(\lambda)$. We have $$x-hx=\sum_{j=1}^m (1-s_{i_j})s_{i_{j+1}}\cdots s_{i_m} x.$$
 Hence, its kernel is given by $\sum_{j\in J_{\underline{d}}}(1-s_j)S(\lambda)=\sum_{j\in J_{\underline{d}}}\mathrm{im}(1-s_j)$. Since $\mathrm{im}(1-s_j)=\ker(1+s_j)$, the claim follows. %
\end{proof}

\begin{remark}\label{rem:compatible_bases}
   Several bases of Specht modules give rise to bases of irreducible $\GL_n(\C)$-modules, either by Proposition~\ref{prop:lifting_basis} or a quantum analogue.
   \begin{enumerate}
       \item The Springer basis of $S(\lambda)$ corresponds to the De Concini--Kazhdan basis of $V(\lambda)$. In fact, De Concini and Kazhdan establish the stronger property that the Springer basis is compatible with restriction to Young subgroups \cite[Theorem~2.5]{DeConciniKazhdan1981}. Condition \eqref{eq:condition_lift} follows by considering the subgroups generated by individual simple reflections. The corresponding compatibility with restriction to standard Levi subgroups is established for the De Concini--Kazhdan basis in \cite[Theorem~3.4]{DeConciniKazhdan1981} and hence also holds for the Mirkovi\'c--Vilonen basis by Corollary~\ref{cor:dck-mv}.
       \item Grojnowski--Lusztig show in \cite{GL92} that, under a similar construction using quantum Schur--Weyl duality, the Kazhdan--Lusztig basis of $S(\lambda)$ \cite[\S4]{KazhdanLusztig79} (see Definition~\ref{def:kl-specht} below) gives rise to the lines spanned by the dual canonical basis vectors of $V(\lambda)$ \cite{Lusztig90}. For the normalized comparison we refer to \cite{Brundan2006} and \cite[Theorem~5.6 and Corollary~5.7]{Blasiak2014}.
       \item For a prime $p$, consider the $p$-canonical basis of a left cell module for the Hecke algebra of $S_d$ \cite[Theorem~4.33 and Corollary~4.39]{Jensen2020}. After specialization of the Hecke parameter to $1$, the non-zero classes of the dual basis of the complex Specht module $S(\lambda)$ give a basis of $V(\lambda)_{\underline d}$ by Proposition~\ref{prop:lifting_basis}.
   \end{enumerate}
\end{remark}

\begin{proposition}\label{prop:base_change}
    Let $\mathcal{B}=\{b_i\}_{i\in I}$ and $\mathcal{C}=\{c_j\}_{j\in J}$ be two indexed bases of $S(\lambda)$ satisfying condition \eqref{eq:condition_lift} and let $A=(a_{ij})$ be the transition matrix defined by $c_j=\sum_i a_{ij}b_i$. For $\underline d\in\mc P_{n,d}$, set $I_{\mathcal{B}}( \underline{d})=\{i \mid [b_i]_{S_{\underline d}}\neq 0\}$ and $I_\mathcal{C}(\underline{d})$ similarly. Then the transition matrix between the corresponding bases of $V(\lambda)_{\underline{d}}$ is given by $A_{\underline{d}}=(a_{ij})_{i\in I_{\mathcal{B}}(\underline d),\,j\in I_{\mathcal{C}}(\underline d)}$.
\end{proposition}

\begin{remark}\label{rem:semistandard}
Let $\mathrm{SYT}(\lambda)$ denote the set of standard Young tableaux of shape $\lambda$.
To explain how the bases in Remark~\ref{rem:compatible_bases} are labelled, we recall the Robinson--Schensted correspondence
\[
 \mathrm{RS}\colon S_d\xrightarrow{\sim}
 \bigsqcup_{\nu\vdash d}\mathrm{SYT}(\nu)\times\mathrm{SYT}(\nu),
 \qquad w\longmapsto (P(w),Q(w)),
\]
where $P(w)$ is the insertion tableau and $Q(w)$ the recording tableau, see \cite{Steinberg88,Ariki2000,Jensen2020}.
In the filtrations of $\C[S_d]$ associated with the Steinberg and Kazhdan--Lusztig bases, each recording tableau $Q$ of shape $\lambda$ determines a subquotient isomorphic to $S(\lambda)$. Its basis consists of the classes indexed by $(T,Q)$ as $T$ ranges over $\mathrm{SYT}(\lambda)$. In the Steinberg case this gives the Springer basis by Theorem~\ref{thm: Specht modules}. Matching equal insertion tableaux identifies the bases for different choices of $Q$.

We denote the basis vector indexed by a standard tableau $T\in \mathrm{SYT}(\lambda)$ %
by $b_T$ in any of the bases of Remark~\ref{rem:compatible_bases}.
A descent of a standard tableau $T$ is an integer $j$ with $1 \leq j < |\lambda|$ such that $j+1$ lies in a lower row of $T$ than $j$. We write $D(T)$ for the set of descents of $T$. For a vector $b_T$ with label $T$, we have
\begin{equation}\label{eq:descent_condition}
     (1+s_j)b_T=0 \quad\Longleftrightarrow\quad j\in D(T),
\end{equation}

see \cite{Hotta81,KazhdanLusztig79,Jensen2020}.

For a weight $\underline{d}$, we divide $1,\ldots,|\lambda|$ into consecutive blocks of sizes $d_1,\ldots,d_n$.
Explicitly, put $r_0=0$ and $r_i=d_1+\cdots+d_i$. The $i$-th block is $\{r_{i-1}+1,\ldots,r_i\}$, which is empty if $d_i=0$.
By the kernel description in the proof of Proposition~\ref{prop:lifting_basis}, $[b_T]_{S_{\underline d}}\ne0$ precisely when $D(T)\cap J_{\underline d}=\emptyset$.
For each surviving $T$ there is no descent within a block, so the entries of each block occur from left to right. Replacing each entry of the $i$-th block by $i$ gives a semistandard tableau $U$, i.e.\ its rows are weakly increasing, and its columns remain strictly increasing.

Conversely, given a semistandard tableau $U$ of shape $\lambda$ and content $\underline d$, number the boxes containing $i$ from left to right by $r_{i-1}+1,\ldots,r_i$. The resulting standard tableau $\hat U$ is the unique tableau with no descent within a block that gives $U$ under the above replacement. The corresponding basis vector in the coinvariants is
\[
 b_U=[b_{\hat U}]_{S_{\underline d}}\in S(\lambda)_{S_{\underline d}}.
\]
Thus all three lifted bases of $V(\lambda)_{\underline{d}}$ are naturally labelled by semistandard Young tableaux of shape $\lambda$ and content $\underline{d}$.
See Example~\ref{ex:springer-tableau-21} for an illustration of this labelling when $\lambda=(2,1)$ and $\underline{d}=(2,1,0)$.

\end{remark}

For the Springer basis, let $x$ be a nilpotent endomorphism of $\C^d$ of Jordan type $\lambda$. Spaltenstein, in \cite{Spaltenstein76}, recovers the tableau of a component of the Springer fibre of $x$ from a general flag $F_\bullet$ in that component. The Jordan types of $x|_{F_i}$ grow by one box at each step, and the new box is labelled $i$.

\begin{example}\label{ex:springer-tableau-21}
Let $n=d=3$, $\lambda=(2,1)$, and take a nilpotent $x$ of this Jordan type. Put $L=\mathrm{im}\,x$ and $K=\ker x$. The Springer fibre consists of flags $F_1\subset F_2\subset\C^3$ with either $F_1=L$ or $F_2=K$, as in the beginning of Section~\ref{sec:BG_example}. These two loci are projective lines meeting at the flag $(L \subset K)$ and their fundamental classes form the Springer basis. On the first component, we choose a flag $(F_1 \subset F_2)$ away from the intersection. Then $F_1=L$ and $F_2\ne K$, so there is a vector $v\in F_2$ with $xv\ne0$. The pair $(xv,v)$ is a basis of $F_2$ in which $x|_{F_2}$ has a single Jordan block of shape $(2)$. On the second component, we have $F_2=K$, so $x|_{F_2}=0$. Hence, we get Jordan type $(1,1)$.
For a general flag in each component, the successive Jordan types and the corresponding standard tableaux are, respectively,
\[
 \ytableausetup{nosmalltableaux,boxsize=5.5mm,aligntableaux=center}
 (1)\subset(2)\subset(2,1)\ \longleftrightarrow\ T_1=\;
 \ytableaushort{12,3}\qquad\text{and}\qquad
 (1)\subset(1,1)\subset(2,1)\ \longleftrightarrow\ T_2=\;
 \ytableaushort{13,2}.
\]
For $\underline d=(2,1,0)$ the nonempty blocks are $\{1,2\}$ and $\{3\}$, so $J_{\underline d}=\{1\}$. By Remark~\ref{rem:semistandard}, the class labelled by $T$ survives precisely when $1\notin D(T)$. Since $D(T_1)=\{2\}$ and $D(T_2)=\{1\}$, only the first class survives. Replacing $1,2$ by $1$ and $3$ by $2$ gives its semistandard label of content $\underline d$
\[
  \ytableausetup{nosmalltableaux,boxsize=5.5mm,aligntableaux=center}
  U=\;\ytableaushort{11,2},
  \qquad b_U=[b_{T_1}]_{S_{\underline d}}\in V(\lambda)_{\underline d}.
\]
Conversely, numbering the two boxes containing $1$ from left to right by $1,2$ and the box containing $2$ by $3$ recovers $\hat U=T_1$. Thus $b_{T_1}$ is the unique Springer basis vector mapping to $b_U$.
\end{example}

\subsection[From the dual canonical basis to the Mirkovi\'c--Vilonen basis]{From the dual canonical basis to the Mirkovi\'c--Vilonen basis}
\label{sec: the base change between the dual canonical and MV basis in type A}

Let $\mathrm{St}$ be the Steinberg variety for $G=\GL_d(\C)$, as defined in Example~\ref{ex: Steinberg variety}. Let $W=S_d$ be the Weyl group of $G$. We denote the component classes of $\mathrm{St}$ by $[X_x]$, for $x\in W$.
Let $\{C_x\}_{x\in W}$ denote the Kazhdan--Lusztig basis of $\C[W]$ obtained by specializing the Hecke algebra at $q=1$ \cite[Theorem~1.1]{KazhdanLusztig79}.

The following theorem of Kashiwara--Tanisaki holds more generally and we only state it in type~A.
\begin{theorem}[Kashiwara--Tanisaki {\cite{KT84}}]
\label{thm:characteristic_cycles}
There exists a left $W$-equivariant isomorphism $\Phi:\mathbb C[W]\to H_{\mathrm{top}}(\mathrm{St})$ with
\[
  \Phi(C_y)=\sum_{x\leq y}m_{x,y}[X_x],
  \qquad m_{x,y}\in\mathbb Z_{\geq 0},\quad m_{y,y}=1 .
\]
Here, $\leq$ denotes the Bruhat order and $m_{x,y}$ is the multiplicity of the closure of the conormal bundle to the Schubert cell of $x$ in the characteristic cycle of the intersection complex of the Schubert variety of $y$.
\end{theorem}

Note that, by Remark~\ref{rem:semistandard}, the Robinson--Schensted correspondence indexes both bases in Theorem~\ref{thm:characteristic_cycles}, $\{C_x\}_{x\in W}$ and $\{[X_x]\}_{x\in W}$, by the same tableau pairs.

We briefly describe how to obtain the Kazhdan--Lusztig basis of a Specht module. We consider the left preorder $\leq_L$ on $W$ generated by the pairs $(z,w)$ for which $C_z$ occurs in $C_s C_w$ for a simple reflection $s$. Its equivalence classes are the left cells \cite[\S1]{KazhdanLusztig79} (right multiplication by $C_s$ defines $\leq_R$ and $\sim_R$ analogously). In type~A, we have $x\sim_L y$ if and only if $Q(x)=Q(y)$, and $x\sim_R y$ if and only if $P(x)=P(y)$; see \cite{Ariki2000}.

For $w\in W$ the left cell module is given by the quotient $I^L_{\leq w}/I^L_{<w}$, where the two ideals are spanned by the $C_z$ with $z\leq_L w$ and $z<_L w$, respectively. Its basis consists of the classes $\overline{C_z}$ for $z\sim_L w$. If $Q(w)$ has shape $\lambda$, this module is isomorphic to $S(\lambda)$ \cite[\S5]{KazhdanLusztig79}, \cite{Ariki2000}.
In type~A, any two left cells of shape $\lambda$ give the same Kazhdan--Lusztig basis up to isomorphism. More precisely, matching the vectors with the same insertion tableau gives an isomorphism of the two cell modules \cite[\S4]{KazhdanLusztig79}, \cite{Ariki2000}.

This allows us to make a specific choice of left cell. For $\lambda\vdash d$, let $S_{\lambda^{\mathsf t}}$ be the Young subgroup %
whose successive block lengths are the column lengths of $\lambda$ (the parts of its conjugate partition $\lambda^{\mathsf t}$), and let $a_\lambda$ be its longest element. The left cell of $a_\lambda$ is given by
\begin{equation}\label{eq:gamma-lambda}
 \Gamma_\lambda\mathrel{\defeq}\{w\in W\mid Q(w)=Q(a_\lambda)\}=\{w_T\mid T\in\mathrm{SYT}(\lambda)\},
\end{equation}
where $w_T=\mathrm{RS}^{-1}(T,Q(a_\lambda))$. In particular, $Q(a_\lambda)$ has shape $\lambda$.

\begin{definition}\label{def:kl-specht}
The \emph{Kazhdan--Lusztig basis of $S(\lambda)$} is the basis $\{\overline{C_{w_T}}\mid T\in\mathrm{SYT}(\lambda)\}$ of the cell module $I^L_{\leq a_\lambda}/I^L_{<a_\lambda}$. 
\end{definition}

For the left cell chosen in Definition~\ref{def:kl-specht}, the left ideal defining the cell quotient has the following explicit description.

\begin{lemma}\label{lem:parabolic-ideal}
The ideal $I^L_{\leq a_\lambda}$ equals $\mathbb C[W]C_{a_\lambda}$ and contains $S(\lambda)$ with multiplicity one.
\end{lemma}

\begin{proof}
We have
\begin{align*}
 C_{a_\lambda} &= (-1)^{\ell(a_\lambda)}\sum_{h\in S_{\lambda^{\mathsf t}}}\mathrm{sgn}(h)h,
\end{align*}
see \cite[Lemma~2.8(a)]{Geck2006}.
If $z\leq_L a_\lambda$, then $C_zs_j=-C_z$ for every $j\in J_{\lambda^{\mathsf t}}$ by \cite[Proposition~2.4 and \S2]{KazhdanLusztig79}. Since these $s_j$ generate $S_{\lambda^{\mathsf t}}$, we have $C_zh=\mathrm{sgn}(h)C_z$ for every $h\in S_{\lambda^{\mathsf t}}$. Substitution in the displayed formula gives
\[
 C_zC_{a_\lambda}=(-1)^{\ell(a_\lambda)}|S_{\lambda^{\mathsf t}}|\,C_z.
\]
Thus each such $C_z$ belongs to $\mathbb C[W]C_{a_\lambda}$, so $I^L_{\leq a_\lambda}\subseteq\mathbb C[W]C_{a_\lambda}$.
The reverse inclusion holds because $I^L_{\leq a_\lambda}$ is a left ideal containing $C_{a_\lambda}$. Since $C_{a_\lambda}$ is a non-zero multiple of the antisymmetrizer of $S_{\lambda^{\mathsf t}}$, $I^L_{\leq a_\lambda}\cong
\operatorname{Ind}_{S_{\lambda^{\mathsf t}}}^{W}\mathrm{sgn}$, and the signed form of Young's rule gives multiplicity one; see e.g.\ \cite[Ch.~2]{JamesKerber1981}.
\end{proof}

Kashiwara and Tanisaki already point out in \cite[\S7.1]{KT84} that Theorem \ref{thm:characteristic_cycles} can be used to compare Kazhdan--Lusztig left-cell and Springer representations. We spell out this comparison for $S(\lambda)$ below.

\begin{proposition}\label{prop:Springer_KL_base_change}
For each $\lambda\vdash d$, the transition matrix from the Kazhdan--Lusztig basis of $S(\lambda)$ to the Springer basis has non-negative integer entries; see \eqref{eq:springer-kl-cell-map}. It is uni-triangular with respect to a linear extension of Bruhat order on the cell $\Gamma_\lambda$ defined in \eqref{eq:gamma-lambda}.
\end{proposition}

\begin{proof}
With $\pi_1$ as in \eqref{eq: pi_1}, set $A_\lambda=\pi_1(X_{a_\lambda})$.
The span $D_{A_\lambda}$ of $\{[X_x] : \pi_1(X_x)\subseteq A_\lambda\}$
is left $W$-stable by Theorem~\ref{thm: Filtration}.
Fix a general point $p=(z,\mathrm{pt},B_2)\in A_\lambda$.
In the notation of \eqref{eq: L_f} and Theorem~\ref{thm: Specht modules},
we have $D_{A_\lambda}=\mathcal L_f$ and
\[
  \rho_{A_\lambda}=h\circ\mu_f\colon D_{A_\lambda}\to
  H_{\mathrm{top}}(\widetilde{\mathfrak g}^{\,z}),
\]
where $f$ is the equivalence class of $X_{a_\lambda}$
with respect to the preorder in Definition~\ref{def: preorder on steinberg components}.
The generic fibre map $\rho_{A_\lambda}$ is equivariant and kills
classes with strictly smaller projected image.
For $\pi_1(X_x)=A_\lambda$, it sends $[X_x]$ to the fundamental
class of the fibre $X_x\cap\pi_1^{-1}(p)$.

It suffices to show that $\Phi(I^L_{\leq a_\lambda})\subseteq D_{A_\lambda}$
and $(\rho_{A_\lambda}\circ\Phi)(I^L_{<a_\lambda})=0$, where $\Phi$
is the isomorphism of Theorem~\ref{thm:characteristic_cycles}.
Indeed, the characteristic cycle formula then yields non-negativity
and uni-triangularity on the cell quotient.
The Schubert variety of $a_\lambda$ is the smooth flag variety
$P_{\lambda^{\mathsf t}}/B$, so $\Phi(C_{a_\lambda})=[X_{a_\lambda}]$
\cite[Theorem~3(iii)]{KT84}. Hence, equivariance of the map $\Phi$
and Lemma~\ref{lem:parabolic-ideal} imply
\[
  \Phi(I^L_{\leq a_\lambda})=\Phi(\mathbb C[W]C_{a_\lambda})
  =\mathbb C[W]\Phi(C_{a_\lambda})
  =\mathbb C[W][X_{a_\lambda}]\subseteq D_{A_\lambda}.
\]
The components of $\widetilde{\mathfrak g}^{\,z}$ are naturally
indexed by standard tableaux of the Jordan shape of $z$ \cite{Spaltenstein76}.
By \cite{Steinberg88}, that shape is $\lambda$, and $\pi_1(X_x)=A_\lambda$
exactly for $x\in\Gamma_\lambda$.
For these $x$, $\rho_{A_\lambda}([X_x])=b_{P(x)}$, where $b_T$ denotes
the Springer component class labelled by $T\in\mathrm{SYT}(\lambda)$.
In particular, $\rho_{A_\lambda}\Phi(C_{a_\lambda})=b_{P(a_\lambda)}$.
This fixes the scalar in the identification of the cell module in
Definition~\ref{def:kl-specht} with the Springer realization of $S(\lambda)$.
Since $I^L_{\leq a_\lambda}/I^L_{<a_\lambda}\cong S(\lambda)$, the composition
$\rho_{A_\lambda}\circ\Phi$ vanishes on $I^L_{<a_\lambda}$ by semisimplicity
and the multiplicity-one statement of Lemma~\ref{lem:parabolic-ideal}.
This induces the $W$-equivariant map
\begin{equation}\label{eq:springer-kl-cell-map}
  \overline{C_y}\longmapsto
  \sum_{x\in\Gamma_\lambda,\ x\leq y}m_{x,y}\,b_{P(x)}
  \qquad (y\in\Gamma_\lambda).
\end{equation}
This immediately implies the uni-triangularity statement above.
\end{proof}

For a semistandard tableau $T$ of shape $\lambda$ and content $\underline d$, let $b_T^{\mathrm{dCan}}$ and $b_T^{\mathrm{MV}}$ denote the corresponding vectors in the dual canonical and Mirkovi\'c--Vilonen bases of $V(\lambda)_{\underline d}$. Here, the Mirkovi\'c--Vilonen vector inherits its label from the corresponding De Concini--Kazhdan vector by Corollary~\ref{cor:dck-mv}, so it is the image of the Springer class indexed by $\hat T$.

\begin{theorem}\label{thm:dcan-mv}
    For each $\lambda\vdash d$ with $\ell(\lambda)\le n$, the transition matrix from the dual canonical basis of the $\GL_n(\C)$-module $V(\lambda)$ to the Mirkovi\'c--Vilonen basis has non-negative integer entries and is uni-triangular with respect to any linear extension of the Bruhat order on the surviving labels. In particular, for each semistandard tableau $T$ of shape $\lambda$ and content $\underline d$,
\[
 b_T^{\mathrm{dCan}}
 = \sum_{w_{\hat U}\leq w_{\hat T}} m_{w_{\hat U},w_{\hat T}}\, b_U^{\mathrm{MV}},
\]
where $U$ ranges over semistandard tableaux of the same shape and content as $T$. Here, $\hat U$ and $\hat T$ are the standardizations of $U$ and $T$ as in Remark~\ref{rem:semistandard}.
\end{theorem}

\begin{proof}
    By Corollary~\ref{cor:dck-mv}, the Mirkovi\'c--Vilonen basis agrees with the De Concini--Kazhdan basis of $V(\lambda)$. The displayed sum now follows from Propositions~\ref{prop:base_change} and~\ref{prop:Springer_KL_base_change} and the identification of the dual canonical basis as in Remark \ref{rem:compatible_bases}. In each weight space, any linear extension of Bruhat order on the surviving permutations is a compatible order.
\end{proof}

\begin{remark}
Leroux-Lapierre conjectures in \cite[Conjecture~2.9]{LerouxLapierre} that the entries of the transition matrix from the dual canonical basis to the Mirkovi\'c--Vilonen basis are the multiplicities $n_{L,Z}$ in top-dimensional characteristic cycles for truncated shifted Yangians. Theorem~\ref{thm:dcan-mv} gives non-negativity in type~A. It would be interesting to identify these characteristic-cycle multiplicities of Schubert varieties with $n_{L,Z}$ in type~A.
\end{remark}

The Springer and Kazhdan--Lusztig bases of $S(\lambda)$ agree for hooks \cite{Guemes1989}, for partitions with at most two rows \cite[\S8]{Fung2003} and for two column partitions \cite{BresslerFinkelbergLunts1990}. Thus, the matrix in \eqref{eq:springer-kl-cell-map} is the identity in each case. From Proposition~\ref{prop:base_change}, we now get the following consequence of Theorem \ref{thm:dcan-mv}.
\begin{corollary}\label{cor:coincidence-shapes}
If $\lambda$ is a hook, has at most two rows, or has at most two columns, then the dual canonical and Mirkovi\'c--Vilonen bases of $V(\lambda)$ coincide.
\end{corollary}

\begin{remark}\label{rem:ks-williamson}
In \cite{KazhdanLusztig1980}, Kazhdan--Lusztig originally conjectured that the change of basis in Theorem \ref{thm:characteristic_cycles} is trivial. This was disproven by Kashiwara--Saito in \cite{KS97} by giving a pair $x<y$ in $S_8$ for which a normal slice to the Schubert cell of $x$ in the Schubert variety of $y$ has a Kashiwara--Saito singularity, giving $m_{x,y}\ne0$. Braden shows that $m_{x,y}=1$ for this pair; see \cite{Braden2002}. Williamson realizes the Kashiwara--Saito singularity as a normal slice of a Schubert variety for a pair in a single right cell of $S_{12}$ \cite[Proposition~3.3]{Williamson2015}.
\end{remark}

In the following, we use Williamson's pair to exhibit a non-zero off-diagonal entry in the transition matrix of Theorem~\ref{thm:dcan-mv} for $\GL_6(\C)$.

For this, we first recall two operations that preserve the characteristic-cycle multiplicities $m_{x,y}$: inversion and simultaneous star operations under the descent condition below. Inversion exchanges the insertion and recording tableaux \cite[\S2]{Ariki2000}, hence interchanges left and right cells. Geometrically it exchanges the two flags, so $m_{x^{-1},y^{-1}}=m_{x,y}$. For the star operations from \cite[\S4]{KazhdanLusztig79}, fix two adjacent simple reflections $s,t$. If exactly one, say $s$, is a left descent of $w$, then one can see that exactly one element among $sw$ and $tw$ has $t$ but not $s$ as a left descent. This element is $w^*$. Notice that we suppress the dependence on $s,t$ in the notation.%
This operation preserves the recording tableau, so $w^*\sim_L w$. The right star is obtained by inversion and preserves the insertion tableau. If $x$ and $y$ have the same unique descent among $s,t$, applying the star to both preserves the multiplicity: $m_{x^*,y^*}=m_{x,y}$ \cite[Lemma~2.13]{BarchiniZierau2017}. The same statement holds for right stars, with right descents.

\begin{example}\label{ex:gl_6}
 Let  $\lambda = (4,4,2,2)$ and consider Williamson's pair $x\sim_R y$ in Remark~\ref{rem:ks-williamson} with $m_{x,y}=1$. They are given by the following permutations, written in one-line notation,
 $$x=\texttt{438721a965cb},\quad y=\texttt{4387a2c691b5}$$ 
 with \texttt{a$=$10,b$=$11,c$=$12}. This yields an immediate non-trivial transition matrix for $S(\lambda)$ and hence, by Theorem~\ref{thm:dcan-mv}, for the corresponding $\GL_{12}(\C)$-module $V(\lambda)$ in weight $\underline d=(1,\ldots,1)$, since in this case
$S_{\underline d}$ is trivial. %
We can use the same pair to exhibit the non-trivial transition matrix in Theorem~\ref{thm:dcan-mv} on the weight space $V(\lambda)_{\underline{d}}$ of the $GL_{6}$-module $V(\lambda)$  for $\underline{d}=(2,2,2,2,2,2)$. The inverses $x^{-1},y^{-1}$ have common recording tableau $Q(a_\lambda)$. At each step we apply the same left star to both permutations. The two entries exchanged in each word are red and underlined:
\[
\begin{array}{@{}r@{\,}c@{\qquad}r@{\,}c@{}}
 x^{-1}= & \texttt{6521a94387cb} & y^{-1}= & \texttt{a621c84395b7}\\
 & \downarrow && \downarrow\\
  & \texttt{65\textcolor{BrickRed}{\ul{3}}1a94\textcolor{BrickRed}{\ul{2}}87cb} &  & \texttt{a6\textcolor{BrickRed}{\ul{3}}1c84\textcolor{BrickRed}{\ul{2}}95b7}\\
 & \downarrow && \downarrow\\
  & \texttt{\textcolor{BrickRed}{\ul{7}}531a9428\textcolor{BrickRed}{\ul{6}}cb} &  & \texttt{a\textcolor{BrickRed}{\ul{7}}31c84295b\textcolor{BrickRed}{\ul{6}}}\\
 & \downarrow && \downarrow\\
 x'= & \texttt{7531\textcolor{BrickRed}{\ul{b}}94286c\textcolor{BrickRed}{\ul{a}}} & y'= & \texttt{\textcolor{BrickRed}{\ul{b}}731c84295\textcolor{BrickRed}{\ul{a}}6}
\end{array}
\]
Neither permutation has an odd left descent, and thus both tableau labels survive in weight $\underline d$ by Remark~\ref{rem:semistandard}. At each step the two permutations have the same descent on the triple defining the star, so $m_{x',y'}=m_{x,y}=1$ by \cite[Lemma~2.13]{BarchiniZierau2017}. Row insertion on $x',y'$ gives the standard tableaux below and projecting on the weight space $\underline{d}=(2,2,2,2,2,2)$ as in Remark \ref{rem:semistandard} gives the corresponding semistandard tableaux.
\begin{center}
\vspace{.5\baselineskip}
\ytableausetup{boxsize=5.5mm,aligntableaux=center}
\begin{tabular}{@{}c@{\hspace{2.5mm}}c@{\hspace{2.5mm}}c@{\hspace{13mm}}c@{\hspace{2.5mm}}c@{\hspace{2.5mm}}c@{}}
$P(x')=\hat U$ && $U$ & $P(y')=\hat T$ && $T$\\
\noalign{\vskip 1mm}
\ytableaushort{126{10},348{12},59,7{11}} &$\to$&
\ytableaushort{1135,2246,35,46} &
\ytableaushort{1256,349{10},78,{11}{12}} &$\to$&
\ytableaushort{1133,2255,44,66}
\end{tabular}\par\nobreak\vspace{.5\baselineskip}
\end{center}
In $b_T^{\mathrm{dCan}}$, the coefficient of the DCK vector at $U$ is therefore $m_{x',y'}=1$. The tableau $T$ is precisely the tableau $\tau$ in the $\mathrm{SL}_6$ example of \cite[Appendix~A.3]{BKK2021} that distinguishes the dual canonical basis from the Mirkovi\'c--Vilonen basis.

\end{example}

\begin{remark}

\label{rmk: pKL consequences}
For readers familiar with the $p$-canonical basis, we explain how a modular decomposition number can detect an off-diagonal entry in Theorem~\ref{thm:dcan-mv}. For the construction and conventions see \cite{JensenWilliamson2017}.
Let $C'_y$ denote the dual Kazhdan--Lusztig basis element and let ${}^{p}C'_y$ denote its $p$-canonical analogue. For $v=q^{-1/2}$ in the Hecke algebra convention $(T_s-q)(T_s+1)=0$, we have
\[
  {}^{p}C'_y = \sum_{x\leq y} {}^{p}m_{x,y}(v)\,C'_x,
  \qquad
  {}^{p}m_{x,y}(v)\in \mathbb Z_{\geq 0}[v,v^{-1}],
\]
see \cite[Proposition~4.2]{JensenWilliamson2017}. Let $w_0$ be the longest permutation and $m_{x,y}$ the characteristic-cycle multiplicity. Combining results of Vilonen--Williamson \cite[\S\S3.3--3.4]{VilonenWilliamson2013} and Achar--Riche \cite[\S2.7, Theorem~2.6]{AcharRiche2016} yields
\[
  a<b,\quad {}^{p}m_{a,b}(v)\neq 0
  \quad\Longrightarrow\quad
  m_{bw_0,aw_0}\geq {}^{p}m_{a,b}(1)>0.
\]

For any $u<v$ in $S_d$, Lanini--McNamara construct $x<y$ in $S_N$, with $N\geq d$ and $x\sim_R y$, such that the singularity of the Schubert variety of $y$ at $x$ is smoothly equivalent to that of the Schubert variety of $v$ at $u$ \cite[Theorem~1.1]{LaniniMcNamara2021}. This also gives $m_{x,y}=m_{u,v}$; see \cite[Corollary~4.1]{LaniniMcNamara2021}. In particular, one can first detect a multiplicity in a full flag variety and then realize it in a cell.

If $u$ is maximal in Bruhat order among the $z<v$ with ${}^{p}m_{z,v}\ne0$, then ${}^{p}m_{x,y}\ne0$ \cite[\S4.3, Corollary~4.4]{LaniniMcNamara2021}.  For example, for the Kashiwara--Saito singularity, the embedding from $S_8$ to $S_{12}$ gives another pair of shape $(4,4,2,2)$ with multiplicity $1$ \cite[Example~2.5]{LaniniMcNamara2021}. Jensen--Williamson's hexagon correction in $S_8$ \cite[\S5.6]{JensenWilliamson2017} gives, after reindexing and embedding, a multilinear example of shape $(4,4,3,3,1,1)$ for $\mathrm{GL}_{16}$.
Lanini--McNamara give further examples of non-trivial $p$-canonical bases from torsion explosion \cite[\S4.3]{LaniniMcNamara2021}. Moreover, for each fixed $p$, Baine--Tubbenhauer show that the proportion of type~A $p$-canonical elements differing from their Kazhdan--Lusztig counterparts tends to one as the degree grows \cite[Theorem~1.1]{BaineTubbenhauer2026}. Hence, we can obtain examples in arbitrarily large degrees.

\end{remark}

\subsection{Non-negative action of Chevalley operators}
\label{sec: non-negative action of Chevalley operators}
In this section, we show that we can deduce non-negativity properties of the Chevalley operators $E_i,F_i$ from the non-negative action of $1+s$ in the starting basis.

In Lemma~\ref{lem: action of the Chevalley operators} we described the action of $E_i$ and $F_i$ on coinvariants. We now write down their matrices in a basis of $V(\lambda)$ obtained by lifting a basis of $S(\lambda)$ as in Proposition~\ref{prop:lifting_basis}.

Fix $\underline d\in\mc P_{n,d}$ and $1\leq i<n$.
The target weights of $E_i$ and $F_i$ on $V(\lambda)_{\underline d}$ are
$\underline d^+$ and $\underline d^-$, respectively.
By the weight decomposition from \S\ref{sec: weight spaces}, a target outside $\mc P_{n,d}$ has zero weight space, so the corresponding operator vanishes on $V(\lambda)_{\underline d}$.

\begin{lemma}\label{lem:chevalley-submatrices}
Let $\mathrm{pr}_{\underline d}=(\sum_{h\in S_{\underline d}}h)/|S_{\underline d}|$ be the averaging operator of \eqref{eq: isomorphism from coinvariants to invariants} for $H=S_{\underline d}$.
Let $\mathcal B=\{b_k\}_{k\in I}$ be a basis of $S(\lambda)$ satisfying the condition in Proposition~\ref{prop:lifting_basis}.
Let $A=(a_{\ell k})$ denote the matrix of $\mathrm{pr}_{\underline d}$ in the basis $\mathcal B$, and set
$I_{\mathcal B}(\underline d)=\{k\in I\mid [b_k]_{S_{\underline d}}\neq 0\}$ as in Proposition~\ref{prop:base_change}.
Then $E_i,F_i$ act on $V(\lambda)_{\underline d}$ via
\[
 d_{i+1}(a_{\ell k})_{\ell\in I_{\mathcal B}(\underline d^+),\,k\in I_{\mathcal B}(\underline d)}
 \qquad\text{and}\qquad
 d_i(a_{\ell k})_{\ell\in I_{\mathcal B}(\underline d^-),\,k\in I_{\mathcal B}(\underline d)},
\]
respectively, whenever the corresponding target weight lies in $\mc P_{n,d}$.
\end{lemma}

\begin{proof}
The subgroup $S_{\underline d}\cap S_{\underline d^+}$ is the stabilizer in $S_{\underline d}$ of the first position of the $(i+1)$-st block and hence has index $d_{i+1}$. Similarly, $S_{\underline d}\cap S_{\underline d^-}$ has index $d_i$.
Thus Lemma~\ref{lem: action of the Chevalley operators} gives
\[
 E_i[b_k]_{S_{\underline d}}=d_{i+1}[\mathrm{pr}_{\underline d}b_k]_{S_{\underline d^+}},
 \qquad
 F_i[b_k]_{S_{\underline d}}=d_i[\mathrm{pr}_{\underline d}b_k]_{S_{\underline d^-}}.
\]
For $k\in I_{\mathcal B}(\underline d)$, write $\mathrm{pr}_{\underline d}b_k=\sum_\ell a_{\ell k}b_\ell$.
Passing to the target coinvariants leaves precisely the rows indexed by $I_{\mathcal B}(\underline d^+)$ for $E_i$ and $I_{\mathcal B}(\underline d^-)$ for $F_i$, since the non-zero classes form a basis by Proposition~\ref{prop:lifting_basis}.
\end{proof}

\begin{remark}\label{rem:non_negative_operators}
    A common property of the bases in Remark \ref{rem:compatible_bases} is that writing the operator $1+s$ in those bases yields a non-negative matrix. For this; see \eqref{vertical horizontal} for the Springer basis, \cite{KazhdanLusztig80} for the Kazhdan--Lusztig basis and \cite{Jensen2020} for the $p$-canonical basis. In \cite{GoertzenWilliamson2027}, such bases are studied in a common framework.
\end{remark}

\begin{theorem}\label{thm:non_negative_chevalley}
    Let $\mathcal{B}$ satisfy condition \eqref{eq:condition_lift}. If $1+s$ acts non-negatively in $\mathcal{B}$ for every simple reflection $s\in S_d$, then $E_i,F_i$ act non-negatively in the corresponding basis for every $1\leq i<n$.
\end{theorem}

\begin{proof}
    It suffices to show that $\mathrm{pr}_{\underline{d}}$ acts non-negatively in the basis $\mathcal{B}$, since the matrix of each Chevalley operator is a non-negative scalar multiple of a submatrix of the matrix of $\mathrm{pr}_{\underline d}$ in $\mathcal B$ by Lemma~\ref{lem:chevalley-submatrices}. If $J_{\underline d}=\emptyset$, the projection is the identity. Otherwise, consider an $S_d$-invariant positive definite Hermitian form $(\cdot,\cdot)$ on $S(\lambda)$. With regard to this form, we can define the self-adjoint operator
    \[
    T=\frac{1}{|J_{\underline{d}}|} \sum_{j\in J_{\underline{d}}}\frac{1+s_j}{2}.
    \]
    Since $0\leq(Tx,x)\leq \lVert x\rVert^2$, it follows that the eigenvalues of $T$ all lie in the interval $[0,1]$.
    We have
    \[
    ((1-T)x,x)=\frac{1}{|J_{\underline{d}}|} \sum_{j\in J_{\underline{d}}}\left\lVert\frac{1-s_j}{2}x\right\rVert^2
    \]
    and hence $Tx=x$ if and only if $s_jx=x$ for all $j\in J_{\underline{d}}$. Thus $T$ and $\mathrm{pr}_{\underline d}$ are self-adjoint operators with the same $1$-eigenspace. It follows that $$T^k \to \mathrm{pr}_{\underline{d}}\qquad(k\to\infty),$$ where convergence holds in the usual operator norm. %
Since $T$ acts non-negatively in the given basis, so does $\mathrm{pr}_{\underline{d}}$.
\end{proof}

Using the observation from Remark \ref{rem:non_negative_operators}, Theorem \ref{thm:non_negative_chevalley} yields a new proof of the following classical result.

\begin{corollary}
    The operators $E_i,F_i$ act non-negatively in the dual canonical and Mirkovi\'c--Vilonen bases.
\end{corollary}

For the original proof of non-negativity in the dual canonical basis; see \cite{Lusztig90}. For a proof of the non-negative action of $E_i$ in the Mirkovi\'c--Vilonen basis; see \cite{BKK2021}.

\bibliographystyle{alpha}
\bibliography{main}

\end{document}